\documentclass[11pt]{amsart}
\usepackage[top=3cm, bottom=2.5cm, left=2cm, right=2cm]{geometry}
\usepackage{amssymb}
\usepackage{enumitem}

\newtheorem{theorem}{Theorem}[section]
\newtheorem{lemma}[theorem]{Lemma}
\newtheorem{corollary}[theorem]{Corollary}
\newtheorem{proposition}[theorem]{Proposition}

\theoremstyle{definition}
\newtheorem{definition}[theorem]{Definition}
\newtheorem{example}[theorem]{Example}

\usepackage[dvipsnames]{xcolor}
\usepackage{pgfgantt}
\theoremstyle{remark}
\newtheorem{remark}[theorem]{Remark}

\numberwithin{equation}{section}
\newcommand{\cl}{\mathbb{R}} 
\usepackage{hyperref}
\usepackage{bm}

\newcommand{\I}{\textnormal{Id}}

\usepackage{tikz}

\usepackage[normalem]{ulem}
\usepackage{cancel}

\begin{document}
	\title[The right eigenvalue problem in Clifford Algebras]{The right eigenvalue problem in Clifford Algebras}
	\author[J. Marques da Costa]{João Marques da Costa}
	\address{%
		Department of Mathematics\\
		University of Aveiro\\
		Portugal}
	\email{joa.marques@ua.pt}
	\thanks{J. Marques da Costa was supported by CIDMA (https://ror.org/05pm2mw36) under the Portuguese Foundation for Science and Technology (FCT, https://ror.org/00snfqn58), Grants UID/04106/2025 (https://doi.org/10.54499/UID/04106/2025) and UID/PRR/04106/2025. }
	
	\author[A. Debernardi Pinos]{Alberto Debernardi Pinos}
	\address{Universitat Autònoma de Barcelona\\
		Departament de Matemàtques\\
		Campus de Bellaterra, Edifici C\\
		08193 Bellaterra (Barcelona), Spain}
	\email{adebernardipinos@gmail.com}
	\thanks{A. Debernardi Pinos was partially supported by grants PID2023--150984NB--I00 and PID2025--167726NB--I00 from the Spanish Agencia Estatal de Investigaci\'on, funded by the Ministerio de Ciencia, Innovaci\'on y Universidades}
	
	
	\date{\today}
	
	\begin{abstract}
		We develop a general spectral theory for matrices having entries in Clifford algebras, regarded as right-linear operators. To this end, we construct a right-linear operator whose invertibility characterizes the right eigenvalues of a given matrix $A$ in a Clifford algebra (such an operator plays the role of the classical $A-\lambda\I$ in the classical case). The constructed operators are monic polynomials in $A$, their coefficients are central elements in the corresponding algebra, and their degree depends on the signature of the algebra, increasing with the dimension. Explicit examples are given in the Clifford algebras $\cl_{2,0}$, $\cl_{1,1}$, $\cl_{0,2}$, $\cl_{3,0}$, $\cl_{0,3}$ and $\cl_{0,4}$. We also give a thorough comparison of the constructed operators with the quadratic operator $A^2-2\textrm{Re}(\lambda)+|\lambda|^2\I$ giving rise to the $S$-spectrum in the quaternionic case ($\cl_{0,2}$). 
	\end{abstract}
	
	\maketitle
	\tableofcontents
\section{Introduction} 
	In this paper we address the eigenvalue problem for matrices over arbitrary real Clifford algebras, hereby denoted by $\cl_{p,q}$. Specifically, given a matrix $A$ with entries in $\cl_{p,q}$, we characterize the set of right eigenvalues, i.e., the elements $\lambda\in\cl_{p,q}$ for which there exists a nonzero vector $v\in(\cl_{p,q})^n$ satisfying $Av=v\lambda$.
	
	\medskip
	
	Unlike in the classical real and complex settings, the noncommutativity and the presence of zero divisors do not only imply that the usual determinant approach cannot be employed, but also that left and right eigenvalue problems must be distinguished. Specifically, given a square matrix $A$ of size $n$ with entries in $\cl_{p,q}$, the right and left eigenvalue problems consist in finding $\lambda\in \cl_{p,q}$ and nonzero $v\in (\cl_{p,q})^n$ satisfying, respectively,
	\begin{equation}\label{leftandrightOp}
		Av=v\lambda \qquad\text{and}\qquad Av=\lambda v.
	\end{equation}
	Denoting right and left multiplication by $\lambda$ by $R_\lambda(v)=v\lambda$ and $L_\lambda(v)=\lambda v$, these equations correspond to the existence of nonzero elements in the kernels of $A-R_\lambda$ and $A-L_\lambda$, respectively. Therefore the right and left spectrum are respectively defined by
	$$\sigma_R(A)=\{\lambda\in\cl_{p,q}: A-R_\lambda \text{ is noninvertible}\}\qquad\text{and}\qquad\sigma_L(A)=\{\lambda\in\cl_{p,q}: A-L_\lambda \text{ is noninvertible}\}.$$   
	However, while $A-L_\lambda$ is right $\cl_{p,q}$-linear, the operator $A-R_\lambda$ is generally only $\mathbb{R}$-linear. It is thus natural to seek a right $\cl_{p,q}$-linear operator whose invertibility characterizes the right spectrum. Even in the simplest noncommutative case, i.e., the quaternionic case ($\cl_{0,2} = \mathbb{H}$), it took a significant notable amount of time to understand what is the appropriate right $\mathbb{H}$-linear operator whose invertibility describes the right eigenvalues of a quaternionic operator (see the discussion in \cite[\S 1.2.2]{FCJGDK18}). This operator (in the infinite-dimensional setting, which also reduces to the finite-dimensional one) was first identified in \cite{Col07,Col10} and is precisely
	\[
	\mathcal{Q}_{\lambda}(T):=T^2-2\textrm{Re}(\lambda)T+|\lambda|^2\I.
	\]
	We stress that the invertibility of $\mathcal{Q}_\lambda(T)$ is equivalent to the invertibility of $T-R_\lambda$, for any $\lambda\in\mathbb{H}$ \cite{CarvalhoDiogoMendesSoares2025}, and moreover $\mathcal{Q}_\lambda(T)$ is right $\mathbb{H}$-linear. In the infinite-dimensional case, such an operator ultimately leads to the concept of $S$-spectrum, defined as
	\[
	\sigma_S(T) = \big\{ \lambda\in \mathbb{H}:\mathcal{Q}_{\lambda}(T) \text{ is not invertible as a bounded operator}\big\}.
	\]
	The $S$-spectrum had a high impact in the theory of quaternionic linear operators \cite{FCJGDK18,Col10}. Furthermore, replacing the quantities $2\textrm{Re}(\lambda)$ and $|\lambda|^2$ respectively by $\lambda+\bar{\lambda}$ and $\lambda \bar{\lambda}$, one may consider operators acting on general Clifford algebras through the associated generalized $S$-spectrum
	\[ 
	\sigma^G_S(T) = \big\{ \lambda\in \mathbb{R}_{p,q}:\mathcal{Q}^G_{\lambda}(T):= T^2-(\lambda+\bar{\lambda})T+\lambda  \bar{\lambda}\I\text{ is not invertible as a bounded operator}\big\}.
	\]
	In this case, the parameter $\lambda$ ranges over the entire Clifford algebra, in contrast with $\sigma_S(T)$, specific for quaternions. Under this definition, upon restricting $\lambda$ to paravectors, a spectral theorem for normal operators acting on Clifford-modules was obtained in \cite{Col22}. Unfortunately, neither the $S$-spectrum nor the generalized $S$-spectrum in the Clifford case (where both $T$ and $\lambda$ take values in a Clifford algebra) agree with the right spectrum in general. Determining a linear operator whose invertibility describes the right spectrum of operators defined over arbitrary Clifford algebras is thus the main motivation of this paper.
	
	\medskip
	
	Developing spectral theory over Clifford algebras is also motivated by their role in spin geometry and hypercomplex analysis. These fields connect through Dirac-type operators, whose construction is based on the representations of Clifford algebras. Naturally, different choices of representations define different Dirac operators acting on spaces with different properties \cite[Example 3.3]{Calderbank1996}. A first example considers irreducible complex representations, whose associated Dirac operator is known as spin Dirac operator. In this case it is realized as an unbounded operator acting on a complex Hilbert space and its spectral properties are closely related to the geometry of the underlying manifold. More general relations between spin Dirac spectra and geometric structures have been extensively studied, notably in the works of B\"ar \cite{Baer2005,Baer1996a,Baer2000a} and Ginoux \cite{Ginoux2008,GinouxHabibRaulot2015}. For general treatments of spin geometry and Dirac operators, we refer the reader to \cite{Baer2018,EastwoodRyan2007,Ginoux2009,LawsonMichelsohn1989}. Recently, the theory of the $S$-spectrum has also been developed in this context \cite{BeschastnyiColomboLucasSabadini2026}. Another important example arises from the left regular representations of Clifford algebras. In the Euclidean case, the corresponding Dirac operator takes the familiar form
	\begin{align*}
		D :=\sum_{j=1}^{n} e_j\partial_{x_j}
	\end{align*}
	acting on $\mathbb R_{0,n}$-valued functions. Since this operator is right $\cl_{0,n}$-linear, it is natural to investigate its right spectrum, considering equations of the form $Du=u\lambda$, with $\lambda\in\mathbb R_{0,n}$. In particular, the eigenfunctions associated to the zero eigenvalue correspond to the equation defining monogenic functions and form the basis of Clifford analysis \cite{BrackxDelangheSommen1982, GuerlebeckKaehlerRyanSproessig1997, SommenDeSchepper2015}. The Cauchy integral associated with this operator gives rise to Clifford-valued Hilbert transforms \cite{BrackxDeSchepper2008}, which have been employed, for instance, in the study of nonlinear partial differential equations in Wu's work on the local and global well-posedness of the three-dimensional water-wave problem \cite{Wu1999,Wu2011}.  
	
	\medskip
	
	For developing a general spectral theory for operators acting on Banach modules over a Clifford algebra, a natural starting point concerns the finite-dimensional setting. Even at this level, the noncommutativity of Clifford algebras and the existence of zero divisors introduce difficulties that are absent in the classical real and complex spectral theory. Such difficulties may be overcome by reformulating the right eigenvalue equation as a homogeneous Sylvester equation at the level of representations. Specifically, the right eigenvalue equation $Av=v\lambda$ may be rewritten as
	\begin{equation}\label{core}
		\varrho(A)\varrho(v)=\varrho(v)\rho(\lambda), 
	\end{equation}
	where $\varrho$ is a suitable extension of irreducible representations $\rho$ to matrices  (see Theorems~\ref{theREPbasic}~ and~\ref{theorem0}). We then exploit the solvability conditions of homogeneous Sylvester equations in this context. Namely, equation \eqref{core} admits nonzero solutions $\varrho(v)$ whenever $\varrho(A)$ and $\rho(\lambda)$ have at least an eigenvalue in common (taking into account the constraints imposed by the representation $\varrho$). In this respect, we also mention \cite{shirokov2021aaca}, where a related treatment of the Sylvester equation in Clifford algebras is studied, mostly concerning the case of unique solutions. 
	
	\medskip
	
	The above Sylvester equation leads to the construction of operators that play the role of the quadratic operator $\mathcal{Q}_\lambda(A)$ in the general setting of matrices over arbitrary real Clifford algebras. The explicit form of these operators (which we call characteristic pencils), denoted by $\mathcal R_{p,q}(A,\lambda)$, depends on the value of $p-q\mod 8$ (see Definition~\ref{DEFpencilsclifalg}). For instance, if $p-q\equiv 0,2\mod 8$, the corresponding operator is
	\[
	\mathcal{R}_{p,q}(A,\lambda):= \sum_{j=0}^{k}(-1)^j\textnormal{tr}\Big(\bigwedge^j\rho(\lambda)\Big)A^{k-j},
	\]
	whereas if  $p-q\equiv 3,7\mod 8$,
	\[
	\mathcal{R}_{p,q}(A,\lambda):= \sum_{j=0}^{k}(-1)^j\bigg( \textnormal{Re}\bigg(\textnormal{tr}\Big(\bigwedge^j\rho(\lambda)\Big)\bigg) \pm \textnormal{Im}\bigg(\textnormal{tr}\Big(\bigwedge^j\rho(\lambda)\Big)\bigg)e_{12\ldots p+q} \bigg)A^{k-j},
	\] 
	where $k$ is the dimension of the representation $\rho$ and in the latter, the $\pm$ sign depends on the representation $\rho$. The invertibility of these operators completely characterizes the right spectrum (see Corollary \ref{CORcharacCA}). More precisely, we establish the following theorem.
	\begin{theorem}\label{maintheorem}
		For any matrix $A$ with entries in $\cl_{p,q}$, 
		\[
		\sigma_R(A) =  \big\{\lambda\in\cl_{p,q}:\: \mathcal{R}_{p,q}(A,\lambda)\text{ is noninvertible}\big\}.
		\]
	\end{theorem}
	Notably, the coefficients of such operators belong to the center of the corresponding algebra. In this respect, it is also worth mentioning a recent study of the so-called characteristic polynomials in Clifford algebras (see the discussion around \eqref{EQcharpoly} below), whose coefficients also lie in the center of the algebra and can be related to the one-dimensional eigenvalue problem.
	
	\medskip
	While Theorem \ref{maintheorem} provides the characterization of the right spectrum in terms of invertibility of certain operators, using it to actually find the eigenvalues generally involves solving large systems of nonlinear equations, which is often infeasible if one desires analytic solutions. The situation is further complicated by a distinctive feature of the right spectrum over Clifford algebras, already present in the quaternionic setting: it generally contains infinitely many eigenvalues, in contrast with the commutative case. In the quaternionic case, however, a particularly simple solution was obtained in \cite{Lee49}. Namely, the right spectrum  of a quaternionic matrix is given by a finite disjoint union of sets of the form
	$$[\lambda] = \big\{ \mu\in \mathbb{H}: \textrm{Re}(\mu) = \textrm{Re}(\lambda), \, |\textrm{Im}(\mu)| =|\textrm{Im}(\lambda)|  \big\},$$
	where finding such $\lambda$ amounts to solving an equivalent complex eigenvalue problem (see Section \ref{SUBSECeigprobquaternion}). In the general setting of Clifford algebras, the situation becomes more intricate. Nevertheless, we show that the right spectrum can still be expressed by a finite union given of sets $[[\nu]]$ for suitable choices of $\nu$ (see Theorem~\ref{THMclasses}). Unlike in the quaternionic case, however, sets generated by different choices of $\nu$  need not be disjoint. 
	
	\medskip
	
	Once the description of the right spectrum of Clifford algebra matrices is settled, it is natural to ask how does it relate with the (generalized) $S$-spectrum. In Clifford algebras of low dimension (namely, with $p+q=2$), we show that the operators $\mathcal{R}_{p,q}(A,\lambda)$ reduce to the quadratic operator $\mathcal{Q}^G_\lambda(A)$, that is, for $A\in M_n(\mathbb R_{p,q})$, there holds
	\[
	\mathcal R_{p,q}(A,\lambda)=A^2-(\lambda+\bar\lambda)A+\lambda\bar\lambda I_n,
	\]
	where $\bar\lambda$ denotes Clifford conjugation in the corresponding algebra $\cl_{p,q}$. In other words, in such cases the right spectrum of $A$ equals the generalized $S$-spectrum $\sigma^G_S(A)$. In higher dimensional Clifford algebras, although the invertibility of $\mathcal{Q}^G_\lambda(A)$ still plays an important role in the cases where $p+q=3$ (see Section \ref{SUBSECexamples3dim}), in general these two concepts are different. This is discussed in detail in Section \ref{S-spectrum}. In particular, we show in Theorem \ref{THMsspecindep} that, in general, one has $\sigma_S^G(A)\not\subseteq \sigma_R(A)$ and $\sigma_S^G(A)\not\supseteq \sigma_R(A)$. Thus, even though the right spectrum and the (generalized) $S$-spectrum might intersect (as for the case of paravector eigenvalues; see Theorem \ref{paravectors}), they are generally independent. However, one may still show that if $\lambda\in \sigma_R(A)$ is such that both $ \lambda+\bar{\lambda}$ and $\lambda  \bar{\lambda}$ are real-valued, then also $\lambda\in \sigma^G_S(A)$, while if $\lambda\in\sigma^G_S(A)$ then either $\lambda\in \sigma_R(A)$ or $\overline{\lambda}\in \sigma_R(A)$ (see Theorem~\ref{THMgeneralsspectrum}). 
	
	As for Clifford algebras of higher dimensions (with $p+q\geq 9$), one may wonder if the periodicity theorems for Clifford algebras allow us to describe the operators $\mathcal R_{p,q}(A,\lambda)$ associated to in terms of the corresponding operators associated to lower-dimensional algebras. We show that, for matrices admitting a suitable Kronecker-product structure, right eigenvalues can be constructed from those of lower-dimensional factors, but the answer is in general negative (see Section \ref{SECperiodicity}).

	\medskip
	
	Lastly, we also mention the significant development in the description of characteristic polynomials in Clifford algebras. In \cite{helmstetter}, Helmstetter studied such polynomials (see also \cite{knus}), which are constructed as follows. For a fixed $a\in \cl_{p,q}$, the characteristic polynomial of $a$ is formally defined as
	\begin{equation}
		\label{EQcharpoly}
		P_a(X) = \det(X-a)= t_0X^n+t_1X^{n-1}+\cdots + t_{n-1}X+t_{n}, \qquad t_0=1, \quad t_k=t_k(a),
	\end{equation}
	where $X$ is an indeterminate and the coefficients satisfy $t_k=t_k(a)\in Z_{p,q}$, the center of the algebra $\cl_{p,q}$. Here $\det(X-a)$ is obtained from the usual determinant $\det(X\I_n-\beta(a))$, where $\beta$  is an irreducible complex representation of $\cl_{p,q}$ and $n$ its size. For $p+q$ even, one has $P_a(X)=\det(X\I_n-\beta(a))$, while for $p+q$ odd some adjustments are needed. In this respect, $P_a(X)$ arises naturally as an element of the commutative algebra $Z_{p,q}[X]$ and satisfies the Cayley--Hamilton theorem , i.e., $P_a(a)=0$. In \cite{AS,shirokov2021}, the authors obtain basis-free expressions (i.e., independent of the representation $\beta$) for the coefficients $t_k$ (or rather, of related polynomials) just as linear combinations of products of involutions of $a$ in $\cl_{p,q}$.	
	
	\medskip
	
	The paper is organized as follows. In Section~\ref{SECprelim}, we introduce the necessary background, and basic results on quaternionic matrices, together with examples and obstructions to generalizations. In Section~\ref{sec:3}, we discuss the right eigenvalue problem in some low-dimensional Clifford algebras and show how, when a Clifford algebra decomposes into two simple components, the problem can be reduced to the corresponding problems over these components. In Section~\ref{SECequivprob}, we develop our general approach through representation theory and establish its independence from the choice of representation. In Section~\ref{sectioncharacteristic operator}, we construct operators whose invertibility completely characterizes the right spectrum. In Section~\ref{SECclasses}, we present a method for generating the entire right spectrum through a suitable choice of generators. In Section~\ref{S-spectrum}, we compare our results with the existing theory of the $S$-spectrum and identify the cases in which the two spectra coincide. In Section~\ref{SECperiodicity}, we investigate the periodicity of Clifford algebras and the extent to which it carries over to right eigenvalues. Finally, in Section~\ref{SECex}, we provide explicit examples in selected Clifford algebras, computing both the characteristic operators and the right spectra of particular matrices.
	
	\section{Preliminaries}\label{SECprelim}
	
	\subsection{Block matrices}

	We denote by $\mathbb{K}$ either of the fields $\mathbb{R}$ or $\mathbb{C}$. The set of $r\times s$ matrices with entries in $\mathbb{K}$ is denoted by $M_{r\times s}(\mathbb{K})$. Square matrices $(r=s)$ are denoted by $M_{r}(\mathbb{K})$. Lastly, the identity matrix in $M_{r}(\mathbb{K})$ is denoted by $\I_r$ (the subindex is omitted when the dimension is clear from the context).
	
	With respect to addition and multiplication, block matrix operations follow the same rules as ordinary matrices. This, however, is not the case for the determinant. For instance, if $A,B,C,D\in M_2(\mathbb{R})$, in general  it is not true that
	\begin{equation}\label{det}
		\det\begin{pmatrix}
			A&B\\C&D
		\end{pmatrix}=\det(AD-BC).
	\end{equation} 
	
	Nonetheless, under specific assumptions one can establish relations between the determinant of a matrix and the determinant of certain multilinear combinations of its blocks. First we recall that, in general, if $\mathcal{R}$ is a commutative ring and $M=(M_{i,j})\in M_n(\mathcal{R})$, the determinant of $M$ over $\mathcal{R}$, denoted by $\det_\mathcal{R}(M)$, is defined as
	\[
	\det{}_\mathcal{R}(M)= \sum_{\pi\in S_n}\text{sgn}(\pi) M_{1,\pi(1)}M_{2,\pi(2)}\dots M_{n,\pi(n)},
	\]
	where $S_n$ denotes the symmetric group of degree $n$ (see \cite[Ch. III, \S8]{Bourbaki89}). 
	
	If $\mathcal{R}$ is a subring of $M_m(\mathbb{K})$, then $M\in M_n(M_m(\mathbb{K}))\cong M_{nm}(\mathbb{K})$ can be seen as an $n\times n$ block matrix whose  $(i,j)$th entry is the $m\times m$ matrix $M_{i,j}$. We emphasize that in this case $\det_\mathcal{R}(M)\in M_m(\mathbb{K})$. The following result establishes the desired relations between block matrix determinants and usual ones.
	
	\begin{theorem}\label{Bourbaki}
		Let $\mathcal{R}$ be a commutative subring of $M_m(\mathbb{K})$. If $M=(M_{i,j})\in M_n(M_m(\mathbb{K}))$ where each block $M_{i,j}\in \mathcal{R}$, then
		\[
		\det(M)=\det(\det{}_\mathcal{R}(M)).
		\]
	\end{theorem}
	For a proof, we refer to  \cite[p. 546]{Bourbaki89} (see also \cite{Sot17}).
	\noindent Consequently, equality \eqref{det} holds if the blocks $A,B,C$ and $D$ commute with respect to multiplication.

	\subsection{Clifford algebras} \label{Cliffordalgebra}

	Given $p,q\in \mathbb{N}\cup\{0\}$, the Clifford algebra $\cl_{p,q}$, denotes the $\mathbb{R}$-algebra generated by the elements  $1,e_1,\dots, e_{p+q}$ that satisfy the relations
	\begin{align}
		e_n^2=1,\qquad &n\in\{1,\dots, p\},\label{EQpositiveunit}\\
		e_m^2=-1,\qquad &m\in\{p+1,\dots, p+q\},\label{EQnegativeunit}\\
		e_ne_m=-e_me_n,\qquad &n,m\in\{1,\dots, p+q\},\, m\neq n\label{EQpermutationunits}.
	\end{align} 
	Denoting $\mathcal{N}$ as the power set of $\{1,\dots, p+q\}$, we can write any element $x\in \cl_{p,q}$ as
	\[
	x=\sum_{I\in \mathcal{N}} x_Ie_I, \qquad x_I\in\mathbb{R},
	\]
	where we identify $e_\emptyset$ with $1$ and for $I=\{k_1,\ldots ,k_m\}$ with $k_1<\cdots <k_m$, $e_I:=e_{k_1}\cdots e_{k_m}$. The real part of $x\in \cl_{p,q}$ is $\textrm{Re}(x)=x_0$.
	
	The center $\text{cen}(\cl_{p,q})$ (i.e., the subalgebra of $\cl_{p,q}$ consisting of the commutative elements) is given by
	\begin{equation}\label{center}
		\text{cen}(\cl_{p,q})=\begin{cases}
			\mathbb{R},& \text{if }p+q\text{ is even},\\
			\mathbb{R}\oplus \mathbb{R}e_{12\dots p+q},&\text{if } p+q\text{ is odd}.
		\end{cases}
	\end{equation} 
	
	Conjugation in the Clifford algebra $\cl_{p,q}$ is the $\mathbb{R}$-linear involution acting on the basis elements $e_A$ as
	\[
	\overline{e_n} = -e_n,\quad 1\leq n\leq p+q, \qquad \overline{e_{k_1}\cdots e_{k_m}} = \overline{e_{k_m}}\cdots \overline{e_{k_1}},\quad 1\leq  k_1<\cdots <k_m\leq p+q.
	\]
	The notation is extended to $x\in \cl_{p,q}$ (namely, $\overline{x}$) by linearity.
	
	Clifford algebras are classified with respect to the values of $p,q\in\mathbb{N}$ (see, e.g., \cite[Ch. 16]{Lounesto97} or \cite[Section 4.2]{Vaz16}). We summarize this classification in the following table. Here $\ell=\lfloor\frac{p+q}{2}\rfloor$, where $\lfloor\cdot\rfloor$ denotes the floor function.
	
	\begin{table}[h!]
		\begin{tabular}{|c|c|}
			\hline
			\textbf{\( (p-q) \mod 8 \)} & \textbf{\( \cl_{p,q} \)} \\\hline
			& \\[-1ex] 0, 2& \( M_{2^{\ell}}(\mathbb{R}) \)  \\[1ex] \hline
			& \\[-1ex] 1 & \( M_{2^{\ell}}(\mathbb{R}) \oplus M_{2^{\ell}}(\mathbb{R}) \) \\[1ex] \hline
			& \\[-1ex] 3, 7 & \( M_{2^{\ell}}(\mathbb{C}) \) \\[1ex] \hline
			& \\[-1ex] 4, 6 & \( M_{2^{\ell-1}}(\mathbb{H}) \)  \\[1ex] \hline
			& \\[-1ex] 5 & \( M_{2^{\ell-1}}(\mathbb{H})\oplus M_{2^{\ell-1}}(\mathbb{H}) \) \\[1ex] \hline
		\end{tabular}\vspace{1ex}
		\caption{Classification of real Clifford algebras.}\label{TAB}
	\end{table}
	It is a consequence of this classification that $\cl_{p,q}$ is either a simple algebra (i.e., its only two-sided ideals are $\{0\}$ and $\cl_{p,q}$) or a semisimple algebra (a direct sum of simple subalgebras). For further discussion of Clifford algebras we refer to the monographs \cite{LawsonMichelsohn1989,Lounesto97,shi18,Vaz16}.
	
	It is worth singling out the cases $\cl_{0,1}$ and $\cl_{0,2}$. We recall that $\cl_{0,1}$ is isomorphic to $\mathbb{C}$, while $\cl_{0,2}$ is isomorphic to the algebra of quaternions $\mathbb{H}$, the $\mathbb{R}$-algebra generated by $1$ and the elements $i$ and $j$ that satisfy $i^2=j^2=-1$ and $ij=-ji$. Abusing of language, we refer to $\cl_{0,1}$ or $\cl_{0,2}$ as $\mathbb{C}$ or $\mathbb{H}$, respectively.
	
	\subsection{Representations of Clifford algebras}\label{Repequiv} 
	
	The representation theory of Clifford algebras is well established (cf. \cite{LawsonMichelsohn1989,Lounesto97}). We recall some  definitions and basic facts. We denote by $\mathbb{D}$ one of the (skew-) fields $\mathbb{R}$, $\mathbb{C}$, or $\mathbb{H}$. Let $S$ be a vector space over $\mathbb{D}$ (a two-sided $\mathbb{H}$-module if $\mathbb{D}=\mathbb{H}$). A representation of $\cl_{p,q}$ is an algebra homomorphism 
	\[
	\rho:\cl_{p,q}\to \textrm{End}_\mathbb{R}(S).
	\]
	The space $S$ is called the representation space and $\dim(S)$ is the size (or dimension) of the representation $\rho$. If $\rho$ is injective we call it a faithful representation. 
	
	A subspace (or submodule) $T\subset S$ is said to be invariant under $\rho$ if for every $x\in\cl_{p,q}$, $\rho(x)T\subset T$. Additionally, it is said proper if $T\neq S$ or $T\neq \{0\}$.  A representation $\rho$ is called irreducible if it has no proper  invariant subspaces under $\rho$. It is said to be reducible or semisimple if it is not irreducible.

	A linear map $F: S_1\to S_2$ is said to intertwine the representations $\rho_1:\cl_{p,q}\to \textrm{End}(S_1)$ and $\rho_2:\cl_{p,q}\to \textrm{End}(S_2)$ if $F\rho_1(x)=\rho_2(x)F$ for all $x\in \cl_{p,q}$. If the map $F$ is an isomorphism, the representations $\rho_1$ and $\rho_2$ are said to be equivalent.

	As mentioned previously, Clifford algebras are either simple or  semisimple. Accordingly, the structure of the algebra is reflected in the properties of its representations. Concretely, on the one hand, for simple algebras $\cl_{p,q}$ there exist faithful and irreducible representations (which are also surjective) making $\cl_{p,q}$ isomorphic to $M_n(\mathbb{D})$, where $n$ and $\mathbb{D}$ are determined by $p$ and $q$. On the other hand, semisimple Clifford algebras are isomorphic to $M_n(\mathbb{D})\oplus M_n(\mathbb{D})$ (see Section \ref{SECsemisimple} below for further details). In this case the isomorphism is given by a reducible representation defined by the direct sum of the irreducible representations of each simple component. Adopting the nomenclature from \cite{Vaz16}, we call the above described representations spinor representations. We emphasize that these are algebra isomorphisms.
	
	Spinor representations are closely related with the classification in Table \ref{TAB}, as the representation space of $M_k(\mathbb{D})$ is naturally $\mathbb{D}^k$. In particular both uniqueness (up to equivalence) and reducibility of the spinor representations depend on the value of $p-q\mod 8$. Concretely, for the signatures  $p-q\equiv 0,2,3,4,6,7\mod 8$ the spinor representations are irreducible whereas for the signatures  $p-q\equiv 1,5\mod 8$ the spinor representations are reducible (see  \eqref{semisimplerep} below). Concerning uniqueness (up to equivalence), the spinor representations are unique up to equivalence when $p-q\equiv 0,2,4,6\mod 8$. If $p-q\equiv 1,5\mod 8$  the Clifford algebra $\cl_{p,q}$ admits two unique inequivalent representations (also called semi-spinor representations) and the spinor representation is given by their direct sum (see \eqref{semisimplerep} below) and thus it is unique up to equivalence. If $p-q\equiv 3,7\mod 8$ there are two unique inequivalent spinor representations, which are conjugate of each other.

	\begin{remark}
		\label{REMrepresentations}
		It is worth emphasizing that representations of Clifford algebras $\cl_{p,q}$ are characterized by the image of the representation $\rho$ applied to \eqref{EQpositiveunit}--\eqref{EQpermutationunits}. More precisely, if the size of the representation $\rho$ is equal to $k$, then $\rho$  is characterized by the relations $\rho(1)=\I_k$ and
		\begin{align}
			\rho(e_n)^2=\I_k,\qquad &n\in\{1,\dots, p\},\label{EQpositiveunitrepr}\\
			\rho({e_m})^2=-\I_k,\qquad &m\in\{p+1,\dots, p+q\},\label{EQnegativeunitrepr}\\
			\rho(e_n)\rho(e_m)=-\rho(e_m)\rho(e_n),\qquad &n,m\in\{1,\dots, p+q\}, m\neq n\label{EQpermutationunitsrepr}.
		\end{align} 
		While theoretical statements we obtain in the sequel involve a specific representation arbitrarily chosen, they could equivalently be formulated with any other (sometimes inequivalent) representation. For the sake of particular examples and calculations, we fix specific representations in each Clifford algebra $\cl_{p,q}$ we explicitly treat in  Subsection~\ref{SUBSECexplicitrepresentations} below.
	\end{remark}

	\subsection{Semisimple Clifford algebras} \label{SECsemisimple}
	As mentioned above, the Clifford algebra $\cl_{p,q}$ is semisimple whenever $p-q\equiv 1,5\mod 8$. In this case, we show that there exists a pair of elements $f^{\pm}\in \cl_{p,q}$ that act as projections in $\cl_{p,q}$. The following standard definitions can be found in \cite{Lam01}. Two elements $x,y\in\cl_{p,q}$ are said to be orthogonal if $xy=yx=0$ and we say that $x$ is an idempotent if $x^2=x$. An idempotent is said to be primitive if it is not a sum of two orthogonal idempotents.  
	\begin{definition}
		A projector pair for $\cl_{p,q}$ is a pair of primitive idempotents $f^+,f^-\in\cl_{p,q}$ that are central and orthogonal, and moreover $f^++f^-=1$.
	\end{definition}
	
	Whenever a projector pair for a Clifford algebra $\cl_{p,q}$ exists, the elements $f^\pm$ are unique up to permutation (see \cite[Proposition 22.1]{Lam01}). Thus, from now on we may say \textit{the} projector pair, rather than \textit{a} projector pair.

	\begin{lemma}\label{projectors}
		A Clifford algebra $\cl_{p,q}$ is semisimple if and only if it admits a projector pair. Furthermore, in this case
		\begin{equation}
			\label{EQprojpair}
			f^\pm :=\frac{1}{2}(1\pm e_{123\ldots p+q})
		\end{equation}
		is the projector pair.
	\end{lemma}
	Note that one could alternatively define $f^{\pm}=\frac{1}{2}(1\mp e_{123\ldots p+q})$ in \eqref{EQprojpair}. Since the projector pair is unique up to permutation, in the sequel we fix the notation $f^\pm$ as in  \eqref{EQprojpair}.
	\begin{proof}
		Suppose that $\cl_{p,q}$ is semisimple. In this case necessarily $p-q\equiv 1\mod 4$ (cf. Section \ref{Repequiv}). Consequently, $p+q\equiv 1\mod 2$, so that $e_{123\ldots p+q}\in\text{cen}(\cl_{p,q})$, by \eqref{center}. Moreover,
		\[
		\frac{(p+q)^2-(p-q)}{2} \equiv 0\mod 2,
		\] 
		because $(p-q), (p+q)^2\equiv 1 \mod 4$. Hence, 
		\begin{align*}
			(e_{123\ldots p+q})^2&= e_{123\ldots p+q}e_{123\ldots p+q}=(-1)^{\sum_{i=1}^{p+q-1} (p+q-i)}(e_1)^2(e_2)^2\cdots (e_{p})^2 (e_{p+1})^2(e_{p+2})^2\cdots (e_{p+q})^2\\
			&=(-1)^{\frac{(p+q)(p+q-1)}{2}+q}=(-1)^{\frac{(p+q)^2-(p-q)}{2}}=1.
		\end{align*} 
		Therefore, the elements $f^\pm =\frac{1}{2}(1\pm e_{123\ldots p+q})$ are the projector pair of $\cl_{p,q}$ (it is easy to see that they are primitive; indeed, arguing by contraposition, if they were not one would obtain that $e_{123\ldots p+q}$ is a zero divisor in $\cl_{p,q}$, which is obviously false). Conversely, suppose that $\cl_{p,q}$ admits a projector pair $f^\pm$. As mentioned above, the elements $f^\pm$ are unique (thus, they are precisely those given in \eqref{EQprojpair}). Furthermore, in this case
		\begin{equation}\label{factor0}
			\cl_{p,q}=\cl_{p,q}f^+\oplus\cl_{p,q}f^-,
		\end{equation}
		see \cite[\S 3.2]{Pierce82}. Finally, the fact that $f^\pm$ are primitive implies that both $\cl_{p,q}f^\pm$ are simple. 
	\end{proof}
	The nomenclature projector pair is motivated by decomposition \eqref{factor0}. More precisely, if $x\in \cl_{p,q}$ then $xf^\pm\in \cl_{p,q}f^\pm$ (in fact, multiplication by $f^\pm$ is a projection in the classical sense when regarding $\cl_{p,q}$ as a $\mathbb{R}$-vector space). Also note that $f^\pm$ are units in the respective subalgebras $ \cl_{p,q}f^\pm$. 
	\begin{example}\label{proj 03}
		Consider the Clifford algebra $ \cl_{0,3} $, whose projector pair is $f^\pm =\frac{1}{2}(1\pm e_{123})$. Let us explicitly write an element \( x \in \cl_{0,3} \) as a sum in each of the subalgebras $ \cl_{0,3} f^\pm$, either isomorphic to $\mathbb{H}$ (cf. Table~\ref{TAB}). Since
		\[
		x = x_0 + x_1 e_1 + x_2 e_2 + x_3 e_3 + x_{12} e_{12} + x_{13} e_{13} + x_{23} e_{23} + x_{123} e_{123},
		\]
		it is easy to check that
		\begin{align}\label{decomp}
			x =& \big[ (x_0 + x_{123}) + (x_1 - x_{23}) e_1 + (x_2 + x_{13}) e_2 + (x_{12} - x_3) e_{12} \big]f^+ \\
			&+ \big[ (x_0 - x_{123}) + (x_1 + x_{23}) e_1 + (x_2 - x_{13}) e_2 + (x_{12} + x_3) e_{12} \big]f^-,\nonumber
		\end{align} 
		one can write $x=x^+f^++x^-f^-$  with 
		\begin{align*}
			x^+&=(x_0 + x_{123}) + (x_1 - x_{23}) e_1 + (x_2 + x_{13}) e_2 + (x_{12} - x_3) e_{12},\\
			x^-&=(x_0 - x_{123}) + (x_1 + x_{23}) e_1 + (x_2 - x_{13}) e_2 + (x_{12} + x_3) e_{12}.
		\end{align*} 
	\end{example}
	\begin{remark}\label{choice}
		Athough the projector pair $f^\pm$ of a semisimple Clifford algebra is unique, the decomposition $\cl_{p,q}=\cl_{p,q}f^+\oplus \cl_{p,q}f^-$ is only unique up to isomorphism. More precisely, the terms $x^\pm$ in the decomposition $x=x^+f^++x^-f^-$ may be written using different sets of basis elements. For instance,
		\begin{align*}
			x =& \big[ (x_0 + x_{123}) + (x_1 - x_{23}) e_1 + (x_2 +x_{13}) e_{13} + (x_3-x_{12}) e_{3} \big]f^+ \\
			&+ \big[ (x_0 - x_{123}) + (x_1 + x_{23}) e_1 + (x_{13}-x_2) e_{13} + (x_{12} + x_3) e_{3} \big]f^-.
		\end{align*} 
		Thus, it is convenient to fix a canonical choice of decomposition of a semisimple Clifford algebra $\cl_{p,q}$ as follows. Given its projector pair $f^\pm$, we distinguish two cases:  if $q\neq 0$, the corresponding decomposition is given by the algebra isomorphism
		\begin{align*}
			\cl_{p,q}f^\pm&\to\cl_{p,q-1}\\
			e_af^\pm&\mapsto e_a
		\end{align*}
		(the subalgebra $\cl_{p,q-1}$ being generated by $\{1,e_1,\ldots ,e_{p+q-1}\}$). For example, under this canonical choice, the explicit decomposition $\cl_{0,3}=\cl_{0,3}f^+\oplus \cl_{0,3}f^-$ is given by \eqref{decomp}.  On the other hand, if $q=0$, the corresponding decomposition is given by the algebra isomorphism
		\begin{align*}
			\cl_{p,0}f^\pm&\to\cl_{p-1,0}\\
			e_af^\pm&\mapsto e_a
		\end{align*}
		(the subalgebra $\cl_{p-1,0}$ being generated by $\{1,e_1,\ldots ,e_{p-1}\}$).
	\end{remark}
	\begin{remark}\label{REMinvariance}
		It is worth emphasizing that the results in this paper do not depend on the chosen decomposition or representation. We discuss this in detail in Subsection~\ref{SUBSECinvariance} below. Different choices may lead to different explicit representations, but these differ only by a similarity transformation (cf. Theorem~\ref{THMrepinvariance} below).
	\end{remark}

	Each  direct summand in decomposition \eqref{factor0} admits a unique (up to equivalence) irreducible and faithful representation, namely
	\begin{align}\label{semisimplerep-comp}
		\begin{split}
			\tilde{\rho}^\pm\colon \mathbb{R}_{p,q}f^\pm&\rightarrow  \textrm{End}\big(S^\pm\big)\\
			x^\pm f^\pm&\mapsto \tilde{\rho}^\pm(x^\pm f^\pm).
		\end{split}
	\end{align}
	These induce two non-faithful, non-equivalent representations of $\cl_{p,q}$ (of size $\frac{k}{2}$) defined by 
	\begin{align}\label{semisimplerep-comp+}
		\begin{split}
			\rho^+\colon \mathbb{R}_{p,q}&\longrightarrow  \textrm{End}\big(S^+\big)\\
			x=x^+ f^++x^- f^-&\longmapsto \rho^+(x)=\tilde{\rho}^+(x^+ f^+)
		\end{split}
	\end{align}
	and
	\begin{align}\label{semisimplerep-comp-}
		\begin{split}
			\rho^-\colon \mathbb{R}_{p,q}&\longrightarrow \textrm{End}\big(S^-\big)\\
			x=x^+ f^++x^- f^-&\longmapsto \rho^-(x)=\tilde{\rho}^-(x^- f^-)
		\end{split}.
	\end{align}
	In particular, $\cl_{p,q}$ admits two irreducible representations up to equivalence, namely $\rho^+$ and $\rho^-$. To show that they are not equivalent, consider $x=f^+$, so that $x^+=1$ and $x^-=0$ in the decomposition $x=x^+ f^++x^- f^-$. Consequently, $\rho^+(x)= \I_{\frac{k}{2}}$ whereas $\rho^-(x)=0$. Thus, the representations $\rho^+$ and $\rho^-$ are not equivalent. The direct sum of representations \eqref{semisimplerep-comp+} and \eqref{semisimplerep-comp-} defines a faithful but reducible representation of the semisimple Clifford algebra
	\begin{align}\label{semisimplerep}
		\begin{split}
			\rho=\rho^+\oplus \rho^-: \mathbb{R}_{p,q}&\longrightarrow  \textrm{End}\big(S^+\big)\oplus \textrm{End}\big(S^-\big)\subset \mathrm{End}(S^+\oplus S^-) \\
			x&\longmapsto \rho(x)=\begin{pmatrix}
				\rho^+(x)&0\\ 0&\rho^-(x)
			\end{pmatrix}.
		\end{split}
	\end{align}
	Note that exchanging the roles of the two simple components yields another representation \(\rho^- \oplus \rho^+\), corresponding to the decomposition \(\mathbb{R}_{p,q}=\mathbb{R}_{p,q}f^- \oplus \mathbb{R}_{p,q}f^+\).  Moreover, these two representations are equivalent because  $(\rho^+ \oplus \rho^-) F=F(\rho^- \oplus \rho^+)$ holds  with
	\[
	F=\begin{pmatrix}
		0&\I_{\frac{k}{2}}\\ \I_{\frac{k}{2}}&0
	\end{pmatrix}\in \mathrm{End}(S^+\oplus S^-).
	\]
	Additionally, both of these equivalent representations are reducible, since the subspaces \(S^+\) and \(S^-\) are invariant under \(\rho\). Lastly, since $f^\pm$ are units in the corresponding simple components $\mathbb{R}_{p,q}f^\pm$, the matrices $\rho(f^+)$ and $\rho(f^-)$ are idempotent. This implies that  $\rho(f^+)$ and $\rho(f^-)$ are equivalent to
	\[
	\begin{pmatrix}
		\I_{\frac{k}{2}}&0\\0&0
	\end{pmatrix}\quad\text{and}\quad  \begin{pmatrix}
		0&0\\0&\I_{\frac{k}{2}}
	\end{pmatrix},\qquad \text{or}\qquad \begin{pmatrix}
		0&0\\0&\I_{\frac{k}{2}}
	\end{pmatrix}\quad\text{and}\quad\begin{pmatrix}
		\I_{\frac{k}{2}}&0\\0&0
	\end{pmatrix},
	\]
	respectively, according to the chosen representation ($\rho^+\oplus\rho^-$ or $\rho^-\oplus\rho^+$). Throughout we fix $\rho=\rho^+\oplus\rho^-$ with 
	\begin{equation}\label{cond1}
		\rho(f^+)=\begin{pmatrix}
			\I_{\frac{k}{2}}&0\\0&0
		\end{pmatrix}\qquad\text{and}\qquad \rho(f^-)= \begin{pmatrix}
			0&0\\0&\I_{\frac{k}{2}}
		\end{pmatrix}.
	\end{equation} 
	Having fixed the projector pair of a semisimple Clifford algebra, we also fix the following notation. For $X\in M_{r,s}( \cl_{p,q})$, $X^+$ and $X^-$ denote the unique elements from $\cl_{p,q-1}$ (or $\cl_{p-1,0}$ if $q=0$) such that $X = X^+f^++X^-f^-$.
	The obtained results at the level of the full Clifford algebra $\cl_{p,q}$ do not depend on the chosen equivalent representation (see Remark~\ref{REMinvariance} and Subsection~\ref{SUBSECinvariance} below).
	\subsection{Representations of matrices with Clifford algebra-valued coefficients}\label{SUBSECrepresentationmatrices}
	
	The starting point of our approach for the study of the eigenvalue problem consists in extending the Clifford algebra representations from $\cl_{p,q}$ (see Table~\ref{TAB}) to matrix algebras $M_{r,s}(\cl_{p,q})$. 
	
	For matrices $A\in M_{r_1,s_1}(\mathbb{D})$ and $B\in M_{r_2,s_2}(\mathbb{D})$, we denote by $A\otimes B\in M_{r_1r_2,s_1s_2}(\mathbb{D})$ their Kronecker product. When $\mathbb{D}=\mathbb{R}$ or $\mathbb{C}$, one has the mixed product property
	\begin{equation}
		\label{EQmixedprod}
		(AC)\otimes (BD)=(A\otimes B)(C\otimes D)
	\end{equation}
	for matrices of suitable sizes. A useful observation is that \eqref{EQmixedprod} still holds if $A$ and $C$ are quaternionic-valued matrices and $B$ and $D$ are real-valued matrices.
	
	Spinor representations of Clifford algebras can naturally be used to reduce Clifford algebra-valued matrices to real, complex or quaternionic matrices as follows. 
	\begin{theorem}\label{theREPbasic}
		Let $\cl_{p,q}$ be a Clifford algebra. Let $\rho$ be a spinor representation of $\cl_{p,q}$ and let $k$ denote its size. For $r,s\in \mathbb{N}$, the map $\varrho_{r,s}$ defined as
		\begin{align}
			\varrho_{r,s}\colon M_{r,s}(\cl_{p,q})&\to M_{kr,ks}(\mathbb{D}) \nonumber\\
			A=\sum_{I\in \mathcal{N}} A_I e_I&\mapsto  \sum_{I\in \mathcal{N}} \rho(e_I)\otimes A_I.\label{goodrep}
		\end{align}
		is $\mathbb{R}$-linear, injective, and compatible with matrix multiplication, i.e., for $A\in M_{r,s}(\cl_{p,q})$ and $B\in M_{s,t}(\cl_{p,q})$, $\varrho_{r,t}(AB)= \varrho_{r,s}(A)\varrho_{s,t}(B)$. In particular, it is a unital algebra monomorphism whenever $r=s$.
	\end{theorem}
	In the sequel the subindices of $\varrho_{r,s}$ of the map \eqref{goodrep} are omitted whenever they are clear from the context, and $\varrho$ will always denote such a map.
	
	\begin{proof} The fact that $\varrho$ is injective is an immediate consequence of the faithfulness of $\rho$. Moreover, $\varrho$ is unital (in the case of square matrices), since $\varrho(\I_n)=\rho(1)\otimes \I_n=\I_{nk}$. The $\mathbb{R}$-linearity is also immediate. It remains to show that $\varrho$ compatible with matrix multiplication. For $A\in M_{r,s}(\cl_{p,q})$ and $B\in M_{s,t}(\cl_{p,q})$ we have, by definition, 
		\begin{align*}
			\varrho(AB)&=\sum_{I\in \mathcal{N}} \rho(e_I)\otimes (AB)_I=\sum_{I\in \mathcal{N}} \rho(e_I)\otimes\Bigg( \sum_{\substack{I_1,I_2\in \mathcal{N}\\e_{I_1}e_{I_2}=(-1)^\sigma e_I}} (-1)^\sigma A_{I_1}B_{I_2}\Bigg)\\
			&=\sum_{I\in \mathcal{N}} \sum_{\substack{I_1,I_2\in \mathcal{N}\\e_{I_1}e_{I_2}=(-1)^\sigma e_I}}\rho(e_{I_1})\rho(e_{I_2})\otimes  A_{n_1}B_{n_2}=
			\sum_{I\in \mathcal{N}} \sum_{\substack{I_1,I_2\in \mathcal{N}\\e_{I_1}e_{I_2}=(-1)^\sigma e_I}}(\rho(e_{I_1})\otimes A_{I_1})(\rho(e_{I_2})\otimes  B_{I_2})\\
			&=\sum_{I\in \mathcal{N}} \sum_{I_1\in \mathcal{N}}\sum_{\substack{I_2\in \mathcal{N}\\e_{I_1}e_{I_2}=(-1)^\sigma e_I}}(\rho(e_{I_1})\otimes  A_{I_1})(\rho(e_{I_2})\otimes  B_{I_2})\\
			&=\sum_{I_1\in \mathcal{N}}(\rho(e_{I_1})\otimes A_{I_1})\Bigg(\sum_{I\in \mathcal{N}} \sum_{\substack{I_2\in \mathcal{N}\\e_{I_1}e_{I_2}=(-1)^\sigma e_I}}  (\rho(e_{I_2})\otimes  B_{I_2})\Bigg)\\
			&=\sum_{I_1\in \mathcal{N}}(\rho(e_{I_1})\otimes A_{I_1})\sum_{I_2\in \mathcal{N}}(\rho(e_{I_2})\otimes B_{I_2})\\
			&=\varrho(A)\varrho(B),
		\end{align*} 
		as desired.
	\end{proof}
	
	\begin{remark}
		One could otherwise define the representation $\varrho$ in \eqref{goodrep} in a different way. Namely, the map
		\begin{align*}
			\begin{split}
				\nu_{r,s}: M_{r,s}(\cl_{p,q})&\longrightarrow M_{kr,ks}(\mathbb{D})\\
				\sum_{I\in \mathcal{N}} A_Ie_I&\longmapsto  \sum_{I\in \mathcal{N}} A_I\otimes \rho(e_I)
			\end{split}
		\end{align*} 
		has the same properties as those of $\varrho_{r,s}$ given in Theorem~\ref{theREPbasic}, and in fact, the matrices $\nu_{r,s}(A)$ and $\varrho_{r,s}(A)$ are equivalent, i.e., there exist invertible matrices $P\in  M_{ks}(\mathbb{R})$ and $Q\in  M_{kr}(\mathbb{R})$ such that
		\[
		\nu_{r,s}(A)= \sum_{I\in \mathcal{N}} A_I\otimes \rho(e_I) = Q^{-1} \bigg( \sum_{I\in \mathcal{N}}  \rho(e_I)\otimes A_I \bigg) P = Q^{-1} \varrho_{r,s}(A)P,
		\]
		for every $A\in M_{r,s}(\cl_{p,q})$. The matrices $P$ and $Q$ are called commutation matrices \cite{commutationmatrix} (see also \cite{Led37,Hen80}), and they actually contain only 0's and 1's. Moreover, if $A$ is a square matrix, one has $Q=P$ \cite[Theorem 3.1]{commutationmatrix}, and therefore the representations $\varrho$ and $\nu$ are equivalent.

		It is worth mentioning that the matrix $\rho(e_I)$ may be quaternionic and in principle usual properties of Kronecker products do not hold when all the involved matrices are quaternionic. However, the fact that the matrices $A_I$ in the products $ A_I\otimes \rho(e_I)$ and  $\rho(e_I)\otimes A_I$ are real still preserves such properties (compare also with \eqref{EQmixedprod}).
		
		We note that while the map $\nu$ acts on a matrix $A\in M_{r,s}(\cl_{p,q})$ ``entrywise'', in the sense that that
		\[
		\nu(A)=(\rho(a_{mn}))_{m,n=1}^{r,s},
		\]
		where each entry $\rho(a_{mn})$ is a $k\times k$ block matrix, the map $\varrho$ acts ``blockwise'', meaning that the resulting matrix $\varrho(A)$ is a $k\times k$ block matrix with blocks in $M_{r,s}(\mathbb{D})$. For $1\leq \alpha,\beta\leq k$, the $(\alpha,\beta)$th block is precisely
		\[
		\sum_{I\in \mathcal{N}} (\rho(e_I))_{\alpha\beta}A_I.
		\]
		This blockwise action is the most useful one for our approach, since the block structure of representations of semisimple Clifford algebras is preserved (see Corollary \ref{CORrepsemisimple} below).
	\end{remark}

	The following are simple consequences of Theorem~\ref{theREPbasic}.
	\begin{corollary}\label{CORrepsimple}
		Let $\cl_{p,q}$ be a simple Clifford algebra. Then $\varrho$ is a vector space isomorphism. In particular, it is an algebra isomorphism whenever $r=s$. 
	\end{corollary}
	This statement follows from the surjectivity of $\rho$ whenever $\cl_{p,q}$ is simple. Since in the algebra of square matrices $\varrho$ is an algebra isomorphism, the following statement follows immediately.
	
	\begin{corollary}\label{invert}
		Let $\cl_{p,q}$ be a simple Clifford algebra and let $A\in M_n(\cl_{p,q})$. The matrix $\varrho(A)$ is invertible if and only if $A$ is invertible and $\varrho(A)^{-1}=\varrho(A^{-1})$.
	\end{corollary}
	In contrast with Corollary~\ref{CORrepsimple}, if $\cl_{p,q}$ is semisimple the map \eqref{goodrep} is not an isomorphism, since it is not surjective. Indeed, in this case if $\rho=\rho^+\oplus \rho^-$ satisfies \eqref{semisimplerep} and \eqref{cond1}, the image of $A\in M_{r,s}(\cl_{p,q})$ under $\varrho$ is a block diagonal matrix of the form
	\[
	\varrho(A) = \begin{pmatrix}
		A_1 & 0 \\
		0& A_2
	\end{pmatrix} \in M_{\frac{rk}{2},\frac{sk}{2}}(\mathbb{D})\oplus M_{\frac{rk}{2},\frac{sk}{2}}(\mathbb{D}),
	\]
	for some $A_\ell \in M_{\frac{rk}{2},\frac{sk}{2}}(\mathbb{D})$ (note that the size $k$ is even, cf. Table~\ref{TAB}). In other words, if the direct sum $\rho= \rho^+\oplus \rho^-$ satisfies \eqref{semisimplerep} and \eqref{cond1}, the representations $\rho^\pm$ induce corresponding isomorphisms
	\begin{align}
		\varrho_{r,s}^\pm\colon M_{r,s}(\cl_{p,q}f^\pm)&\to M_{\frac{kr}{2},\frac{ks}{2}}(\mathbb{D}) \nonumber\\
		A=A^\pm f^\pm &\mapsto  \sum_{I\in \mathcal{M}} \rho^\pm(e_I)\otimes( A^\pm)_I,\label{goodrepsemi2}
	\end{align}
	where $\mathcal{M}=\mathcal{P}({1,\dots ,p+q-1})$. This readily yields the following analogous statements to Corollaries~\ref{CORrepsimple}~and~\ref{invert}.
	\begin{corollary}\label{CORrepsemisimple}
		Let $\cl_{p,q}$ be a semisimple Clifford algebra. Then $\varrho_{r,s}$ is a vector space isomorphism onto its image, i.e., 
		\begin{align}
			\varrho_{r,s}\colon M_{r,s}(\cl_{p,q})&\to M_{\frac{rk}{2},\frac{sk}{2}}(\mathbb{D})\oplus M_{\frac{rk}{2},\frac{sk}{2}}(\mathbb{D}) \nonumber\\
			A=A^+ f^++A^-f^-&\mapsto \begin{pmatrix}
				\varrho_{r,s}^+(A^+)& 0 \\
				0 & \varrho_{r,s}^-(A^-)
			\end{pmatrix},\label{goodrepsemi}
		\end{align}
		is a vector space isomorphism, where $k$ is the size of $\rho$. In particular, it is an algebra isomorphism whenever $r=s$. 
	\end{corollary}
	Note that $\varrho =\varrho^+\oplus\varrho^-$, with $\varrho^\pm$ as in \eqref{goodrepsemi2}. 
	\begin{corollary}\label{invertsemisimple}
		Let $\cl_{p,q}$ be a semisimple Clifford algebra and let $A=A^+f^++A^-f^-\in M_n(\cl_{p,q})$, where $f^\pm$ is the projector pair of $\cl_{p,q}$. The matrix $\varrho(A)$ is invertible if and only if $A$ is invertible. Moreover, the invertibility of $A$ is equivalent to the simultaneous invertibility of both matrices $A^+$ and $A^-$, and in this case, $\varrho(A)^{-1}=\varrho(A^{-1})=\varrho\big((A^+)^{-1}f^++(A^-)^{-1}f^-\big)$.
	\end{corollary}

	\subsection{Explicit representations in some Clifford algebras}\label{SUBSECexplicitrepresentations}
	
	In this section we provide examples to the specific representations for each of the Clifford algebras $\cl_{p,q}$ that we use in explicit examples. As mentioned in Remark~\ref{REMrepresentations}, these are characterized by relations \eqref{EQpositiveunitrepr}--\eqref{EQpermutationunitsrepr}. For obtaining representations of higher dimensional Clifford algebras see, e.g., \cite[Ch. 4]{Vaz16} and \cite[Ch. 16]{Lounesto97}.
	
	Particular emphasis is given to the algebras $\cl_{0,3}$ and $\cl_{0,4}$ for several reasons. Namely, the algebra $\cl_{0,3}$ is the first semisimple Clifford algebra of the form $\cl_{0,n}$, and therefore provides a natural setting in which to examine how the decomposition into simple components affects our results. These components are isomorphic to the quaternionic algebra, which ultimately allows for a treatment of the eigenvalue problem in $\cl_{0,3}$ in full generality (cf. Subsection~\ref{subsec3.2} below). The study of the algebra $\cl_{0,3}$ also allows to clarify the influence of the zero divisors (which are not present in the quaternionic case) in the right spectrum. 
	
	In contrast, the algebra $\cl_{0,4}$ is the first simple Clifford algebra of the form $\cl_{0,n}$ for which the general eigenvalue problem has not been studied (in fact, the $\cl_{0,3}$ case has not been either, but as already mentioned, it is easily treated with the quaternionic eigenvalue problem). This makes $\cl_{0,4}$ particulary relevant for finding distinctions with other notions of spectra in Clifford algebras such as the S-spectrum (see Section \ref{S-spectrum} below). 
	
	Additionally, we also include the representations of the Clifford algebras $\cl_{1,0}$, $\cl_{p,q}$ with $p+q=2$ (except $(p,q)=(0,2)$, which corresponds to the quaternionic case), $\cl_{p,q}$ with $p+q=3$, and finally $\cl_{4,0}$.

	For brevity, we only give the images $\rho(e_k)$ for $k\in \{1,\ldots ,p+q\}$; conditions \eqref{EQpositiveunitrepr}--\eqref{EQpermutationunitsrepr} can then be easily verified. Due to linearity and multiplicativity of $\rho$ these suffice to completely determine the representation of the corresponding algebra. Recall that the isomorphic matrix algebras are found in Table~\ref{TAB}. For the sake of completeness, we also give the explicit expressions for $\lambda\in \cl_{p,q}$ in terms of the matrix coefficients of $\rho(\lambda)$.

	\begin{example}\label{EXrep10}
		The Clifford algebra  $\cl_{1,0}$ is isomorphic to $\mathbb{R}\oplus\mathbb{R}$. It is the lowest-dimensional semisimple Clifford algebra. The representation $\rho\colon\cl_{1,0}\to M_2(\mathbb{R})$ that we use throughout is generated by
		\begin{equation*}
			\rho(e_1)=\begin{pmatrix}
				1&0\\0&-1
			\end{pmatrix}.
		\end{equation*}
		Thus, an element $\lambda=\lambda_0+\lambda_1e_1\in\cl_{1,0}$ is represented by the matrix
		\[
		\rho(\lambda) = \begin{pmatrix}
			\frac{\lambda_0+\lambda_1}{2}&0\\
			0& \frac{\lambda_0-\lambda_1}{2}
		\end{pmatrix}
		=	
		\begin{pmatrix}
			\lambda^+&0\\ 0&\lambda^-
		\end{pmatrix}.
		\]
		Equivalently, $\lambda=\lambda^+ f^++\lambda^-f^-$ with $f^\pm =\frac{1\pm e_{1}}{2}$. Recall that this representation is not surjective in $M_2(\mathbb{R})$, but rather in $\mathbb{R}\oplus \mathbb{R}$ (see the discussion in Section~\ref{SUBSECrepresentationmatrices}).
	\end{example}
	
	\begin{example}\label{EXrep11}
		The Clifford algebra  $\cl_{1,1}$ is isomorphic to $M_2(\mathbb{R})$. The representation $\rho\colon\cl_{1,1}\to M_2(\mathbb{R})$ that we use throughout is generated by
		\begin{equation*}
			\rho(e_1)=\begin{pmatrix}
				1&0\\0&-1
			\end{pmatrix},\qquad \rho(e_2)=\begin{pmatrix}
				0&1\\-1&0
			\end{pmatrix},
		\end{equation*}
		and therefore, for $\lambda=\lambda_0+\lambda_1e_1+\lambda_2e_2+\lambda_{12}e_{12}$,
		\[
		\rho(\lambda)=\begin{pmatrix}
			\lambda_0+\lambda_1& \lambda_2+\lambda_{12}\\
			-\lambda_2+\lambda_{12}&\lambda_0-\lambda_1
		\end{pmatrix}.
		\]
		In terms of matrix coefficients
		\[
		\rho(\lambda)=\begin{pmatrix}
			\Lambda_{11}&\Lambda_{12}\\
			\Lambda_{21}&\lambda_{22}
		\end{pmatrix},
		\]
		we have
		\[
		\lambda_0=\frac{\Lambda_{11}+\Lambda_{22}}{2},\quad 
		\lambda_1=\frac{\Lambda_{11}-\Lambda_{22}}{2},\quad 
		\lambda_2= \frac{\Lambda_{12}-\Lambda_{21}}{2},\quad 
		\lambda_{12}= \frac{\Lambda_{12}+\Lambda_{21}}{2}.
		\]
	\end{example}
	
	\begin{example}\label{EXrep20}
		The Clifford algebra  $\cl_{2,0}$ is isomorphic to $M_2(\mathbb{R})$. The representation $\rho\colon\cl_{2,0}\to M_2(\mathbb{R})$ that we use throughout is generated by
		\begin{equation*}
			\rho(e_1)=\begin{pmatrix}
				1&0\\0&-1
			\end{pmatrix}, \qquad \rho(e_2)=\begin{pmatrix}
				0&1\\1&0
			\end{pmatrix},
		\end{equation*}
		and therefore, for $\lambda=\lambda_0+\lambda_1e_1+\lambda_2e_2+\lambda_{12}e_{12}$,
		\begin{equation}\label{EQrepr20}
			\rho(\lambda)=\begin{pmatrix}
				\lambda_0+\lambda_1& \lambda_2+\lambda_{12}\\
				\lambda_2-\lambda_{12}&\lambda_0-\lambda_1
			\end{pmatrix}.
		\end{equation}
		In terms of matrix coefficients
		\[
		\rho(\lambda)=\begin{pmatrix}
			\Lambda_{11}&\Lambda_{12}\\
			\Lambda_{21}&\Lambda_{22}
		\end{pmatrix},
		\]
		we have
		\[
		\lambda_0=\frac{\Lambda_{11}+\Lambda_{22}}{2},\quad 
		\lambda_1=\frac{\Lambda_{11}-\Lambda_{22}}{2},\quad 
		\lambda_2= \frac{\Lambda_{12}+\Lambda_{21}}{2},\quad 
		\lambda_{12}= \frac{\Lambda_{12}-\Lambda_{21}}{2}.
		\]
	\end{example}
	
	\begin{example}\label{EXidentf21}
		The Clifford algebra $\cl_{2,1}$ is semisimple and isomorphic to $M_2(\mathbb{R})\oplus M_2(\mathbb{R})$. The representation $\rho\colon\cl_{2,1}\to M_2(\mathbb{R})\oplus M_2(\mathbb{R})$ that we use throughout is generated by
		\[
		\rho(e_1)=\begin{pmatrix}
			1&0&0&0\\ 0&-1&0&0\\0&0&1&0 \\ 0&0&0&-1
		\end{pmatrix}, \qquad 
		\rho(e_2)=\begin{pmatrix}
			0&1&0&0\\ 1&0&0&0\\0&0&0&1\\ 0&0&1&0
		\end{pmatrix}, \qquad 
		\rho(e_3)=\begin{pmatrix}
			0&-1&0&0\\ 1&0&0&0\\0&0&0&1 \\ 0&0&-1&0
		\end{pmatrix}.
		\]
		Writing $f^\pm =\frac{1\pm e_{123}}{2}$, we get $\lambda= \lambda^+f^++\lambda^-f^-$, with
		\begin{align*}
			\lambda^+&=(\lambda_0+\lambda_{123})+(\lambda_1+\lambda_{23})e_1+(\lambda_2-\lambda_{13})e_2+(\lambda_{12}-\lambda_3)e_{12},\\
			\lambda^-&=(\lambda_0-\lambda_{123})+(\lambda_1-\lambda_{23})e_1+(\lambda_2+\lambda_{13})e_2+(\lambda_{12}+\lambda_3)e_{12}.
		\end{align*}
		Using the representation for $\cl_{0,2}$ given in \eqref{EQrepr20} together with the identification $\cl_{2,1}f^\pm \cong \cl_{2,0}$, we get the explicit matrix representation of $\lambda\in\cl_{2,1}$, namely 
		\[
		\begin{pmatrix}
			\lambda_0+\lambda_{123} + \lambda_1+\lambda_{23} & \lambda_2-\lambda_{13} + \lambda_{12}-\lambda_3 & 0 & 0\\
			\lambda_2-\lambda_{13} - (\lambda_{12}-\lambda_3) & \lambda_0+\lambda_{123} -( \lambda_1+\lambda_{23}) & 0 & 0 \\
			0 & 0 & \lambda_0-\lambda_{123}+\lambda_1-\lambda_{23} & \lambda_2+\lambda_{13} + \lambda_{12}+\lambda_3\\
			0 & 0& \lambda_2+\lambda_{13}-(\lambda_{12}+\lambda_3) & \lambda_0-\lambda_{123}-(\lambda_1-\lambda_{23})
		\end{pmatrix},
		\]
		or equivalently,
		\begin{align*}
			\rho^+(\lambda^+)& = \begin{pmatrix}
				\lambda_0+\lambda_{123} + \lambda_1+\lambda_{23} & \lambda_2-\lambda_{13} + \lambda_{12}-\lambda_3 \\
				\lambda_2-\lambda_{13} - (\lambda_{12}-\lambda_3) & \lambda_0+\lambda_{123} -( \lambda_1+\lambda_{23}) \\
			\end{pmatrix},\\ \qquad
			\rho^-(\lambda^-)& = \begin{pmatrix}
				\lambda_0-\lambda_{123}+\lambda_1-\lambda_{23} & \lambda_2+\lambda_{13} + \lambda_{12}+\lambda_3\\
				\lambda_2+\lambda_{13}-(\lambda_{12}+\lambda_3) & \lambda_0-\lambda_{123}-(\lambda_1-\lambda_{23})
			\end{pmatrix}.
		\end{align*}
	\end{example}
	
	\begin{example}\label{EXidentf}
		The Clifford algebra $\cl_{0,3}$ is also semisimple and isomorphic to $\mathbb{H}\oplus \mathbb{H}$.  The representation $\rho\colon \cl_{0,3}\to M_2(\mathbb{H})$ we use hereafter is generated by 
		\begin{align*}
			\rho(1)= \begin{pmatrix}
				1&0\\0&1
			\end{pmatrix},\quad \rho(e_1)=\begin{pmatrix}
				i&0\\0&i
			\end{pmatrix},\quad \rho(e_2)=\begin{pmatrix}
				j&0\\0&j
			\end{pmatrix},\quad \rho(e_3)=\begin{pmatrix}
				-ij&0\\0&ij
			\end{pmatrix}.
		\end{align*}
		Thus, an element $\lambda\in\cl_{0,3}$ is represented by the matrix
		\[
		\rho(\lambda)=\begin{pmatrix}
			\lambda^+&0\\ 0&\lambda^-
		\end{pmatrix},
		\]
		where
		\begin{align*}
			\lambda^+&=(\lambda_0 + \lambda_{123}) + (\lambda_1 - \lambda_{23}) e_1 + (\lambda_2 + \lambda_{13}) e_2 + (\lambda_{12} - \lambda_3) e_{12},\\
			\lambda^-&=(\lambda_0 - \lambda_{123}) + (\lambda_1 + \lambda_{23}) e_1 + (\lambda_2 - \lambda_{13}) e_2 + (\lambda_{12} + \lambda_3) e_{12}.
		\end{align*}
		Observe that $\lambda=\lambda^+ f^++\lambda^-f^-$ with $f^\pm =\frac{1\pm e_{123}}{2}$. 
	\end{example}
	
	\begin{example}\label{EXrep12}
		The Clifford algebra  $\cl_{1,2}$ is isomorphic to $M_2(\mathbb{C})$. The representation $\rho\colon\cl_{1,2}\to M_2(\mathbb{C})$ that we use throughout is generated by
		\begin{equation*}
			\rho(e_1)=\begin{pmatrix}
				1&0\\
				0&-1
			\end{pmatrix},\qquad
			\rho(e_2)=\begin{pmatrix}
				0&i\\
				i&0
			\end{pmatrix},\qquad
			\rho(e_3)=\begin{pmatrix}
				0&1\\
				-1&0
			\end{pmatrix} .
		\end{equation*}
		For $\lambda = \lambda_0 + \lambda_1 e_1 + \lambda_2 e_2 + \lambda_3 e_3 + \lambda_{12} e_{12} + \lambda_{13} e_{13} + \lambda_{23} e_{23} + \lambda_{123} e_{123}$, we have
		\[
		\rho(\lambda)= \begin{pmatrix}
			\lambda_0+\lambda_1-i(\lambda_{23}+\lambda_{123}) & \lambda_3+\lambda_{13}+i(\lambda_2+\lambda_{12})\\
			-\lambda_3+\lambda_{13}+i(\lambda_2-\lambda_{12}) & \lambda_0-\lambda_1+i(\lambda_{23}-\lambda_{123})
		\end{pmatrix}.
		\]
		In terms of matrix coefficients
		\[
		\rho(\lambda)=\begin{pmatrix}
			\Lambda_{11}&\Lambda_{12}\\
			\Lambda_{21}&\Lambda_{22}
		\end{pmatrix},
		\]
		we have
		\begin{align*}
			\lambda_0&=\frac{\textrm{Re}(\Lambda_{11}+\Lambda_{22})}{2},\quad \lambda_1=\frac{\textrm{Re}(\Lambda_{11}-\Lambda_{22})}{2},\quad \lambda_2=-\frac{\textrm{Re}\big(i(\Lambda_{12}+\Lambda_{21})\big)}{2},\quad \lambda_3=\frac{\textrm{Re}(\Lambda_{12}-\Lambda_{21})}{2},\\
			\lambda_{12}&=-\frac{\textrm{Re}\big(i(\Lambda_{12}-\Lambda_{21})\big)}{2},\quad \lambda_{13}=\frac{\textrm{Re}(\Lambda_{12}+\Lambda_{21})}{2}, \quad \lambda_{23}=\frac{\textrm{Re}\big(i(\Lambda_{11}-\Lambda_{22})\big)}{2}, \quad\lambda_{123}=\frac{\textrm{Re}\big(i(\Lambda_{11}+\Lambda_{22})\big)}{2}.
		\end{align*}
	\end{example}

	\begin{example}\label{EXrep30}
		The Clifford algebra  $\cl_{3,0}$ is isomorphic to $M_2(\mathbb{C})$. The representation $\rho\colon\cl_{3,0}\to M_2(\mathbb{C})$ that we use throughout is generated by
		\begin{equation*}
			\rho(e_1)=\begin{pmatrix}
				0&1\\
				1&0
			\end{pmatrix},\qquad 
			\rho(e_2)=\begin{pmatrix}
				0&-i\\
				i&0
			\end{pmatrix},\qquad 
			\rho(e_3)=\begin{pmatrix}
				1&0\\
				0&-1
			\end{pmatrix}.
		\end{equation*}
		For $\lambda = \lambda_0 + \lambda_1 e_1 + \lambda_2 e_2 + \lambda_3 e_3 + \lambda_{12} e_{12} + \lambda_{13} e_{13} + \lambda_{23} e_{23} + \lambda_{123} e_{123}$, we have
		\[
		\rho(\lambda) = \begin{pmatrix}
			\lambda_0+\lambda_3+i(\lambda_{12}+\lambda_{123}) & \lambda_1-\lambda_{13}+i(-\lambda_2+\lambda_{23})\\
			\lambda_1+\lambda_{13}+i(\lambda_2+\lambda_{23})&
			\lambda_0-\lambda_3+i(-\lambda_{12}+\lambda_{123}) 
		\end{pmatrix}.
		\]
		In terms of matrix coefficients
		\[
		\rho(\lambda)=\begin{pmatrix}
			\Lambda_{11}&\Lambda_{12}\\
			\Lambda_{21}&\lambda_{22}
		\end{pmatrix},
		\]
		we have
		\begin{align*}
			\lambda_0&=\frac{\textrm{Re}(\Lambda_{11}+\Lambda_{22})}{2},\quad \lambda_1=\frac{\textrm{Re}(\Lambda_{12}+\Lambda_{21})}{2},\quad \lambda_2=\frac{\textrm{Re}\big(i(\Lambda_{12}-\Lambda_{21})\big)}{2},\quad \lambda_3=\frac{\textrm{Re}(\Lambda_{11}-\Lambda_{22})}{2},\\
			\lambda_{12}&=-\frac{\textrm{Re}\big(i(\Lambda_{11}-\Lambda_{22})\big)}{2},\quad \lambda_{13}=-\frac{\textrm{Re}(\Lambda_{12}-\Lambda_{21})}{2}, \quad \lambda_{23}=-\frac{\textrm{Re}\big(i(\Lambda_{12}+\Lambda_{21})\big)}{2},\\ \lambda_{123}&=-\frac{\textrm{Re}\big(i(\Lambda_{11}+\Lambda_{22})\big)}{2}.
		\end{align*}
	\end{example}

	\begin{example}\label{EXidentf04}
		The Clifford algebra  $\cl_{0,4}$ is isomorphic to $M_2(\mathbb{H})$. The representation $\rho\colon\cl_{0,4}\to M_2(\mathbb{H})$ that we use throughout is generated by
		\begin{align*}
			\rho(e_1)=\begin{pmatrix}
				i&0\\0&i
			\end{pmatrix},\quad \rho(e_2)=\begin{pmatrix}
				j&0\\0&-j
			\end{pmatrix},\quad \rho(e_3)=\begin{pmatrix}
				ij&0\\0&ij
			\end{pmatrix}, \quad \rho(e_4)= \begin{pmatrix}
				0&j\\
				j&0
			\end{pmatrix}.
		\end{align*}
		For $\lambda= \sum_{I\in \mathcal{N}}\lambda_I e_I\in \cl_{0,4}$, we have 
		\begin{equation*}
			\rho(\lambda)=\begin{pmatrix}
				\Lambda_{11}&\Lambda_{12}\\
				\Lambda_{21}&\Lambda_{22}
			\end{pmatrix},
		\end{equation*} 
		where
		\begin{align*}
			\Lambda_{11}&=(\lambda_0-\lambda_{123})+(\lambda_1+\lambda_{23})i+(\lambda_2-\lambda_{13})j+(\lambda_3+\lambda_{12})ij,\\
			\Lambda_{12}&=(\lambda_{134}-\lambda_{24})-(\lambda_{34}+\lambda_{124})i+(\lambda_4-\lambda_{1234})j+(\lambda_{14}+\lambda_{234})ij,\\
			\Lambda_{21}&=(\lambda_{134}+\lambda_{24})-(\lambda_{34}-\lambda_{124})i+(\lambda_4+\lambda_{1234})j+(\lambda_{14}-\lambda_{234})ij,\\
			\Lambda_{22}&=(\lambda_0+\lambda_{123})+(\lambda_1-\lambda_{23})i-(\lambda_2+\lambda_{13})j+(\lambda_3-\lambda_{12})ij.
		\end{align*} 
		In terms of matrix coefficients, we have
		\begin{align*}
			\lambda_0&= \frac{\textrm{Re}(\Lambda_{11}+\Lambda_{22})}{2},\quad 
			\lambda_1= - \frac{\textrm{Re}\big(i(\Lambda_{11}+\Lambda_{22})\big)}{2},\\
			\lambda_2&= - \frac{\textrm{Re}\big(j(\Lambda_{11}-\Lambda_{22})\big)}{2},\quad 
			\lambda_3= -  \frac{\textrm{Re}\big(ij(\Lambda_{11}+\Lambda_{22})\big)}{2},\quad 
			\lambda_4= - \frac{\textrm{Re}\big(j(\Lambda_{12}+\Lambda_{21})\big)}{2}, \\
			\lambda_{12}&= - \frac{\textrm{Re}\big(ij(\Lambda_{11}-\Lambda_{22})\big)}{2},\quad
			\lambda_{13} =\frac{\textrm{Re}\big(j(\Lambda_{11}+\Lambda_{22})\big)}{2},\quad
			\lambda_{14} = - \frac{\textrm{Re}\big(ij(\Lambda_{12}+\Lambda_{21})\big)}{2}, \\
			\lambda_{23}&= - \frac{\textrm{Re}\big(i(\Lambda_{11} - \Lambda_{22})\big)}{2},\quad 
			\lambda_{24}=- \frac{\textrm{Re}(\Lambda_{12} - \Lambda_{21})}{2}, \quad 
			\lambda_{34}=\frac{\textrm{Re}\big(i(\Lambda_{12}+\Lambda_{21})\big)}{2},\\
			\lambda_{123}&= - \frac{\textrm{Re}(\Lambda_{11}-\Lambda_{22})}{2},\quad 
			\lambda_{124}=\frac{\textrm{Re}\big(i(\Lambda_{12}-\Lambda_{21})\big)}{2}\quad
			\lambda_{134}= \frac{\textrm{Re}(\Lambda_{12}+\Lambda_{21})}{2},\\
			\lambda_{234}&= -\frac{\textrm{Re}\big(ij(\Lambda_{12}-\Lambda_{21})\big)}{2},\quad
			\lambda_{1234}= \frac{\textrm{Re}\big(j(\Lambda_{12}-\Lambda_{21})\big)}{2}.
		\end{align*}
	\end{example}

\section{The right eigenvalue problem}\label{sec:3}
	
	Before moving on to the general problem we consider the simpler (but instructive) examples of $\cl_{0,2}\cong\mathbb{H}$ (the first noncommutative algebra of the type $\cl_{0,n}$) and $\cl_{0,3}\cong\mathbb{H}\oplus \mathbb{H}$ (the first semisimple algebra of the type $\cl_{0,n}$). While the quaternionic right eigenvalue problem is well understood in the literature, we show how it can be exploited to also treat the right eigenvalue problem in $\cl_{0,3}$. We also show that such an approach does not extend to higher dimensional Clifford algebras.
	
	\subsection{The right eigenvalue problem in $\mathbb{H}$}\label{SUBSECeigprobquaternion}
	
	The right eigenvalue problem for quaternionic-valued matrices was solved in the mid XXth century by Lee \cite{Lee49} (see also the survey \cite{Zhang97}). We only give a brief account of its main features and refer to such papers for further details.
	
	A particularity of the quaternionic eigenvalue problem not present in the classical commutative case is the (potential) presence of infinitely many eigenvalues. More precisely, if $\lambda\in \mathbb{H}\backslash \mathbb{R}$ is an eigenvalue of $A\in M_n(\mathbb{H})$, then so is $s^{-1}\lambda s$ for any nonzero $s\in \mathbb{H}$. Indeed, this is a consequence of the simple observation that if $Av=v\lambda$ for some nonzero $v\in \mathbb{H}^n$, then
	\[
	Avs = v\lambda s,\qquad \text{or equivalently}, \qquad A(vs) = (vs)(s^{-1}\lambda s)
	\]
	(note that the eigenvector associated to $s^{-1}\lambda s$ is $vs$, rather than $v$). We also emphasize that this argument is valid because $\mathbb{H}$ is a division algebra, which guarantees the existence of $s^{-1}$. This allows to define an equivalence relation in $\mathbb{H}$, where $\mu \sim \lambda$ if and only if there exists $s \in \mathbb{H}\backslash \{0\}$ such that $\mu = s^{-1}\lambda s$. It is easy to see that under this identification, each equivalence class is
	\begin{align}
		\label{EQequivclassesquaternion}
		[\lambda] &= \big\{ \mu\in \mathbb{H}: \textrm{Re}(\mu) = \textrm{Re}(\lambda), \, |\textrm{Im}(\mu)| =|\textrm{Im}(\lambda)|  \big\}\\
		&=\big\{ \mu\in \mathbb{H}: \textrm{Re}(\mu) = \textrm{Re}(\lambda), \, |\mu| =|\lambda|  \big\} \nonumber\\
		&= \big\{ \mu = \textrm{Re}(\lambda)+|\textrm{Im}(\lambda)|J : J\in \mathbb{H}\text{ satisfies }J^2=-1 \big\}.\nonumber
	\end{align}
	This identification of eigenvalues in equivalence classes provides an answer to the quaternionic eigenvalue problem that aligns with the classical noncommutative case: the matrix $A\in M_n(\mathbb{H})$ has exactly $n$ different eigenvalue classes (counting multiplicities), see \cite{Lee49} and \cite[Corollary~5.2]{Zhang97}. Before proceeding further, we note that one can equivalently write
	\begin{equation}
		\label{EQclassgeneral}
		[\lambda] = \big\{ \mu\in \mathbb{H}: s\mu=\lambda s\text{ for some }s\in \mathbb{H}\backslash\{0\}\big\}.
	\end{equation}
	This description will be relevant in the general Clifford algebra case (see Section~\ref{SECclasses}).

	The question of finding these eigenvalue classes is solved as follows. Given $v\in \mathbb{H}^n$, writing $A=A_1+A_2 j$ and $v=v_1+v_2j$ with $A_k\in M_n(\mathbb{C})$ and $v_k\in\mathbb{C}^n$, for $\lambda\in \mathbb{C}$ the identity $Av =v\lambda$ is equivalent to 
	\begin{equation}
		\label{EQquatprob}
		\begin{pmatrix}
			A_1 & A_2 \\
			-\overline{A_2} & \overline{A_1}
		\end{pmatrix}
		\begin{pmatrix}
			v_1 \\ \overline{v_2}
		\end{pmatrix}
		=
		\lambda\begin{pmatrix}
			v_1 \\ \overline{v_2}
		\end{pmatrix}.
	\end{equation}
	This identity only involves complex matrices and vectors. Thus, the original quaternionic eigenvalue problem is reduced to a classical complex eigenvalue problem. 
	
	The companion map giving rise to the matrix in \eqref{EQquatprob}
	\begin{align}
		\label{EQcompanionmap}\chi\colon M_{r, s}(\mathbb{H})&\to M_{2r, 2s}(\mathbb{C})\\
		A&\mapsto  \begin{pmatrix}
			A_1 & A_2 \\
			-\overline{A_2} & \overline{A_1} 
		\end{pmatrix}=\chi(A)\nonumber
	\end{align}
	is an algebra isomorphism (onto its image). The matrix $\chi(A)$ is called 
	the companion matrix of $A$, and it captures its noncommutative nature. The relation between the eigenvalues of $\chi(A)$ and those of $A$ is the following: the $2n$ complex eigenvalues of $\chi(A)$ appear in conjugate pairs (i.e., $\lambda\in \mathbb{C}$ is an eigenvalue of  $\chi(A)$ if and only if $\overline{\lambda}$ is). Each conjugate pair of eigenvalues $\lambda, \overline{\lambda}$ of $\chi(A)$ generates an eigenvalue class $[\lambda]$ of the original matrix $A$, and $\lambda, \overline{\lambda}$ are precisely the only purely complex numbers in the class $[\lambda]$ (generating exactly $n$ eigenvalue classes for $A$). 
	
	The complex eigenvalues of $A$ with positive imaginary part are called the standard eigenvalues of $A$ and are denoted by $\widehat{\mu}_1(A),\ldots , \widehat{\mu}_n(A)$  (counting multiplicities and without assuming any particular order). In this case, the eigenvalues of $\chi (A)$ are precisely $\widehat{\mu}_1(A),\overline{\widehat{\mu}_1(A)},\ldots , \widehat{\mu}_n(A), \overline{\widehat{\mu}_n(A)}$.
	
	Summarizing, the $n$-dimensional quaternionic eigenvalue problem is equivalent to a $2n$-dimensional complex eigenvalue  problem, and the eigenvalues of $A\in M_n(\mathbb{H})$ are characterized in terms of the non-invertibility of the (complex) finite-dimensional linear operator $\chi(A)-\lambda\I_{2n}$, for which all the classical tools in the commutative setting become available.

	However, it is worth noting that one can characterize the right eigenvalues of $A\in M_n(\mathbb{H})$ in terms of the invertibility of a purely quaternionic operator (i.e., without passing to the companion matrix). Such an operator is quadratic in $A$ (in contrast with the classical case or as in the case of quaternionic left eigenvalues, characterized by the non-invertibility of the operator $A-\lambda \I_n$ \cite{wood}). This is hinted by the companion matrix of $A$. Indeed, assume that $A$ has an eigenvalue $\lambda\in \mathbb{H}\backslash \mathbb{R}$ and let $\mu,\overline{\mu}\in \mathbb{C}$ be the associated complex eigenvalues in the class $[\lambda]$ (i.e., the complex linear operators $\chi(A)-\mu\I_{2n}$ and $\chi(A)-\overline{\mu}\I_{2n}$ are noninvertible). Consider the operator
	\[
	\mathcal{C}_\mu (A):=\big(\chi(A)-\mu\I_{2n}\big)\big(\chi(A)-\overline{\mu}\I_{2n}\big) = \chi(A)^2-2\textrm{Re}(\mu)\chi(A)+|\mu|^2\I_{2n},
	\]
	which is also noninvertible. Since the companion map $\chi$ is an algebra isomorphism onto its image, the quaternionic linear operator
	\[
	\chi^{-1}\big(\mathcal{C}_\mu (A)\big) =A^2-2\textrm{Re}(\mu)A+|\mu|^2\I_{n}=A^2-2\textrm{Re}(\lambda)A+|\lambda|^2\I_{n}=\mathcal{Q}_{\lambda}(A)
	\]
	is noninvertible and in fact, this operator is invariant under the choice of the representative in $[\lambda]$. This naturally aligns with the $S$-spectrum (for infinite dimensional operators),
	\[
	\sigma_S(T)=\big\{\lambda\in \mathbb{H}: T^2- 2 {\rm Re}(\lambda)T+|\lambda|^2I \text{ is not invertible as a bounded operator}\big\},
	\]
	as discussed in the introduction.

	\subsection{The right eigenvalue problem in $\cl_{0,3}$}\label{subsec3.2}
	
	The eigenvalue problem in $\mathbb{H}\cong \cl_{0,2}$ can be solved by reducing it to an equivalent problem in $\mathbb{C}\cong \cl_{0,1}$ by the fact that any eigenvalue $\lambda\in \mathbb{H}$ of $A\in M_n(\mathbb{H})$ is associated to a complex eigenvalue $s^{-1}\lambda s\in \mathbb{C}$ in the class $[\lambda]$, and these complex eigenvalues are found via the companion matrix $\chi(A)$. Thus, it is natural to ask if, in general, an eigenvalue problem in $\cl_{0,n}$ can be reduced to an equivalent eigenvalue problem in $\cl_{0,n-1}$. This is not the case, as we now show for the Clifford algebra $\cl_{0,3}$. Consider the one-dimensional eigenvalue problem
	\[
	e_{123}v = v\lambda.
	\]
	Before proceeding further, we note that the condition whether there exists an invertible element $s\in \cl_{0,3}$  such that $\mu=s^{-1}\lambda s\in \cl_{0,2}$ is too restrictive (due to the existence of zero divisors in higher dimensional Clifford algebras). One may consider the more general condition 
	\[
	s\mu = \lambda s,
	\]
	which is equivalent to $\mu=s^{-1}\lambda s$ in case $s$ is invertible (cf. \eqref{EQclassgeneral}). If $v$ happens to be invertible, since $e_{123}\in\text{cen}(\cl_{0,3})$ is central, the only solution to the eigenvalue problem is $\lambda=v^{-1}e_{123}v=e_{123}\not\in \cl_{0,2}$.

	However, taking into account that  the Clifford algebra $ \cl_{0,3}$ is isomorphic to the direct sum of two subalgebras, each isomorphic to $ \mathbb{H}$, we can still rely in the quaternionic eigenvalue problem to obtain a full solution to the eigenvalue problem in $\cl_{0,3}$. Indeed, rewriting the identity $Av=v\lambda$ as
	\begin{align}\label{EQeigprobcl03}
		Av= (A^+f^++A^-f^-)(v^+f^++v^-f^-)=(v^+f^++v^-f^-) (\lambda^+f^++\lambda^-f^-)=v\lambda,
	\end{align}
	and taking into account the properties of the projector pair, we obtain
	\[
	A^+v^+f^+ + A^-v^-f^- =v^+\lambda^+f^+ + v^-\lambda^-f^-.
	\]
	Multiplying by either $f^+$ or $f^-$ on both sides yields two different equalities, namely $A^+v^+f^+ = v^+\lambda^+f^+$ and $A^-v^-f^- = v^-\lambda^-f^-$, which, in turn, are equivalent to the system
	\begin{align}
		\label{EQevprobr03}
		\begin{cases}
			A^+v^+=v^+\lambda^+,\\
			A^-v^-=v^-\lambda^-.
		\end{cases}
	\end{align}
	Thus, $Av=v\lambda$ if and only if \eqref{EQevprobr03} (we have only proved one directon, but it is easy to see that \eqref{EQevprobr03} can  ``reconstruct''  equality \eqref{EQeigprobcl03}), and the latter consists of two independent quaternionic right eigenvalue problems (since $\mathbb{H}\simeq \cl_{0,2}$).  An important feature of this case is that any eigenvalue $\lambda$ of $A$ is of the form $\lambda = \lambda^+f^++\lambda^-f^-$, where either $A^+v^+=v^+\lambda^+$  or $A^-v^-=v^-\lambda^-$, but importantly, both equalities need not be satisfied simultaneously. Indeed, assume without loss of generality that $A^+v^+=v^+\lambda^+$ holds for some nonzero $v^+$. Then, setting $v^-=0$, one has for every $\lambda^-\in \cl_{0,3}f^-$,
	\[
	Av = A^+v^+f^+ = v^+\lambda^+f^+=v^+f^+(\lambda^+f^++\lambda^-f^-) = v\lambda.
	\]
	In other words, the two independent eigenvalue problems in \eqref{EQevprobr03} yield solutions of the form $\lambda^+f^++\cl_{0,3}f^-$ (resp. $\lambda^-f^-+\cl_{0,3}f^+$), according to whether the first (resp. second) equation of \eqref{EQevprobr03} holds with nonzero $v^+$ (resp. $v^-$). Thus, $\lambda^+f^++\lambda^-f^-\in\cl_{0,3}$ is an eigenvalue of $A$ if and only if at least one of the operators
	\[
	(A^+)^2-2\textrm{Re}(\lambda^+)A^++|\lambda^+|^2\I_{n}\qquad \text{or}\qquad (A^-)^2-2\textrm{Re}(\lambda^-)A^-+|\lambda^-|^2\I_{n}
	\]
	is noninvertible, or equivalently, if the operator
	\[
	\big((A^+)^2-2\textrm{Re}(\lambda^+)A^++|\lambda^+|^2\I_{n}\big)\big((A^-)^2-2\textrm{Re}(\lambda^-)A^-+|\lambda^-|^2\I_{n}\big)
	\]
	is noninvertible. We emphasize that the latter is of degree 4 in $A^+,A^-$.
	
	\subsection{The right eigenvalue problem in $\cl_{0,4}$}\label{subsec3.3}
	
	After reducing the eigenvalue problem in $\cl_{0,3}$ to two independent quaternionic eigenvalue problems, it is natural to wonder whether this reduction is possible in higher dimensional algebras, potentially leading to an iterative method for treating the general case. As seen in the previous subsection, such a reduction relies on the existence of a projector pair. While it is still possible to decompose this algebra with respect to $f^\pm = \tfrac{1}{2}(1 \pm e_{123})$, so that\footnote{One could alternatively choose $g^\pm = \frac{1}{2}(1 \pm e_{1234})$, or more generally any element of the form $\frac{1}{2}(1 \pm x)$ with $x^2 = 1$. See \cite{Lounesto87}.} $\cl_{0,4}=\cl_{0,4}f^+ \oplus \cl_{0,4}f^-$, the fact that $f^\pm$ is not a projector pair in $\cl_{0,4}$ makes this reduction technique (leading to the system \eqref{EQevprobr03} or an analogous one) impossible. Thus, more generally, such a technique does not extend to arbitrary Clifford algebras.  We illustrate this in the case of $\cl_{0,4}$. 
	In this case $f^\pm$ are not central (and in fact are not units in $\cl_{0,4}f^\pm$). Thus, the right eigenvalue problem 
	\[
	Av= (A^+f^++A^-f^-)(v^+f^++v^-f^-)=(v^+f^++v^-f^-) (\lambda^+f^++\lambda^-f^-)=v\lambda,
	\]
	leads to a coupled system
	\begin{align}\label{EQsystemcl04}
		\begin{cases}
			(A^+f^+ + A^-f^-)v^+f^+ = (v^+f^+ + v^-f^-)\lambda^+f^+, \\
			(A^+f^+ + A^-f^-)v^-f^- = (v^+f^+ + v^-f^-)\lambda^-f^-,
		\end{cases}
	\end{align}
	upon multiplication by $f^\pm$ from the right. This system cannot be further decomposed in general. In other words, unlike~\eqref{EQevprobr03}, the problem cannot be reduced to further independent eigenvalue problems in subalgebras. In fact, it would be desirable that the system \eqref{EQsystemcl04} further decomposed into 
	\begin{align}
		\label{badsystem}
		\begin{cases}
			A^+f^+ v^+f^+ = v^+f^+ \lambda^+f^+, \\
			A^-f^- v^+f^+ = v^-f^- \lambda^+f^+, \\
			A^+f^+ v^-f^- = v^+f^+ \lambda^-f^-, \\
			A^-f^- v^-f^- = v^-f^- \lambda^-f^-,
		\end{cases}
	\end{align}
	analogously as in the $\cl_{0,3}$ case. An example showing that in general this is not possible in $\cl_{0,4}$ is constructed as follows. Let $g^\pm = \tfrac{1}{2}(1 \pm e_{1234})$ and consider $A = g^+$. Then $v = g^-$ is a solution of the eigenvalue problem with eigenvalue $\lambda = 0$. It follows that
	\[
	A^+f^+ = g^+f^+, \quad A^-f^- = g^+f^-, \quad
	v^+f^+ = g^-f^+, \quad v^-f^- = g^-f^-, \quad
	\lambda^+ = \lambda^- = 0.
	\]
	Substituting into~\eqref{badsystem}, we obtain
	\begin{align*}
		\begin{cases}
			g^+f^+ g^-f^+ = 0, \\
			g^+f^- g^-f^+ = 0, \\
			g^+f^+ g^-f^- = 0, \\
			g^+f^- g^-f^- = 0,
		\end{cases}
	\end{align*}
	which is absurd. Indeed, a direct computation in the first equation shows that
	\[
	g^+f^+ g^-f^+ = -\tfrac{1}{8}(1 + e_4 - e_{123} + e_{1234}) \neq 0.
	\]
	
	This contradiction demonstrates that the projector-based reduction used in $\cl_{0,3}$ does not generalize to general Clifford algebras $\cl_{p,q}$ (or even $\cl_{0,q}$). However,  this reduction still works in any semisimple Clifford algebra, which we now discuss.

	\subsection{The right eigenvalue problem in semisimple Clifford algebras}\label{SUBSECsemisimpleeigprob}
	
	The right eigenvalue problem on semisimple Clifford algebras ($\cl_{p,q}$ with $p-q\equiv 1,5\mod 8$, cf. Table~\ref{TAB}) has a particular feature that allows a reduction to simple algebras, as outlined in Subection~\ref{subsec3.2} for $\cl_{0,3}$. Writing $\cl_{p,q}$ as a direct sum of two subalgebras, each isomorphic to the simple Clifford algebra $\cl_{p,q-1}$ (or $\cl_{p-1,0}$ if $q=0$; without loss of generality we assume that $q>0$), we can decompose the right eigenvalue problem accordingly with the help of the projector pair of $\cl_{p,q}$. Indeed, for a matrix \( A \in M_n(\cl_{p,q}) \), a vector $v\in(\cl_{p,q})^n$ and $\lambda\in\cl_{p,q}$, the decomposition \eqref{factor0} allows to rewrite the right eigenvalue problem $Av=v\lambda$ as
	\[
	(A^+f^++A^-f^-)(v^+f^++v^-f^-)=(v^+f^++v^-f^-) (\lambda^+f^++\lambda^-f^-),
	\]
	which, using the same arguments that relate \eqref{EQeigprobcl03} with \eqref{EQevprobr03},  yields the system
	\begin{align}\label{system1}
		\begin{cases}
			A^+v^+=v^+\lambda^+,\\
			A^-v^-=v^-\lambda^-.
		\end{cases}
	\end{align}
	Hence, we effectively separate the right eigenvalue problem into two independent right eigenvalue problems over the simple algebra $\cl_{p,q-1}$ (exactly as done in \eqref{EQevprobr03} for $\cl_{0,3}$). For convenience, we state this as a lemma. 
	\begin{lemma}\label{LEMsemisimple}
		Let $\cl_{p,q}$ be a semisimple Clifford algebra. The right eigenvalue problem $Av=v\lambda$ in $\cl_{p,q}$ can be factorized as the system of two independent right eigenvalue problems
		\[
		\begin{cases}
			A^+v^+=v^+\lambda^+,\\
			A^-v^-=v^-\lambda^-,
		\end{cases}
		\]
		over the simple algebras $\cl_{p,q-1}$ \textnormal{(}or $\cl_{p-1,0}$ whenever $q=0$\textnormal{)}.
	\end{lemma}
	Note that the crucial fact enabling the decomposition \eqref{system1} is that $f^\pm$ is a projector pair. In general, it is still possible to decompose a Clifford algebra $\cl_{p,q}$ into direct sums of subalgebras using primitive idempotents \cite{Lounesto87} (as done in Subsection~\ref{subsec3.3} in $\cl_{0,4}$). However, the fact that the primitive idempotents do not in general form a projector pair implies that no decomposition of the eigenvalue problem as in  \eqref{system1} is possible. 
	
	As we already observed in Subsection~\ref{subsec3.2} for $\cl_{0,3}$, the system in Lemma~\ref{LEMsemisimple} exhibits a certain degree of freedom in the choice of eigenvalues that is relevant in the sequel. Specifically, if $\lambda^+\in\sigma_R(A^+)$, then not only $\lambda^+f^+\in\sigma_R(A)$, but one also has $\lambda^+f^++\lambda^-f^-\in \sigma_R(A)$ for every $\lambda^-f^-\in \cl_{p,q}f^-$. This simply follows from the fact that if $\lambda^+\in\sigma_R(A^+)$, then $A^+v^+=v^+\lambda^+$ for some nonzero $v^+$, and choosing $v^-=0$ in the system \eqref{system1} yields $Av=v\lambda$ with $v=v^+f^++v^-f^-$ being a nonzero vector, as required in the eigenvalue problem. Clearly, one obtains an analogous statement by interchanging the roles of $\lambda^+$ and $\lambda^-$. Thus, we have the following.
	\begin{lemma}\label{LEMeigprobsemisimp}
		Let $\cl_{p,q}$ be a semisimple Clifford algebra and let $A\in M_n(\cl_{p,q})$. Then $\lambda\in\sigma_R(A)$ if and only if either $\lambda^+\in\sigma_R(A^+)$ or $\lambda^-\in\sigma_R(A^-)$, or both.
	\end{lemma}
	
\section{An equivalent generalized eigenvalue problem}\label{SECequivprob}

	The first step of our approach consists in reducing the right eigenvalue problem in Clifford algebras to a generalized eigenvalue problem in a division algebra determined by the underlying representation. In such a generalized eigenvalue problem, the original Clifford algebra eigenvalue $\lambda$ is transformed into a matrix over a division algebra, and the whole problem can be reinterpreted as a Sylvester equation. 
	
	\subsection{The Clifford right eigenvalue problem and the homogeneous Sylvester equation}  
	
	The first step in our approach consists in reducing the right eigenvalue problem $Av=v\lambda$ to a commutative (or quaternionic) generalized form of eigenvalue problem. This is possible thanks to the map $\varrho$ from Theorem~\ref{theREPbasic}.
	
	\begin{theorem}\label{theorem0}
		Consider a Clifford algebra $\cl_{p,q}$. Let $A\in M_n(\cl_{p,q})$ and $v\in (\cl_{p,q})^n$. Then 
		\[
		\lambda\in\sigma_R(A)\text{ if and only if } \varrho (A) \varrho(v) = \varrho(v) \rho(\lambda).
		\]
	\end{theorem}
	The proof readily follows from the compatibility of $\varrho$ with matrix multiplication and the equality $Av=v\lambda$. In other words, the eigenvalue problem is rewritten as the matrix equation
	\begin{equation}\label{repsystem}
		\varrho (A) \varrho(v) = \varrho(v) \rho(\lambda),
	\end{equation} 
	where both the ``eigenvalue" $\rho(\lambda)$ and the ``eigenvector" $\varrho(v)$ are matrices. Such an equation is closely related to the so-called Sylvester equation
	\[
	BY-YC=D,
	\]
	where $B,C$, and $D$ are given (complex) matrices and $Y$ is unknown. The Sylvester  equation is known to have a unique solution $Y$ if and only if $B$ and $C$ have no common eigenvalues \cite[\S 2.4.4]{Horn85}. In our context, \eqref{repsystem} can be seen as a homogeneous version of the Sylvester equation,
	\begin{equation}
		\label{EQsylveqclifford}
		\varrho (A) \varrho(v) - \varrho(v) \rho(\lambda)=0
	\end{equation}
	(in fact, the Sylvester equation was originally posed in homogeneous version \cite{sylvester1885}). However, in our case both $\rho(\lambda)$ and $\varrho(v)$ are unknown, whereas in the context of the  classical Sylvester equation $\rho(\lambda)$ is given. Nevertheless, for the eigenvalue problem we do not need to find the explicit nonzero solutions $\varrho(v)$ (i.e., the corresponding eigenvectors); it suffices to establish their existence. Thus, for Clifford algebras $\cl_{p,q}$ with underlying real or complex representation, the solution to the classical Sylvester equation yields infinitely many solutions $\varrho(v)$ for \eqref{EQsylveqclifford} if and only if $\varrho(A)$ and $\rho(\lambda)$ have a common eigenvalue (we state formally in Corollary~\ref{THM}).

	However, in general, equation~\eqref{repsystem} involves quaternionic matrices (precisely when the underlying Clifford algebra $\cl_{p,q}$ satisfies $p-q\equiv 4,5,6 \mod 8$, see Table~\ref{TAB}). In these cases, applying the companion map \eqref{EQcompanionmap} on both sides of \eqref{repsystem} we completely reduce the Clifford eigenvalue problem $Av=v\lambda$ to a complex eigenvalue problem, namely
	\begin{equation}
		\label{EQeigprobcomplex}
		\left\{
		\begin{aligned}
			\varrho(A)\,\varrho(v)
			&= \varrho(v)\,\rho(\lambda),
			&& \text{if } p-q \not\equiv 4,5,6 \pmod{8}, \\
			\chi \big(\varrho(A)\big)\,\chi\!\big(\varrho(v)\big)
			&= \chi\big(\varrho(v)\big)\,\chi\big(\rho(\lambda)\big),
			&& \text{if } p-q \equiv 4,5,6 \pmod{8},
		\end{aligned}
		\right.
	\end{equation}
	However, solving the complex Sylvester equation  $\chi\big(\varrho(v)\big)Y =Y \chi\big(\rho(\lambda)\big)$ does not gurantee that $X$ belongs to the image of $\chi$ (necessary for \eqref{repsystem} to hold with $v\in \mathbb{H}^{kn}$). We show that the quaternionic homogeneous Sylvester equation has a similar framework as that of the classical one.
	\begin{lemma}\label{LEMquatsylvester}
		Let $B\in M_n(\mathbb{H})$ and $C\in M_k(\mathbb{H})$. The quaternionic homogeneous Sylvester equation
		\[
		AY-YB=0
		\]
		has infinitely many solutions $Y\in M_{n, k}(\mathbb{H})$ if and only if $B$ and $C$ have at least one common standard eigenvalue.
	\end{lemma}
	\begin{proof}
		The homogeneous quaternionic Sylvester equation is equivalent to $\chi(A) \chi(Y)-\chi(Y)\chi(B)=0$. For the homogeneous complex Sylvester equation
		\begin{equation}
			\label{EQsylvZ}
			\chi(A) Z-Z\chi(B)=0,
		\end{equation}
		one may find infinitely many solutions $Z\in M_{2n,2 k}(\mathbb{H})$ if and only if  $\chi(A)$ and $\chi(B)$ have a common eigenvalue, or equivalently, if and only if $A$ and $B$ have a common standard eigenvalue. In this case, let $Z$ be a solution and write, in block form,
		\[
		Z=\begin{pmatrix}
			Z_{11}&Z_{12}\\
			Z_{21} & Z_{22}
		\end{pmatrix}.
		\]
		with each $Z_{\ell m}\in M_{n,k}(\mathbb{H})$. We now show that each solution $Z$ may be used to construct a matrix $W\in M_{2n,2 k}(\mathbb{H})$ of the form $W=\chi(Y)$ for some $Y\in M_{n, k}(\mathbb{H})$ that solves the quaternionic Sylvester equation $AY-YB=0$. To this end, we observe that by writing $A=A_1+A_2j$ and $B=B_1+B_2j$ for complex matrices $A_\ell$ and $B_\ell$, the identity 
		\[
		\chi_A Z = 
		\begin{pmatrix}
			A_1 & A_2\\
			-\overline{A_2} & \overline{A_1}
		\end{pmatrix} 
		\begin{pmatrix}
			Z_{11} & Z_{12}\\
			Z_{21} & Z_{22}
		\end{pmatrix}
		=
		\begin{pmatrix}
			Z_{11} & Z_{12}\\
			Z_{21} & Z_{22}
		\end{pmatrix} 
		\begin{pmatrix}
			B_1 & B_2\\
			-\overline{B_2} & \overline{B_1}
		\end{pmatrix}
		=
		Z\chi_B
		\]
		is equivalent to the system
		\begin{equation}
			\label{EQsystem}
			\begin{cases}
				A_1Z_{11}+A_2Z_{21}= Z_{11}B_1 - Z_{12}\overline{B_2},\\
				-\overline{A_2}Z_{11}+\overline{A_1}Z_{21} = Z_{21}B_1 - Z_{22}\overline{B_2},\\
				A_1Z_{12}+A_2Z_{22} = Z_{11}B_2 + Z_{12}\overline{B_1},\\
				-\overline{A_2}Z_{12}+\overline{A_1}Z_{22} = Z_{21}B_2 + Z_{22}\overline{B_1}.
			\end{cases}
		\end{equation}
		We note that the matrix
		\[
		\widetilde{Z} =  \begin{pmatrix}
			\overline{Z_{22}} &  -\overline{Z_{21}}\\
			-\overline{Z_{12}} & \overline{Z_{11}}
		\end{pmatrix}
		\]
		is also a solution to the equation $\chi(A)\widetilde{Z}=\widetilde{Z}\chi(B)$, which is equivalent to the system
		\[
		\begin{cases}
			A_1\overline{Z_{22}}-A_2\overline{Z_{12}}= \overline{Z_{22}}B_1 +\overline{Z_{21}}\overline{B_2},\\
			-\overline{A_2}\overline{Z_{22}}-\overline{A_1}\overline{Z_{12}} = -\overline{Z_{12}}B_1 - \overline{Z_{11}}\overline{B_2},\\
			-A_1\overline{Z_{21}}+A_2\overline{Z_{11}} = \overline{Z_{22}}B_2  -\overline{Z_{21}}\overline{B_1},\\
			\overline{A_2}\overline{Z_{21}}+\overline{A_1}\overline{Z_{11}}= -\overline{Z_{12}}B_2 + \overline{Z_{11}}\overline{B_1}.
		\end{cases}
		\]
		Indeed, this system is clearly equivalent to \eqref{EQsystem}. Thus, the matrix 
		\[
		W=Z+\widetilde{Z} =   \begin{pmatrix}
			Z_{11}+\overline{Z_{22}} &  Z_{12}-\overline{Z_{21}}\\
			Z_{21}-\overline{Z_{12}} & \overline{Z_{11}}+Z_{22}
		\end{pmatrix}
		\]
		is also a solution to equation \eqref{EQsylvZ} and moreover is in the image of $\chi$. In other words, $Y=\chi^{-1}(W)$ solves the quaternionic homogeneous Sylvester equation $AY-YB=0$.
	\end{proof}

	In what follows we characterize when the corresponding Sylvester equations from \eqref{EQeigprobcomplex} have nontrivial solutions $\varrho(v)$ (resp. $\chi\big( \varrho(v)\big)$ in terms of vanishing determinants of appropriate matrices. To this end, we introduce the so-called vectorization operator $\textrm{vec}:M_{r, s}(\mathbb{K})\to M_{rs, 1}(\mathbb{K})$. It maps a matrix to a vector by stacking its columns, i.e. it maps the matrix $A=(a_{j\ell})_{1,1}^{r,s}$,  to the vector $\textrm{vec}(A)=(v_1,\dots, v_{rs})^T$ defined by
	\[
	v_k=a_{j\ell}, \qquad \text{ if } k=(\ell-1)r+j,
	\]
	where $\ell\in\{1,\dots ,s\}$ and $j\in \{1,\dots, r\}$. This operator is linear and satisfies the identity
	\begin{equation}\label{vectoprop}
		\textrm{vec}(ABC)=(C^T\otimes A)\textrm{vec} (B),
	\end{equation} 
	for any complex matrices $A,B$, and $C$ of suitable size (see, e.g., \cite{Roth47} or \cite{Hen80}). 
	
	\subsubsection{The case of simple Clifford algebras \textnormal{(}$p-q\equiv 0,2,3,4,6,7 \pmod{8}$\textnormal{)}}
	
	\begin{theorem}\label{THMmainsimple}
		Consider a simple Clifford algebra $\cl_{p,q}$  (i.e., $p-q\equiv 0,2,3,4,6,7 \pmod{8}$) and let $k$ denote the size of its spinor representation. For $A\in M_n(\cl_{p,q})$, $\lambda\in \cl_{p,q}$ is a right eigenvalue of $A$ if and only if 
		\begin{enumerate}[label=\textnormal{(\roman{*})}]
			\item in the case $p-q \not\equiv 4,6 \pmod{8}$, the complex matrix
			\[
			\I_{k}\otimes\varrho(A)-\rho(\lambda)^T\otimes \I_{nk}
			\]
			is noninvertible, or equivalently, $\det\big( \I_{k}\otimes\varrho(A)-\rho(\lambda)^T\otimes \I_{nk}\big)=0$;
			\item in the case $p-q \equiv 4,6 \pmod{8}$, the complex matrix
			\[
			\I_{2k}\otimes\chi{\varrho(A)}-(\chi\rho(\lambda))^T\otimes \I_{2nk}
			\]
			is noninvertible, or equivalently, $\det\big( \I_{2k}\otimes\chi{\varrho(A)}-(\chi\rho(\lambda))^T\otimes \I_{2nk}\big)=0$.
		\end{enumerate}
	\end{theorem}
	\begin{proof}
		
		We first prove the case $p-q \not\equiv 4,6 \pmod{8}$. Applying the vectorization operator to \eqref{repsystem}, we obtain
		\begin{align*}
			\textrm{vec}(\varrho(A)\varrho(v)-\varrho(v)\rho(\lambda))=\textrm{vec}(0).
		\end{align*} 
		Rewriting this equation as 
		\begin{align*}
			\textrm{vec}(\varrho(A)\varrho(v)\I_k)-\textrm{vec}(\I_{nk}\varrho(v)\rho(\lambda))=\textrm{vec}(0),
		\end{align*} 
		identity \eqref{vectoprop} yields the complex homogenous system
		\begin{align}
			(\I_{k}\otimes\varrho(A))\textrm{vec}(\varrho(v))-(\rho(\lambda)^T\otimes \I_{nk})\textrm{vec}(\varrho(v)) = (\I_{k}\otimes\varrho(A)-\rho(\lambda)^T\otimes \I_{nk})\textrm{vec}(\varrho(v))=\textrm{vec}(0).\label{EQsolutionvec}
		\end{align}
		which admits nontrivial solutions $\textrm{vec}(\varrho(v))$ if and only if 0 is an eigenvalue of $\I_{k}\otimes\varrho(A)-\rho(\lambda)^T\otimes \I_{nk}$, i.e., if such a matrix is noninvertible, or equivalently, if and only if 
		\[
		\det\big(\I_{k}\otimes\varrho(A)-\rho(\lambda)^T\otimes \I_{nk}\big)=0.
		\]
		To conclude the proof we recall that both $\rho$ and $\varrho$ are bijective, since $\cl_{p,q}$ is a simple algebra. This guarantees the existence of a nonzero $v\in (\cl_{p,q})$ (reconstructed from the solution $\textrm{vec}(\varrho(v))$ to \eqref{EQsolutionvec}) for which $Av=v\lambda$ holds.
		
		For the case $p-q \equiv 4,6 \pmod{8}$, applying the companion map to the equation $\varrho(A)\varrho(v)-\varrho(v)\rho(\lambda)=0$, a similar argument as above yields the complex homogeneous system
		\begin{align*}
			(\I_{2k}\otimes \chi\varrho(A))\textrm{vec}(\chi\varrho(v))-(\chi\rho(\lambda)^T\otimes \I_{2nk})\textrm{vec}(\chi\varrho(v))
			&= (\I_{2k}\otimes \chi\varrho(A)-\chi\rho(\lambda)^T\otimes \I_{2nk})\textrm{vec}(\chi\varrho(v))\\
			&=\textrm{vec}(0),
		\end{align*}
		analogous to \eqref{EQsolutionvec}. However, in this case the argument is more delicate, since $\varrho$ is bijective but the companion map $\chi$ is not. In other words, the existence of solutions $w$ of the latter homogeneous system does not guarantee that they are of the form $w=\textrm{vec}(\chi\varrho(v))$ for some $v\in \cl_{p,q}^n$. However, by Lemma~\ref{LEMquatsylvester}, $\chi\varrho(A)Y-Y\chi\rho(\lambda)=0$ admits infinitely many nonzero solutions if and only if it admits infinitely many nonzero solutions of the form $Y=\chi (W)$ for some $W\in M_{kn,k}(\mathbb{H})$. Since $\varrho$ is an isomorphism, this is equivalent to the existence of $v\in \cl_{p,q}^n$ such that $W=\varrho(v)$. We derive that the complex matrix
		\[
		\I_{2k}\otimes \chi\varrho(A)-\chi\rho(\lambda)^T\otimes \I_{2nk}
		\]
		is singular (and thus has zero determinant)  if and only if $\varrho(A)\varrho(v)-\varrho(v)\rho(\lambda)=0$ for some nonzero $v\in \cl_{p,q}^n$, concluding the proof.
	\end{proof}	
	
	\begin{remark}
		Theorem~\ref{theorem0} is not valid in general for semisimple Clifford algebras. Let $ p-q \not\equiv 5 \pmod{8}$ (the case $ p-q\equiv 5 \pmod{8}$ is argued analogously after application of the companion map). In this case there may exist nonzero vectors $u\in \mathbb{C}^{k^2n}$ such that
		\begin{equation}
			\label{EQcounterex}
			(\I_{k}\otimes\varrho(A)-\rho(\lambda)^T\otimes \I_{nk}) u=0,
		\end{equation}
		but such that $u\neq \textrm{vec}(\varrho(v))$ for any $v\in (\cl_{p,q})^n$, since in semisimple Clifford algebras $\varrho$ is not surjective. For an explicit example, consider the Clifford algebra $\cl_{1,0}$ (see Example~\ref{EXrep10}) and the one-dimensional eigenvalue problem
		\[
		(3+e_1) v = v(3-e_1).
		\]
		Taking into account that
		\[
		\rho(3+e_1)=\varrho(3+e_1) = \begin{pmatrix}
			4 & 0 \\
			0& 2
		\end{pmatrix},\qquad 
		\rho(3-e_1)=\begin{pmatrix}
			2 & 0 \\
			0 & 4
		\end{pmatrix},
		\] 
		and writing $u=(a,b,c,d)^T$, \eqref{EQcounterex} reads as
		\[
		\left( \begin{pmatrix}
			4 & 0 & 0 & 0\\
			0 & 2 & 0 & 0\\
			0 & 0 & 4 & 0\\
			0 & 0 & 0 & 2
		\end{pmatrix}- \begin{pmatrix}
			2 & 0 & 0 & 0\\
			0 & 2 & 0 & 0\\
			0 & 0 & 4 & 0\\
			0 & 0 & 0 & 4
		\end{pmatrix}\right) \begin{pmatrix}
			a\\
			b\\
			c\\
			d
		\end{pmatrix} = \begin{pmatrix}
			2 & 0 & 0 & 0\\
			0 & 0 & 0 & 0\\
			0 & 0 & 0 & 0\\
			0 & 0 & 0 & 4
		\end{pmatrix} \begin{pmatrix}
			a\\
			b\\
			c\\
			d
		\end{pmatrix}  = 0.
		\]
		It is clear that any vector $u=(0,b,c,0)^T$ is a solution to this homogeneous system. However, such a vector cannot come from the image of $v\in \cl_{1,0}$ under $\varrho$. Indeed, taking the inverse of the vectorization operation (onto $2\times 2$ real matrices), we have
		\[
		\textrm{vec}^{-1}( u )= \begin{pmatrix}
			0 & b\\
			c & 0
		\end{pmatrix},
		\]
		which is not in the image of $ \cl_{1,0}$ under $\varrho$, as such an image contains only diagonal matrices. Equivalently, one may readily check without passing to representations that for $v=v_0+v_1e_1$, the equality $(3+e_1) v = v(3-e_1)$ implies $v_0=v_1=0$.
	\end{remark}
	
	\subsubsection{The case of semisimple Clifford algebras \textnormal{(}$p-q\equiv 1,5 \pmod{8}$\textnormal{)}}
	
	For semisimple algebras, the characterization of eigenvalues is obtained by the combination of Lemma~\ref{LEMeigprobsemisimp} for decomposing the algebra into two simple algebras, together with Theorem~\ref{THMmainsimple}, applied to each simple component independently. We recall that the size $k$ of a spinor representation of a semisimple Clifford algebra is always even (cf. Table~\ref{TAB}).
	\begin{theorem}\label{THMmainsemisimple}
		Consider a semisimple Clifford algebra $\cl_{p,q}$  (i.e., $p-q\equiv 1,5 \pmod{8}$) and let $k$ denote the size of its spinor representation. For $A\in M_n(\cl_{p,q})$, $\lambda\in \cl_{p,q}$ is a right eigenvalue of $A$ if and only if 
		\begin{enumerate}[label=\textnormal{(\roman{*})}]
			\item in the case $ p-q \equiv 1 \pmod{8}$, at least one of the two real matrices
			\[
			\I_{\frac{k}{2}}\otimes\varrho^+(A^+)-\rho^+(\lambda^+)^T\otimes \I_{\frac{nk}{2}}\qquad \text{or}\qquad \I_{\frac{k}{2}}\otimes\varrho^-(A^-)-\rho^-(\lambda^-)^T\otimes \I_{\frac{nk}{2}}
			\]
			is noninvertible, or equivalently, 
			\[
			\det \Big(	\I_{\frac{k}{2}}\otimes\varrho^+(A^+)-\rho^+(\lambda^+)^T\otimes \I_{\frac{nk}{2}}\Big) \cdot
			\det \Big(	\I_{\frac{k}{2}}\otimes\varrho^-(A^-)-\rho^-(\lambda^-)^T\otimes \I_{\frac{nk}{2}}\Big)=0;
			\]
			\item in the case $p-q \equiv 5 \pmod{8}$,  at least one of the two complex matrices
			\[
			\I_{k}\otimes \chi\big(\varrho^+(A^+)\big)-\chi\big(\rho^+(\lambda^+)\big)^T\otimes \I_{nk}\qquad \text{or}\qquad \I_{k}\otimes\chi\big(\varrho^-(A^-)\big)-\chi\big(\rho^-(\lambda^-)\big)^T\otimes \I_{nk}
			\]
			is noninvertible, or equivalently, 
			\[
			\det \Big( \I_{k}\otimes \chi\big(\varrho^+(A^+)\big)-\chi\big(\rho^+(\lambda^+)\big)^T\otimes \I_{nk}\Big) \cdot \det \Big(  \I_{k}\otimes\chi\big(\varrho^-(A^-)\big)-\chi\big(\rho^-(\lambda^-)\big)^T\otimes \I_{nk}\Big)=0.
			\]
		\end{enumerate}
	\end{theorem}
	\begin{proof}
		Let us assume first that $\lambda\in \cl_{p,q}$ is an eigenvalue of $A$. By Lemma~\ref{LEMeigprobsemisimp}, at least one of the equalities
		\[
		\begin{cases}
			A^+v^+=v^+\lambda^+,\\
			A^-v^-=v^-\lambda^-,
		\end{cases}
		\]
		holds with nonzero $v^+$ or $v^-$. Let us assume that the first inequality holds  with nonzero $v^+$. In this case, $\lambda^+$ is an eigenvalue of $A^+$ in the algebra $\cl_{p,q-1}$ (or $\cl_{p-1,q}$ if $q=0$), which is a simple algebra. Thus, by Theorem~\ref{THMmainsimple}, the matrix
		\begin{equation}
			\label{EQmatsemisimp+}
			\begin{cases}
				\I_{\frac{k}{2}}\otimes\varrho^+(A^+)-\rho^+(\lambda^+)^T\otimes \I_{\frac{nk}{2}},&\text{if }p-q\equiv 1\pmod{8},\\
				\I_{k}\otimes \chi\big(\varrho^+(A^+)\big)-\chi\big(\rho^+(\lambda^+)\big)^T\otimes \I_{nk}, &\text{if }p-q\equiv 5 \pmod{8}.
			\end{cases}
		\end{equation}
		is noninvertible. On the other hand, if the equality $A^{-}v^-=v^-\lambda^-$ holds with nonzero $v^-$, the matrix
		\begin{equation}
			\label{EQmatsemisimp-}
			\begin{cases}
				\I_{\frac{k}{2}}\otimes\varrho^-(A^-)-\rho^-(\lambda^-)^T\otimes \I_{\frac{nk}{2}},&\text{if }p-q\equiv 1\pmod{8},\\
				\I_{k}\otimes \chi\big(\varrho^-(A^-)\big)-\chi\big(\rho^-(\lambda^-)\big)^T\otimes \I_{nk}, &\text{if }p-q\equiv 5 \pmod{8}.
			\end{cases}
		\end{equation}
		is noninvertible. This concludes the proof of one direction. For the reverse direction, assume without loss of generality that either of the involved matrices is noninvertible. Since they are matrices with elements in the simple algebra  $\cl_{p,q-1}$ (or $\cl_{p-1,q}$ if $q=0$), Theorem~\ref{THMmainsimple} implies that there exists $v^+\in \cl_{p,q-1}^n$ (or $\cl_{p-1,q}$ if $q=0$) such that $A^+v^+=v^+\lambda^+$. Thus, the equality $Av=v\lambda$ holds in $\cl_{p,q}$ by setting $v^-=0$. An analogous argument applies if the matrix from \eqref{EQmatsemisimp-} is noninvertible interchanging the roles of $v^+$ and $v^-$.
	\end{proof}
	
	\subsection{Representation Invariance} \label{SUBSECinvariance}
	
	Before proceeding further, it is necessary to verify that the above statements (namely, Theorems~\ref{THMmainsimple}~and~\ref{THMmainsemisimple}) are independent of the choice of the representation $\rho$. 
	
	\begin{theorem}\label{THMrepinvariance}
		For a matrix $A\in M_n(\cl_{p,q})$, the set of right eigenvalues $\sigma_R(A)$ of $A$ obtained from Theorem~\ref{THMmainsimple} (or Theorem~\ref{THMmainsemisimple}) is independent of the choice of the representation $\rho$.
	\end{theorem}
	
	\begin{proof}
		As discussed in Subsection~\ref{Repequiv}, the spinor representations of $\cl_{p,q}$ are unique up to equivalence except for the signatures with $p-q\equiv 3,7 \mod 8$, where there are two unique up to equivalence nonequivalent representations (in this case they are conjugate of each other). Let $\rho$ and $\sigma$ be two equivalent representations and let $F$ be the isomorphism intertwining them, i.e., such that $\rho = F \sigma F^{-1}$. Denoting by $\varsigma$ the map induced by $\sigma$ via Theorem~\ref{theREPbasic}, we have
		\begin{equation}\label{equivalence}
			\varrho(A) = (F\otimes \I_n) \varsigma(A) (F^{-1}\otimes \I_n).
		\end{equation}
		Since the maps $F\otimes \I_n$ and $F\otimes 1$ are invertible (with inverses $F^{-1}\otimes \I_n$ and $F^{-1}\otimes 1$, respectively), the system \eqref{repsystem} may be rewritten as
		\[
		(F^{-1}\otimes \I_n)\varrho(A)(F\otimes \I_n)\,(F^{-1}\otimes \I_n)\varrho(v)(F\otimes 1) = (F^{-1}\otimes \I_n)\varrho(v)(F\otimes 1)\,(F^{-1}\otimes 1)\rho(\lambda)(F\otimes 1),
		\]
		or equivalently,
		\[
		\varsigma(A) \varsigma(v) = \varsigma(v)\sigma(\lambda).
		\]
		Thus, applying Theorem~\ref{THMmainsimple} (or Theorem~\ref{THMmainsemisimple}), we get the same set of right eigenvalues for either of the representations $\rho$ or $\sigma$. Finally, it is left to discuss the case of two inequivalent representations for the signatures $p-q\equiv 3,7\mod 8$. Without loss of generality we can restrict ourselves to two representations that are conjugate of each other (any general inequivalent representation in such algebras may be written as a composition of an equivalent representation and a conjugation). In this case, letting $\sigma = \bar{\rho}$, we have, by definition, $\varsigma(x)  = \overline{\varrho(x)}$, and hence, the equality of complex-valued matrices
		\[
		\varrho(A)\,\varrho(v) = \varrho(v)\,\rho(\lambda)
		\]
		clearly holds if and only if 
		\[
		\overline{\varrho(A)}\,\overline{\varrho(v)} = \overline{\varrho(v)}\,\overline{\rho(\lambda)},\quad \text{or equivalently},\quad \varsigma(A)\,\varsigma(v)  =\varsigma(v)\, \sigma(\lambda),
		\]
		and the conclusion follows from Theorem~\ref{THMmainsimple} (or Theorem~\ref{THMmainsemisimple}).
	\end{proof}
			
\section{Characteristic pencils and characteristic polynomials of Clifford algebra-valued matrices}\label{sectioncharacteristic operator}
	
	In the previous section we characterized the right spectrum of $A\in M_n(\cl_{p,q})$ in terms of the noninvertibility of a certain linear operator (generalizing the classical $A-\lambda\I_n$)  that depends on the signature of the underlying Clifford algebra. Equivalently, we found the matrix pencil
	\begin{align*}
		R_{p,q}(A,\cdot)\colon \cl_{p,q}&\to M_{kn}(\mathbb{K})\\
		\lambda& \mapsto R_{p,q}(A,\lambda) 
	\end{align*}
	(with $k$ being the size of spinor representation of $\cl_{p,q}$ and $\mathbb{K}=\mathbb{R},\mathbb{C}$ depending on the signature), so that
	\[
	\sigma_R(A)=\big\{\lambda\in\cl_{p,q}: R^{p,q}(A,\lambda) \text{ is noninvertible}\big\}.
	\]
	In what follows we refer to $R_{p,q}(A,\lambda)$ as the \textit{characteristic pencil} of $A$. The following statement summarizes the results of the previous section.
	\begin{theorem}\label{THMcharpencil}
		Let $A\in M_n(\cl_{p,q})$ and let $k$ denote the size of the spinor representation $\rho$ of $\cl_{p,q}$. The characteristic pencil $R_{p,q}(A,\lambda)$ of $A$ takes the following form, depending on $p-q \mod 8$:
		\begin{itemize}
			\item for $p-q\equiv 0,2,3,7\mod 8$,
			\[
			R_{p,q}(A,\lambda)= \I_{k}\otimes\varrho(A)-\rho(\lambda)^T\otimes \I_{nk};
			\] 
			\item for $p-q\equiv 4,6\mod 8$, 
			\[
			R_{p,q}(A,\lambda)= \I_{2k}\otimes\chi{\varrho(A)}-(\chi\rho(\lambda))^T\otimes \I_{2nk};
			\]
			\item for $p-q\equiv 1\mod 8$,
			\[
			R_{p,q}(A,\lambda)= \Big(\I_{\frac{k}{2}}\otimes\varrho^+(A^+)-\varrho^+(\lambda^+)^T\otimes \I_{\frac{nk}{2}}\Big)\Big(\I_{\frac{k}{2}}\otimes\varrho^-(A^-)-\varrho^-(\lambda^-)^T\otimes \I_{\frac{nk}{2}}\Big);
			\]
			\item for $p-q\equiv 5 \mod 8$,
			\[
			R_{p,q}(A,\lambda)= \big( \I_{k}\otimes\chi\varrho^+(A^+)-(\chi\varrho^+(\lambda^+))^T\otimes \I_{nk}\big)\big(\I_{k}\otimes\chi\varrho^-(A^-)-(\chi\varrho^-(\lambda^-))^T\otimes \I_{nk}\big).
			\]
		\end{itemize}
		In all cases, $\lambda\in \sigma_R(A)$ if and only if $R_{p,q}(A,\lambda)$ is noninvertible.
	\end{theorem}
	
	Of course, the determinant of the characteristic pencil of a matrix gives rise to an analog of the classical characteristic polynomial. We postpone the corresponding discussion to Subsection~\ref{charpoly} below. 
	
	The aim of this section is two-fold. First, we show that the right eigenvalues of $A$ can be naturally reconstructed from the eigenvalues of $\varrho(A)$. To this end, we find simple explicit expressions for $|R_{p,q}(A,\lambda)|$ and their dependence both on $\varrho(A)$ and on $\rho(\lambda)$. Such expressions are used to define corresponding characteristic polynomials in Clifford algebras. Secondly, we aim to use the obtained expressions for  $R_{p,q}(A,\lambda)$ to recover Clifford algebra-valued matrix pencils
	\begin{align*}
		\mathcal{R}_{p,q}(A,\cdot)\colon \cl_{p,q}&\to M_{n}(\cl_{p,q}),\\
		\lambda& \mapsto \mathcal{R}_{p,q}(A,\lambda) ,
	\end{align*}
	in such a way that the invertibility of the linear map $R_{p,q}(A,\lambda)\in M_{kn}(\mathbb{K})$ is characterized in terms of the invertibility of $\mathcal{R}_{p,q}(A,\lambda) \in M_{n}(\cl_{p,q})$. For instance, as already discussed in Section~\ref{sec:3}, in $\cl_{0,2}$ and $\cl_{0,3}$ one has
	\begin{align}
		\mathcal{R}_{0,2}(A,\lambda)& =  \mathcal{Q}_\lambda(A) = A^2-2\textrm{Re}(\lambda)A+|\lambda|^2\I_{n} ,\label{EQpencil02}\\
		\mathcal{R}_{0,3}(A,\lambda)& =  \big((A^+)^2+2\textrm{Re}(\lambda^+)A^++|\lambda^+|^2\I_{n}\big)\big((A^-)^2+2\textrm{Re}(\lambda^-)A^-+|\lambda^-|^2\I_{n}\big)\label{EQpencil03}.
	\end{align}
	\begin{remark}
		Note that \eqref{EQpencil02} and \eqref{EQpencil03} are not linear in $A$ (or $A^{\pm}$), but rather polynomial. More generally, the corresponding formulae for $	\mathcal{R}_{p,q}(A,\lambda)$ in general signatures involve powers of $A$ that increase with the size $k$ of the underlying representation (see Definition~\ref{DEFpencilsclifalg} and Corollary~\ref{CORcharacCA}).
	\end{remark}
			
	\subsection{Formulae for the determinants of the characteristic pencils $R_{p,q}(A,\lambda)$}
	
	We now derive the formulae for the determinants of the characteristic pencils $R_{p,q}(A,\lambda)$ given in Theorem~\ref{THMcharpencil}. It is clear that we need to distinguish the different cases according to the signature of the underlying Clifford algebra. 
	
	First, we introduce and recall necessary notation. For a matrix $B\in M_n(\mathbb{C})$, let $\mu_1(B),\ldots , \mu_n(B)$ denote its  eigenvalues (counting multiplicities), where no particular order is assumed. On the other hand, we recall that for a matrix $C\in M_n(\mathbb{H})$, its standard eigenvalues are denoted by $\widehat{\mu}_1(C),\ldots , \widehat{\mu}_n(C)$ (so that the eigenvalues of $\chi (C)$ are precisely $\widehat{\mu}_1(C),\overline{\widehat{\mu}_1(C)},\ldots , \widehat{\mu}_n(C), \overline{\widehat{\mu}_n(C)}$; cf Subsection~\ref{SUBSECeigprobquaternion}).
	
	We start with the case $p-q\equiv 0,2,3,7\mod 8$.
	
	\begin{theorem}\label{veryimportant1}
		Let $p-q\equiv 0,2,3,7\mod 8$, $A\in M_n(\cl_{p,q})$, and let $k$ denote the size of the spinor representation $\rho$ of $\cl_{p,q}$. For any $\lambda\in\cl_{p,q}$, the identity
		\begin{align*}
			\det\big(\I_{k}\otimes\varrho(A)-\rho(\lambda)^T\otimes \I_{nk}\big)&=\det\bigg(\prod_{m=1}^{k} \big(\varrho(A)-\mu_m\big(\rho(\lambda)^T\big)\I_{nk}\big)\bigg)\\
			& = \prod_{m=1}^k \det\Big( \varrho(A)-\mu_m\big(\rho(\lambda)\big)\I_{nk}\Big)
		\end{align*} 
		holds.
	\end{theorem}
	\begin{proof}
		Since $\rho(\lambda)^T$ is a complex matrix, it admits a Jordan normal form $J\in M_{k}(\mathbb{C})$, i.e., there exists an invertible matrix $P\in M_{k}(\mathbb{C})$ such that 
		\[
		\rho(\lambda)^T=PJP^{-1},
		\]
		where
		\[
		J=\begin{pmatrix}
			\mu_1\big(\rho(\lambda)\big)&\varepsilon_1&0&\dots &0\\
			0&\mu_2\big(\rho(\lambda)\big)&\varepsilon_2&\dots&0\\
			\vdots&\vdots&\vdots&\ddots&\vdots\\
			0&0&0&\mu_{k-1}\big(\rho(\lambda)\big)&\varepsilon_{k-1}\\
			0&0&0&0&\mu_k\big(\rho(\lambda)\big)
		\end{pmatrix},
		\]
		and $\varepsilon_i=0,1$ (the eigenvalues of $\rho(\lambda)$ and those of $\rho(\lambda)^T$ are the same). By the mixed product property of the tensor product \eqref{EQmixedprod}, we have
		\begin{align*}
			\det\big(\I_{k}\otimes\varrho(A)-\rho(\lambda)^T\otimes \I_{nk}\big)&=\det\big(\I_{k}\otimes \varrho(A)-(PJP^{-1})\otimes \I_{nk}\big)\\
			&=\det\big(\I_{k}\otimes\varrho(A)-(P\otimes \I_{nk})(J\otimes \I_{nk})(P^{-1}\otimes \I_{nk})\big).
		\end{align*}
		Since the mixed product property also implies that
		\[
		\I_{k}\otimes\varrho(A)=(P\otimes \I_{nk})(\I_{k}\otimes\varrho(A))(P^{-1}\otimes \I_{nk}),
		\]
		we obtain
		\begin{align*}
			\det\big(\I_{k}\otimes \varrho(A)-\rho(\lambda)^T\otimes \I_{nk}\big)&=\det\big((P\otimes \I_{nk})(\I_{k}\otimes\varrho(A)-J\otimes \I_{nk})(P^{-1}\otimes \I_{nk})\big)\\
			&=\det\big(P\otimes \I_{nk}\big)\det\big(\I_{k}\otimes\varrho(A)-J\otimes \I_{nk}\big)\det\big(P^{-1}\otimes \I_{nk}\big)\\
			&=\det\big(\I_{k}\otimes\varrho(A)-J\otimes \I_{nk}\big).
		\end{align*} 
		In order to conclude the proof, we first note that the matrix $I_k\otimes \varrho(A)-J\otimes I_{nk}$ is a block matrix of the form
		\begin{align*}
			\phantom{=}&\I_{k}\otimes\varrho(A)-J\otimes \I_{nk}\\
			&=\begin{pmatrix}
				\varrho(A)-\mu_1(\rho(\lambda)^T)\I_{nk}&\epsilon_1\I_{nk}& 0 & 0  & \cdots & 0 \\
				0&\varrho(A)-\mu_2(\rho(\lambda)^T)\I_{nk}&\epsilon_2\I_{nk}& 0  & \cdots & 0\\
				\vdots &\ddots &\ddots  & \ddots &\ddots  &\vdots\\
				0 & 0& \cdots& \cdots &\cdots& \varrho(A)-\mu_k(\rho(\lambda)^T)\I_{nk}
			\end{pmatrix}			.
		\end{align*} 
		Since all such blocks commute with respect to multiplication, it follows from Theorem~\ref{Bourbaki} and the block triangular matrix structure of $\I_k\otimes \varrho(A)-J\otimes \I_{nk}$ that
		\begin{align*}
			\det\big(\I_{k}\otimes\varrho(A)-J\otimes \I_{nk}\big)&=\det\bigg(\prod_{m=1}^{k} \big(\varrho(A)-\mu_m\big(\rho(\lambda)^T\big)\I_{nk}\big)\bigg)\\
			&=\det\bigg(\prod_{m=1}^{k} \big(\varrho(A)-\mu_m\big(\rho(\lambda)\big)\I_{nk}\big)\bigg) ,
		\end{align*} 
		as desired.
	\end{proof}

	\begin{corollary}\label{veryimportant}
		Let $p-q\equiv 4,6\mod 8$, $A\in M_n(\cl_{p,q})$, and let $k$ denote the size of the spinor representation $\rho$ of $\cl_{p,q}$. For any  $\lambda\in\cl_{p,q}$, the identity 
		\begin{align*}
			&\phantom{=}\det\big(\I_{2k}\otimes\chi{\varrho(A)}-\chi{\rho(\lambda)}^T\otimes \I_{2nk}\big)=\prod_{m=1}^{2k} \det\Big(\chi{\varrho(A)}-\mu_m\big(\chi{\rho(\lambda)}\big)\I_{2nk}\Big)\\
			&=\bigg( \prod_{m=1}^{k} \det\Big(\chi{\varrho(A)}-\widehat{\mu}_m\big({\rho(\lambda)}\big)\I_{2nk}\Big)\bigg)   \bigg(\prod_{m=1}^{k} \det\Big(\chi{\varrho(A)}-\overline{\widehat{\mu}_m\big({\rho(\lambda)}\big)}\I_{2nk}\Big)\bigg)\\
			& = \prod_{m=1}^{k} \det\bigg(\chi{\varrho(A^2)}-2\textnormal{Re}\big(\widehat{\mu}_m\big({\rho(\lambda)}\big)\big)\chi{\varrho(A)} +\big|\widehat{\mu}_m\big({\rho(\lambda)}\big)\big|^2  \I_{2nk}\bigg),
		\end{align*} 
		holds.
	\end{corollary}
	\begin{proof}
		The first equality follows from Theorem~\ref{veryimportant1} (which, in fact, holds for any complex square matrix $B$ of suitable size in place of $\varrho(A)$). The second equality is the characterization of the eigenvalues of  the eigenvalues $\chi\rho(\lambda)$ in terms of the standard eigenvalues of $\rho(\lambda)$ (cf. Subsection~\ref{SUBSECeigprobquaternion}), while the last equality is just obtained after expanding the products on the left side.
	\end{proof}
	
	\begin{remark}\label{REMskipsemisimple}
		The corresponding statements for the determinants of characteristic pencils $R_{p,q}(A,\lambda)$ in  semisimple algebras $\cl_{p,q}$ (with $p-q\equiv 1,5\mod 8$) are omitted, since they are immediately derived from the corresponding formulae given in Theorem~\ref{veryimportant1} and Corollary~\ref{veryimportant} together with the factorization given in Theorem~\ref{THMcharpencil}.
	\end{remark}

	Combining all the above results we arrive at the simplest characterization of the right eigenvalues of a matrix $A\in M_n(\cl_{p,q})$.

	\subsection{Characteristic polynomials}\label{charpoly}
	
	The determinants of the characteristic pencils $R_{p,q}(A,\lambda)$ may be used to characterize the right eigenvalues as zeros of appropriate polynomials. Obviously, this gives rise to an analog of the classical characteristic polynomials, which we now introduce
	
	\begin{definition}\label{charpol}
		Let $A\in M_n(\cl_{p,q})$, and let $k$ denote the size of the spinor representation of $\cl_{p,q}$. We define the characteristic polynomial of $A$ as follows:
		\begin{itemize}
			\item for $p-q\equiv 0,2,3,7\mod 8$,
			\begin{equation}\label{charpol0}
				P_{p,q}(A,\lambda):=\prod_{\mu\in \sigma(\varrho(A))} \prod_{m=1}^k  \big(\mu -\mu_m\big(\rho(\lambda)\big)\big);
			\end{equation}
			\item for $p-q\equiv 4,6\mod 8$, 
			\begin{equation}\label{charpol1}
				P_{p,q}(A,\lambda):=	\prod_{\mu\in \sigma(\chi\varrho(A))} \prod_{m=1}^{2k}  \big(\mu -\mu_m\big(\chi\rho(\lambda)\big)\big) ;
			\end{equation}
			\item for $p-q\equiv 1 \mod 8$, 
			\begin{equation}\label{charpol0.5}
				P_{p,q}(A,\lambda):=\prod_{\mu\in \sigma(\varrho^+(A^+))}  \prod_{m=1}^k  \big(\mu -\mu_m\big(\rho^+(\lambda^+)\big)\big) \prod_{\nu\in \sigma(\varrho^-(A^-))} \prod_{m=1}^k  \big(\nu -\mu_m\big(\rho^-(\lambda^-)\big)\big) ;
			\end{equation}

			\item for $p-q\equiv 5 \mod 8$, 
			\begin{equation}\label{charpol1.5}
				P_{p,q}(A,\lambda):=\prod_{\mu\in \sigma(\chi\varrho^+(A^+))}  \prod_{m=1}^k  \big(\mu -\mu_m\big(\chi\rho^+(\lambda^+)\big)\big) \prod_{\nu\in \sigma(\chi\varrho^-(A^-))} \prod_{m=1}^k  \big(\nu -\mu_m\big(\chi\rho^-(\lambda^-)\big)\big) ;
			\end{equation} 
		\end{itemize}
	\end{definition}
	
	It is clear that for $p=0$ and $q=0,1$, this definition reduces to the classical characteristic polynomial. 
	The analog of the eigenvalue theorem for Clifford algebras reads as follows.

	\begin{theorem}\label{THMeigenval}
		Let $A\in M_n(\cl_{p,q})$. Then $\lambda\in \sigma_R(A)$ if and only if $P_{p,q}(A,\lambda)=0$.
	\end{theorem}
	
	Before proving Theorem~\ref{THMeigenval}, some remarks are in order. First, these are not polynomials in $\lambda$, but rather in the components $\lambda_I$, $I\in \mathcal{N}$. Secondly, the polynomials $P_{p,q}(A,\lambda)$ are always complex-valued (in some cases just real), although the variable is the Clifford number $\lambda$. Finally, this statement guarantees that for $\lambda\in \cl_{p,q}$ to be a right eigenvalue of $A \in M_n(\cl_{p,q})$, it is necessary and sufficient that $\varrho(A)$ and $\rho(\lambda)$ share at least one eigenvalue (precisely the case where Sylvester equation yields infintely many solutions, used to construct eigenvectors; cf. Section~\ref{SECequivprob}). For convenience, we give the formal statement.
	
	\begin{corollary}\label{THM}
		Let $A\in M_n(\cl_{p,q})$. Then $\lambda\in \sigma_R(A)$ if and only if the matrices $\varrho(A)$ and $\rho(\lambda)$ have at least one common (standard) eigenvalue.
	\end{corollary}
	
	\begin{proof}[Proof of Theorem~\ref{THMeigenval}]
		We only give the proof for the signatures $p-q\equiv 0,2,3,7\mod 8$, since for the remaining ones the proof is essentially the same. From Theorems~\ref{THMcharpencil}~and~\ref{veryimportant1}, we have that $\lambda\in\sigma_R(A)$ if and only if 
		\[
		\det(R_{p,q}(A,\lambda))=\prod_{m=1}^k \det\Big( \varrho(A)-\mu_m\big(\rho(\lambda)\big)\I_{nk}\Big)=0.
		\]
		Since $\varrho(A)$ is either real or complex, denoting by $P_B(x)$ the characteristic polynomial of $B\in M_n(\mathbb{C})$, we get
		\[
		\prod_{m=1}^k \det\Big( \varrho(A)-\mu_m\big(\rho(\lambda)\big)\I_{nk}\Big)=\prod_{m=1}^k  P_{\varrho(A)} \big(\mu_m\big(\rho(\lambda)\big)\big).
		\]
		Finally, writing $P_{\varrho(A)}$ as a product of monomials vanishing at its roots (which are precisely the $kn$ eigenvalues of $\varrho(A)$), we get
		\[
		\prod_{m=1}^k  P_{\varrho(A)} \big(\mu_m\big(\rho(\lambda)\big)\big) = \prod_{m=1}^k \prod_{\ell=1}^{kn} \big(\mu_{\ell}\big(\varrho(A)\big)-\mu_m\big(\rho(\lambda)\big)\big) =P_{p,q}(A,\lambda),
		\]
		as desired.
	\end{proof}

	\begin{remark}
		\label{REMnoeigenvalues}
		Whenever the underlying representation of a Clifford algebra $\cl_{p,q}$ is real, a matrix $A \in M_n(\cl_{p,q})$ may not have right eigenvalues in $\cl_{p,q}$. This aligns with classical case, where a matrix $A \in M_n(\mathbb{R})$ may not have real eigenvalues; since $\mathbb{R}$ is not algebraically closed, the characteristic polynomial of a matrix may not have real zeros, a phenomenon that extends to such Clifford algebras. A simple example is given by
		\[
		A=\begin{pmatrix}
			0& -1\\
			1& 0
		\end{pmatrix}\in M_2(\cl_{1,0}).
		\]
		Indeed, let us inspect the characteristic polynomial of such a matrix. Using the representation of Example~\ref{EXrep10}, we get
		\[
		\varrho(A) = \begin{pmatrix}
			0&-1&0&0\\
			1&0&0&0\\
			0&0&0&-1\\
			0&0&1&0
		\end{pmatrix},
		\]
		which has complex eigenvalues $\pm i$, each of multiplicity 2. Since for $\lambda=\lambda_0+\lambda_1e_1\in \cl_{1,0}$ there holds
		\[
		\rho(\lambda)=\begin{pmatrix}
			\frac{\lambda_0+\lambda_1}{2}&0\\
			0&\frac{\lambda_0-\lambda_1}{2}
		\end{pmatrix}=\begin{pmatrix}
			\lambda^+&0\\
			0&\lambda^-
		\end{pmatrix},
		\]
		the matrix $\rho(\lambda)$ always has real eigenvalues. In other words, there does not exist any matrix $\rho(\lambda)$ with at least  a complex eigenvalue, and hence $P_{1,0}(A,\lambda)\neq 0$ for all $\lambda\in \cl_{1,0}$  (cf. Theorem~\ref{THMeigenval} and Corollary~\ref{THM}).
	\end{remark}

	\subsection{Clifford algebra-valued characteristic pencils}

	We now aim to give the appropriate Clifford algebra-valued analogs of the characteristic pencils $R_{p,q}(A,\lambda)$ (see Theorem~\ref{THMcharpencil}). While the characteristic pencils $R_{p,q}(A,\lambda)$ are complex-valued matrices and their invertibility is described by their determinants, in the Clifford case the determinant is not available. However, the notion of invertibility of a Clifford algebra-valued matrix is still valid. Thus, it is of interest to find a characteristic pencil $\mathcal{R}_{p,q}(A,\lambda)\in M_n(\cl_{p,q})$ whose invertibility characterizes the right spectrum $\sigma_R(A)$. Note that in $\cl_{0,2}$ and $\cl_{0,3}$ the characteristic pencils we aim to construct in general Clifford algebras are given in \eqref{EQpencil02} and \eqref{EQpencil03}, respectively. 
	
	To construct the Clifford algebra-valued characteristic pencils $\mathcal{R}_{p,q}(A,\lambda)$, we note that the expressions for the characteristic pencils $R_{p,q}(A,\lambda)$ obtained in Theorem~\ref{veryimportant1} and Corollary~\ref{veryimportant} (see also Theorem~\ref{THMcharpencil}) are actually a product of pointwise evaluations of the characteristic polynomial of $\varrho(A)$ (or $\chi\varrho(A)$) at different points. This allows to use the machinery of the classical theory in order to describe such polynomials. Recall that, given a matrix $B\in M_n(\mathbb{C})$, the characteristic polynomial of $B$ is
	\[
	P_B(\lambda)= \det(B - \lambda\I_n)=\sum_{m=0}^n (-1)^m \textrm{tr}\Big(\bigwedge^m B\Big) \lambda^m, \qquad \lambda\in \mathbb{C},
	\]
	where
	\begin{equation}\label{EQextprod}
		\textrm{tr}\Big(\bigwedge^m B\Big)= \frac{1}{m!}\det\begin{pmatrix}
			\textrm{tr} B&m-1&0&\dots &0\\
			\textrm{tr}(B^2)&\textrm{tr} B&m-2&\dots &0\\
			\vdots&\vdots&\vdots&\ddots&\vdots\\
			\textrm{tr}(B^{m-1})&\textrm{tr} (B^{m-2}) &\textrm{tr} (B^{m-3})&\dots &1\\
			\textrm{tr}(B^m)&\textrm{tr}(B^{m-1})&\textrm{tr} (B^{m-2})&\dots &\textrm{tr} (B)\\
		\end{pmatrix}, \qquad \textrm{tr}\Big(\bigwedge^0 B\Big):=1,
	\end{equation} 
	and that $P_B(\lambda)$ vanishes exactly at the eigenvalues of $B$.

	\begin{theorem}\label{formula}
		Let $A\in M_n(\cl_{p,q})$, $\lambda\in \cl_{p,q}$, and let $k$ denote the size of the spinor representation of $\cl_{p,q}$. Then,
		\begin{itemize}
			\item for $p-q\equiv 0,2,3,7\mod 8$,
			\begin{equation}\label{EQformula1}
				\det\big(\I_{k}\otimes\varrho(A)-\rho(\lambda)^T\otimes \I_{nk}\big)=\det\bigg(\sum_{m=0}^{k}(-1)^m\textnormal{tr}\Big(\bigwedge^m\rho(\lambda)\Big)\varrho(A)^{k-m}\bigg);
			\end{equation}
			\item for $p-q\equiv 4,6\mod 8$,
			\begin{equation}\label{EQformula2}
				\det\big(\I_{2k}\otimes\chi{\varrho(A)}-\chi\rho(\lambda)^T\otimes \I_{2nk}\big)=\det\bigg(\sum_{m=0}^{2k}(-1)^m \textnormal{tr}\Big(\bigwedge^m\chi\rho(\lambda)\Big)(\chi\varrho(A))^{2k-m}\bigg).
			\end{equation}
		\end{itemize}
	\end{theorem}
	\begin{proof}Let us define, for simplicitly, the symmetric polynomials on the variables $\mu_j\big(\rho(\lambda))$
		\[
		\mathcal{S}_m\big(\rho(\lambda)\big) := \sum_{1\leq j_1<j_2<\cdots <j_m\leq k} \mu_{j_1}\big(\rho(\lambda)\big) \mu_{j_2}\big(\rho(\lambda)\big)\cdots \mu_{j_m}\big(\rho(\lambda)\big),\quad 
		\]
		and $\mathcal{S}_0\big(\rho(\lambda)\big):=1$. In the case $p-q\equiv 0,2,3,7\mod 8$, Theorem~\ref{veryimportant1} and the multiplicativity of $\varrho$ implies that
		\begin{align*}
			&\phantom{=}\det\big(\I_{k}\otimes\varrho(A)-\rho(\lambda)^T\otimes \I_{nk}\big)= \prod_{j=1}^k \det\Big( \varrho(A)-\mu_j\big(\rho(\lambda)\big)\I_{nk}\Big)\\
			&=\det\Big(\varrho(A^{k})- \mathcal{S}_1 \big(\rho(\lambda)\big) \varrho\big(A^{k-1}\big) + \mathcal{S}_2 \big(\rho(\lambda)\big)\varrho\big(A^{k-2}\big)-\cdots  + (-1)^k\mathcal{S}_k \big(\rho(\lambda)\big) \I_{nk} \Big). 
		\end{align*} 
		As is well known, the Girard--Newton formulae imply that for $1\leq m\leq k$,
		\[
		\mathcal{S}_m\big(\rho(\lambda)\big)  = \textnormal{tr}\Big(\bigwedge^m\rho(\lambda)\Big),
		\]
		(see, e.g., \cite[pg. 322]{Sim78}), which proves the claim. The case $p-q\equiv 4,6\mod 8$ follows analogously from Corollary~\ref{veryimportant}.
	\end{proof}
	
	The corresponding statement for semisimple Clifford algebras ($p-q\equiv 1,5\mod 8$) is omitted, since it immediately follows by Lemma~\ref{formula} and the factorization given in Theorem~\ref{THMcharpencil} (see Remark~\ref{REMskipsemisimple} as well).

	\begin{remark}\label{REMcomplex}
		The most natural definition of the Clifford algebra valued pencils $\mathcal{R}_{p,q}(A,\lambda)$ would be just to apply $\varrho^{-1}$ to the expression on the right side of \eqref{EQformula1} (after applying $\chi^{-1}$ in the case of \eqref{EQformula2}). However, the map $\varrho$ (and hence, its inverse) is only $\mathbb{R}$-linear, and therefore some remarks on the coefficients 
		\[
		\textnormal{tr}\Big(\bigwedge^m\rho(\lambda)\Big) \quad \text{and}\quad  \textnormal{tr}\Big(\bigwedge^m\chi\rho(\lambda)\Big)
		\]
		are in order. When the underlying representation of $\cl_{p,q}$ is either real or quaternionic, such coefficients
		are always real-valued. Indeed, this is clear in the case $p-q\equiv 0,2\mod 8$, since $\rho(\lambda)\in M_k(\mathbb{R})$. On the other hand, if $p-q\equiv 4,6\mod 8$, since $\chi$ is a ring homomorphism, we have, for any $m$,
		\[
		(\chi \rho(\lambda))^m = \chi (\rho(\lambda)^m) = \begin{pmatrix}
			(\rho(\lambda)^m)_1 & (\rho(\lambda)^m)_2 \\
			-\overline{(\rho(\lambda)^m)_2} & \overline{(\rho(\lambda)^m)_1}
		\end{pmatrix}
		\]
		where $\rho(\lambda)^m =( \rho(\lambda)^m)_1+(\rho(\lambda)^m)_2j$. Thus, $\text{tr}\big((\chi \rho(\lambda))^m \big)=2 \text{Re}\text{tr}\big((\chi \rho(\lambda))^m \big)\in \mathbb{R}$, and hence
		\[
		\textnormal{tr}\Big(\bigwedge^m\chi\rho(\lambda)\Big)\in \mathbb{R},
		\] 
		see \eqref{EQextprod}. For the signatures $p-q\equiv 3,7\mod 8$ (i.e., when the underlying representation is complex-valued), the situation is slightly more subtle. Indeed, in this case the coefficients may be complex-valued as the case $\cl_{0,1}\cong \mathbb{C}$ shows and one may not directly apply $\varrho^{-1}$ to the expression
		\[
		\sum_{m=0}^{k}(-1)^m\textnormal{tr}\Big(\bigwedge^m\rho(\lambda)\Big)\varrho(A)^{k-m},
		\]
		since $\varrho$ is only $\mathbb{R}$-linear. To overcome this, we separate the complex coefficients in real and imaginary parts and express multiplication by $i$ in terms of the Clifford representation $\rho$. Let us denote
		\[
		a_m = \textnormal{Re}\textnormal{tr}\Big(\bigwedge^m\rho(\lambda)\Big),\qquad b_m=\textnormal{Im}\textnormal{tr}\Big(\bigwedge^m\rho(\lambda)\Big), \quad \text{or equivalently,}\quad \textnormal{tr}\Big(\bigwedge^m\rho(\lambda)\Big) = a_m+ib_m.
		\]
		Recall that for $p-q\equiv 3,7\mod 8$, $e_{12\dots p+q}\in\text{cen}(\cl_{p,q})$ (see \eqref{center}). Thus,  Theorem \ref{theREPbasic} implies  $\rho(e_{12\dots p+q})\in\text{cen}(M_k(\mathbb{C}))$, and by Schur's Lemma (see \cite[Theorem 2.1.1]{We16}) we have $\rho(e_{12\dots p+q})=\pm i\I_{k}$, where the sign $\pm$ depends on the choice of spinor representation of $\cl_{p,q}$.
		\begin{align*}
			\textnormal{tr}\Big(\bigwedge^m\rho(\lambda)\Big)  \varrho(A^{m-k})& = a_m \sum_{I\in \mathcal{N}}\rho(e_I)\otimes A_I^{(m-k)} + b_m \sum_{I\in \mathcal{N}}i\rho(e_I)\otimes A_I^{(m-k)} \\
			& =  a_m \sum_{I\in \mathcal{N}}\rho(e_I)\otimes A_I^{(m-k)} \pm b_m \sum_{I\in \mathcal{N}}\rho(e_{12\ldots p+q}e_I)\otimes A_I^{(m-k)}.
		\end{align*}
		Further, applying $\varrho^{-1}$,
		\begin{align*}
			\textnormal{tr}\Big(\bigwedge^m\rho(\lambda)\Big) A^{m-k} &=  a_m \sum_{I\in \mathcal{N}} A_I^{(m-k)}e_I \pm b_m \sum_{I\in \mathcal{N}} A_I^{(m-k)} e_{12\ldots p+q}e_I\\
			&=  \sum_{I\in \mathcal{N}}\big( a_m \pm  b_m e_{12\ldots p+q}\big)A_I^{(m-k)}e_I = \big( a_m \pm  b_m e_{12\ldots p+q}\big)\sum_{I\in \mathcal{N}}A_I^{(m-k)}e_I\\
			& = \bigg( \textnormal{Re}\textnormal{tr}\Big(\bigwedge^m\rho(\lambda)\Big) \pm \textnormal{Im}\textnormal{tr}\Big(\bigwedge^m\rho(\lambda)\Big)e_{12\ldots p+q} \bigg)\sum_{I\in \mathcal{N}}A_I^{(m-k)}e_I.
		\end{align*}
	\end{remark}

	Theorem~\ref{formula} and Remark~\ref{REMcomplex} immediately yield the following. 
	\begin{corollary}
		Let $A\in M_n(\cl_{p,q})$, $\lambda\in \cl_{p,q}$, and let $k$ denote the size of the spinor representation of $\cl_{p,q}$. Then $\lambda\in \sigma_R(A)$ if and only if
		\begin{itemize}
			\item for $p-q\equiv 0,2\mod 8$, the matrix
			\[
			\sum_{j=0}^{k}(-1)^j\textnormal{tr}\Big(\bigwedge^j\rho(\lambda)\Big)A^{k-j}
			\]
			is noninvertible;
			\item for $p-q\equiv 3,7\mod 8$, the matrix
			\[
			\sum_{j=0}^{k}(-1)^j\bigg( \textnormal{Re}\textnormal{tr}\Big(\bigwedge^j\rho(\lambda)\Big) \pm \textnormal{Im}\textnormal{tr}\Big(\bigwedge^j\rho(\lambda)\Big)e_{12\ldots p+q} \bigg)A^{k-j}
			\]
			is noninvertible, where $\pm$ matches the sign in  $\rho(e_{12\dots p+q})=\pm i\I_{k}$;
			\item for $p-q\equiv 4,6\mod 8$, the matrix
			\[
			\sum_{j=0}^{2k}(-1)^j \textnormal{tr}\Big(\bigwedge^j\chi\rho(\lambda)\Big)A^{2k-j}
			\] 
			is noninvertible.
		\end{itemize}
	\end{corollary}
	Note that for Clifford algebras with underlying quaternionic representation, in order to derive the statement one must also use that $B\in M_n(\mathbb{H})$ is invertible if and only if $\chi(B)$ is as well.

	This motivates the following definition of the pencils $\mathcal{R}_{p,q}(A,\lambda)$.
	\begin{definition}\label{DEFpencilsclifalg}
		Let $A\in M_n(\cl_{p,q})$, $\lambda\in \cl_{p,q}$, and let $k$ denote the size of the spinor representation of $\cl_{p,q}$. We define
		\begin{itemize}
			\item for $p-q\equiv 0,2\mod 8$,
			\[
			\mathcal{R}_{p,q}(A,\lambda):= \sum_{j=0}^{k}(-1)^j\textnormal{tr}\Big(\bigwedge^j\rho(\lambda)\Big)A^{k-j};
			\]
			\item for $p-q\equiv 3,7\mod 8$,
			\[
			\mathcal{R}_{p,q}(A,\lambda):= \sum_{j=0}^{k}(-1)^j\bigg( \textnormal{Re}\textnormal{tr}\Big(\bigwedge^j\rho(\lambda)\Big) \pm \textnormal{Im}\textnormal{tr}\Big(\bigwedge^j\rho(\lambda)\Big)e_{12\ldots p+q} \bigg)A^{k-j},
			\] 
			where $\pm$ matches the sign in $\rho(e_{12\dots p+q})=\pm i\I_{k}$.
			\item for $p-q\equiv 4,6\mod 8$, 
			\[
			\mathcal{R}_{p,q}(A,\lambda):= \sum_{j=0}^{2k}(-1)^j \textnormal{tr}\Big(\bigwedge^j\chi\rho(\lambda)\Big)A^{2k-j};
			\]
			\item for $p-q\equiv 1\mod 8$,
			\[
			\mathcal{R}_{p,q}(A,\lambda):= \bigg(\sum_{j=0}^{\lceil\frac{k}{2}\rceil}(-1)^j\textnormal{tr}\Big(\bigwedge^j\rho^+(\lambda^+)\Big)(A^+)^{\frac{k}{2}-j} \bigg)\bigg(\sum_{j=0}^{\lceil\frac{k}{2}\rceil}(-1)^j\textnormal{tr}\Big(\bigwedge^j \rho^-(\lambda^-)\Big)(A^-)^{\frac{k}{2}-j} \bigg);
			\]
			\item for $p-q\equiv 5 \mod 8$,
			\[
			\mathcal{R}_{p,q}(A,\lambda):= \bigg(\sum_{j=0}^{k}(-1)^j \textnormal{tr}\Big(\bigwedge^j\chi\rho^+(\lambda^+)\Big)(A^+)^{k-j}\bigg)\bigg(\sum_{j=0}^{k}(-1)^j \textnormal{tr}\Big(\bigwedge^j\chi\rho^-(\lambda^-)\Big)(A^-)^{k-j}\bigg).
			\]
		\end{itemize}
	\end{definition}

	All the above statements yield the desired characterization, which reads as follows.
	\begin{corollary}\label{CORcharacCA}
		Let $A\in M_n(\cl_{p,q})$. Then $\lambda\in \sigma_R(A)$ if and only if $\mathcal{R}_{p,q}(A,\lambda)$ is noninvertible.
	\end{corollary}

	To conclude this section we show that the noninvertibility of a matrix $A\in M_n(\cl_{p,q})$ is equivalent to the fact that any noninvertible element $\lambda\in \cl_{p,q}$ belongs to the right spectrum. We denote the noninvertible elements of $\cl_{p,q}$ by $\text{sing}(\cl_{p,q})$.
	\begin{corollary}\label{CORnoninv}
		Let $A\in M_n(\mathbb{R}_{p,q})$ be noninvertible. Then $\textnormal{sing}(\cl_{p,q})\subset \sigma_R(A)$.
	\end{corollary}
	\begin{proof}
		Let us prove the statement for $p-q\equiv 0,2,3,7\mod 8$, since the rest of cases follow easily. Indeed, the case $p-q\equiv 4,6\mod 8$ is proved by an analogous argument while in the semisimple case ($p-q\equiv 1,5\mod 8$), the matrix $A$ is noninvertible if and only if at least one of the matrices $A^\pm$ is noninvertible (see Corollary~\ref{invertsemisimple}). For $\lambda\in \text{sing}(\mathbb{R}_{p,q})$, we have 
		\[
		\det(\rho(\lambda))=\textnormal{tr}\Big(\bigwedge^k\rho(\lambda)\Big) =0,
		\]
		where $k$ is the size of the spinor representation $\rho$. Thus, by Corollary~\ref{CORcharacCA}, $\lambda\in\sigma_R(A)$ since
		\begin{equation*}\label{EQnoninvcharop}
			\mathcal{R}_{p,q}(A,\lambda)= \sum_{j=0}^{k-1}(-1)^j\textnormal{tr}\Big(\bigwedge^j\rho(\lambda)\Big)A^{k-j} = \bigg(\sum_{j=0}^{k-1}(-1)^j\textnormal{tr}\Big(\bigwedge^j\rho(\lambda)\Big)A^{k-j-1}\bigg)A
		\end{equation*} 
		is noninvertible. 
	\end{proof}
			
\section{Description of the right spectrum}\label{SECclasses}
	
	In the previous sections we have characterized $\lambda\in \sigma_R(A)$ in terms of the invertibility of the  (Clifford algebra valued) operator $\mathcal{R}_{p,q}(A,\lambda)$ (Theorem~\ref{DEFpencilsclifalg}), or of its counterpart $R_{p,q}(A,\lambda)$ taking values in the (skew-)field of the underlying representation (Theorem~\ref{THMcharpencil}). While these characteristic pencils are  powerful tools for checking whether or not a particular $\lambda\in \cl_{p,q}$ is a right eigenvalue of the given matrix $A$, it is rather difficult to explicitly find the whole right spectrum using the noninvertibility of $\mathcal{R}_{p,q}(A,\lambda)$. More precisely, trying to find such right eigenvalues through the noninvertibility of $R_{p,q}(A,\lambda)$ or $\mathcal{R}_{p,q}(A,\lambda)$ involves solving nonlinear systems of equations with several degrees of freedom, where the variables are the components $\lambda_I$ of $\lambda$. We explicitly highlight this for a simple example in $\cl_{0,4}$ in Subsection~\ref{SUBSECeigprob} below.
	
	Thus, in order to be able to describe the right spectrum in a feasible way, we need to consider a different approach. In what follows, exploiting the Sylvester equation, we develop a method for describing the whole right spectrum $\sigma_R(A)$ in terms of the spectrum of $\varrho(A)$.

	\subsection{Eigenvalues generated by the spectrum at the level of representations} 
	
	The fundamental observation that leads to the results given in the previous sections is that the right eigenvalue equation at the level of representations $\varrho(A)\varrho(v)=\varrho(v)\rho(\lambda)$ admits nonzero solutions $v\in (\cl_{p,q})^n$ if and only if $\varrho(A)$ and $\rho(\lambda)$ have at least one common (standard) eigenvalue. This suggests that $\sigma_R(A)$ may be described in terms of the (standard) eigenvalues of $\varrho(A)$, which motivates the following definition.

	\begin{definition}\label{DEFeigcomplex}
		Let $A\in M_n(\cl_{p,q})$. 
		\begin{itemize}
			\item For $p-q\equiv 0,2,3,7 \mod 8$ and  $\nu\in \sigma(\varrho(A))$, we define the set of right eigenvalues generated by $\nu$ as
			\[
			[[\nu]]=\big\{\lambda\in \cl_{p,q}: \nu \in \sigma(\rho(\lambda))\big\};
			\]
			\item for $p-q\equiv 4,6 \mod 8$ and  $\nu \in \sigma(\chi\varrho(A))$, we define the set of right eigenvalues generated by $\nu$ as
			\[
			[[\nu]]=\big\{\lambda\in \cl_{p,q}: \nu \in \sigma(\chi\rho(\lambda))\big\};
			\]
			\item for $p-q\equiv 1 \mod 8$ and  $\nu^\pm\in \sigma(\varrho^\pm(A^\pm))$, we define the set of right eigenvalues generated by $\nu^\pm$ as
			\[
			[[\nu^\pm]]=\big\{\lambda\in \cl_{p,q}: \nu^\pm \in \sigma(\rho^\pm(\lambda^\pm))\big\};
			\]
			\item for $p-q \equiv 5 \mod 8$ and  $\nu^\pm\in \sigma(\chi\varrho^\pm(A^\pm))$, we define the set of right eigenvalues generated by $\mu^\pm$ as
			\[
			[[\nu^\pm]]=\big\{\lambda\in \cl_{p,q}: \nu^\pm \in \sigma(\chi\rho^\pm(\lambda^\pm))\big\}.
			\]
		\end{itemize}
	\end{definition}

	Before proceeding further, an important observation must be made. In the quaternionic ($\cl_{0,2}$) case, the sets $[[\nu]]$ give rise to equivalence classes of eigenvalues in terms of the standard eigenvalues of the given matrix $A$, as discussed in Subsection~\ref{SUBSECeigprobquaternion}. This phenomenon does not extend to general Clifford algebras. More precisely, one cannot classify the eigenvalues of $A\in M_n(\cl_{p,q})$ in terms of equivalence classes arising from the eigenvalues $\nu\in \sigma(\varrho(A))$. Indeed, the sets $[[\nu]]$ may have nontrivial intersections that are not identical. Indeed, consider the matrix $A\in M_2(\cl_{0,4})$ given by
	\[
	A=\begin{pmatrix}
		2& 0 \\ 0 &1
	\end{pmatrix}, \qquad \varrho(A) = \begin{pmatrix}
		2&0&0&0\\
		0&1&0&0\\
		0&0&2&0\\
		0&0&0&1
	\end{pmatrix}.
	\]
	The matrix $\varrho(A)$ clearly has standard eigenvalues equal to 1 and 2, each of multiplicity 2. For $\lambda_1=1$, $\lambda_2=2$, and $\lambda_3=1+\frac{1-e_{123}}{2}$, we have, according to the representation from Example~\ref{EXidentf04},
	\[
	\rho(\lambda_1) = \begin{pmatrix}
		1&0\\
		0& 1
	\end{pmatrix},\qquad 
	\rho(\lambda_2) = \begin{pmatrix}
		2&0\\
		0& 2
	\end{pmatrix},\qquad
	\rho(\lambda_3) = \begin{pmatrix}
		2&0\\
		0& 1
	\end{pmatrix},
	\]
	i.e., $\lambda_1\in [[1]]\backslash [[2]]$, $\lambda_2\in [[2]]\backslash [[1]]$, and $\lambda_3\in [[1]]\cap[[2]]$. Thus, in general, the sets $[[\nu]]$ do not give rise to an equivalence relation $\lambda\sim\mu$ whenever $\lambda,\mu\in [[\nu]]$. We further discuss the relations between elements in the sets $[[\nu]]$ in Subsection~\ref{SUBSECnotequivalenceclasses} below.
	
	The following statement is a reformulation of Corollary~\ref{THM} in terms of the sets in Definition~\ref{DEFeigcomplex} and gives an explicit description of the right spectrum of a Clifford algebra valued matrix.
	\begin{theorem}\label{THMclasses}
		Let $A\in M_n(\cl_{p,q})$. Then $\lambda\in \sigma_R(A)$ if and only if $\lambda\in [[\nu]]$ for some $\nu \in \sigma(\varrho(A))$ \textnormal{(}or $\nu\in \sigma(\chi\varrho(A))$ if the underlying representation is quaternionic\textnormal{)}. Precisely,
		\begin{itemize}
			\item for $p-q\equiv 0,2,3,7 \mod 8$,
			\[
			\sigma_R(A)=\bigcup_{\nu\in\varrho(A)}	[[\nu]];
			\]
			\item for $p-q\equiv 4,6 \mod 8$,
			\[
			\sigma_R(A)=\bigcup_{\nu\in\chi\varrho(A)}	[[\nu]];
			\]
			\item for $p-q\equiv 1 \mod 8$,
			\[
			\sigma_R(A)=\bigg(\bigcup_{\nu^+\in\varrho^+(A^+)}	[[\nu^+]]\bigg)\bigcup \bigg(\bigcup_{\nu^-\in \varrho^-(A^-)} [[\nu^-]]\bigg);
			\]
			\item for $p-q \equiv 5 \mod 8$ 
			\[
			\sigma_R(A)=\bigg(\bigcup_{\nu^+\in\chi\varrho^+(A^+)}	[[\nu^+]]\bigg)\bigcup \bigg(\bigcup_{\nu^-\in \chi\varrho^-(A^-)} [[\nu^-]]\bigg).
			\]
		\end{itemize}
	\end{theorem}
	\begin{proof}
		In the simple case the statement follows from Corollary~\ref{THM}. For the semisimple case, we only discuss the case $p-q\equiv 1\mod 8$, since the remaining case is analogous. The fact that $\lambda\in \sigma_R(A)$ is equivalent to either
		\[
		\lambda= \lambda^+ f^+ +  cf^-,\quad \text{with }c\in \cl_{p,q}\text{ and }\lambda^+\in \sigma_R(A^+),
		\]
		or
		\[
		\lambda= d f^+ +  \lambda^-f^-,\quad \text{with }d\in \cl_{p,q}\text{ and }\lambda^-\in \sigma_R(A^-),
		\]
		by Lemma~\ref{LEMeigprobsemisimp}. In the first case, $\lambda\in [[\nu^+]]$ for some $\nu^+  \in \sigma(\varrho^+(A^+))$, while in the second case $\lambda\in [[\nu^-]]$ for some $\nu^- \in \sigma(\varrho^-(A^-))$, which proves the claim.
	\end{proof}

	\begin{remark}\label{REMgeneratingeigenvalues}
		Theorem~\ref{THMclasses} can be used to explicitly generate the whole right spectrum of $A\in M_n(\cl_{p,q})$. Indeed, in order to find one right eigenvalue $\lambda\in \sigma_R(A)$, we proceed as follows. For a (standard) eigenvalue $\nu\in \sigma(\varrho(A))$, let $J$ be a matrix in normal Jordan form that has some diagonal element equal to $\nu$ (quaternionic matrices also allow Jordan decompositions with standard eigenvalues in the diagonal; see \cite{Wieg55}). Now, for any invertible matrix $U$ in the image\footnote{In the cases where the underlying representation is real-valued (i.e., $p-q\equiv 0,1,2 \mod 8$), $U$ should be complex-valued if $J$ has some complex eigenvalue. For related discussion see Remark~\ref{REMrealcomplexjordan}.} of the spinor representation $\rho$, the matrix $U^{-1}JU$ has exactly the same (standard) eigenvalues as $J$. If such a matrix is in the image of the spinor representation $\rho$, then
		\begin{equation}
			\label{EQeiggenerated}
			\lambda = \rho^{-1}\big(U^{-1}JU\big) \in [[\nu]].
		\end{equation}
		Exhausting all possible Jordan decompositions $U^{-1}JU$ in the image of $\rho$ and such that $\nu\in \sigma(J)$, we obtain all elements in the set $[[\nu]]$. Finally, to derive the whole right spectrum it suffices to consider all such Jordan decompositions across all (standard) eigenvalues of $\varrho(A)$. For explicit examples, see Subsection~\ref{SUBSECeigprob} below.
	\end{remark}

	\begin{remark}\label{REMrealcomplexjordan}
		For Clifford algebras with underlying real representation (i.e., the cases $p-q\equiv 0,1,2\mod 8$), Theorem~\ref{THMclasses} is still valid even when the matrices $\varrho(A)$ and $\rho(\lambda)$ share a complex eigenvalue $\nu$. Indeed, in this case proving that the corresponding $\lambda$ is a right eigenvalue amounts to finding a nonzero $v$ such that $\varrho(A)\varrho(v)=\varrho(v)\rho(\lambda)$. The existence of such a vector $v$ is a consequence of the following more general fact. Even if $B\in M_m(\mathbb{R})$ and $C\in M_k(\mathbb{R})$ have a common complex eigenvalue, there exists a nonzero real-valued matrix $X$ that solves the Sylvester equation $BX=XC$. Indeed, since there exists a nonzero solution $X\in M_{m,k}(\mathbb{C})$ to such an equation, we have
		\[
		\textrm{Re}(BX)=\textrm{Re}(XC)	\quad \text{and} \quad \textrm{Im}(BX)=\textrm{Im}(XC),
		\]
		\text{or equivalently}, 
		\[
		B	\textrm{Re}(X)=\textrm{Re}(X)C	\quad \text{and} \quad B\textrm{Im}(X)=\textrm{Im}(X)C,
		\]
		since $B$ and $C$ have real coefficients. If $\textrm{Re}(X)\neq 0$, then $\textrm{Re}(X)$ itself, having real coefficients, is the desired solution. If $\textrm{Re}(X)= 0$, then $iX\in M_{m,k}(\mathbb{R})$ is the required solution. However, one should still ensure that when generating eigenvalues through Jordan normal forms  $J$ containing complex eigenvalues, the matrix $U^{-1}JU$ in \eqref{EQeiggenerated} belongs to the image of $\rho$.
	\end{remark}
	
	\subsection{Eigenvalues generated by the right spectrum} \label{SUBSECnotequivalenceclasses}

	We now aim to study how a right eigenvalue of $A\in M_n(\cl_{p,q})$ may be used to (possibly) other right eigenvalues, in analogy with the quaternionic case. Recall that, as mentioned in Subsection~\ref{SUBSECeigprobquaternion}, in such case one may find, in general, an infinite number of eigenvalues of $A\in M_n(\mathbb{H})$, since each right eigenvalue $\lambda\in \sigma_R(A)$ generates an equivalence class of right eigenvalues
	\begin{equation}
		\label{EQquatclassessec6}
		[\lambda] = \big\{ \mu\in \mathbb{H}: \mu= s^{-1} \lambda s , \, s\in \mathbb{H}\backslash \{0\}\big\},
	\end{equation}
	through the equivalent identities $Av=v\lambda$ and $A(vs)=(vs)(s^{-1}\lambda s)$ (here we note that $vs$ is always nonzero). Further, the matrix $A$ has exactly $n$ equivalence classes of eigenvalues generated by the $n$ standard eigenvalues $\widehat{\mu}(A)$ of $A$ (found by solving the eigenvalue problem corresponding to $\chi(A)$).

	A similar relation as that of \eqref{EQquatclassessec6} holds in the case of arbitrary Clifford algebras. However, in this case the situation is much more general. Indeed, for a matrix $A\in M_n(\cl_{p,q})$, if $\lambda\in \sigma_R(A)$ and $s\in \cl_{p,q}$ is invertible, then $s^{-1}\lambda s$ is also a right eigenvalue of $A$, by the same argument. However, one may also use noninvertible elements to generate new eigenvalues if instead of \eqref{EQquatclassessec6}, the new eigenvalues are obtained through the relation given in \eqref{EQclassgeneral}. Indeed, if $\mu,s\in \cl_{p,q}$ are such that
	\[
	s\mu = \lambda s,
	\]
	multiplying the identity $Av=v\lambda$ by $s$ on the right we get
	\[
	A(vs )=v(\lambda s) =  v(s\mu) = (vs)\mu.
	\]
	In particular,  $\mu \in \sigma_R(A)$ with eigenvector $vs$, if $vs\neq 0$. This motivates the following definition.
	\begin{definition}\label{DEFequiv}
		Let $\lambda,\mu\in \cl_{p,q}$. We define the relation
		\[
		\mu \sim \lambda \quad \text{if and only if} \quad s\mu=\lambda s\quad \text{for some nonzero }s\in \cl_{p,q}.
		\]
		The set of elements in $\cl_{p,q}$ related to $\lambda$ through the relation $\sim $ is defined as
		\[
		[\lambda]=\{ \mu\in \cl_{p,q}: \mu \sim \lambda\} =\{ \mu\in \cl_{p,q}: s\mu=\lambda s \text{ for some nonzero }s\in \cl_{p,q}\}  .
		\]
	\end{definition}
	We stress that, in contrast with the quaternionic case, in order for $\mu$ to be a right eigenvalue of $A$ one should require that $vs\neq 0$, for some eigenvector $v$ associated to the right eigenvalue $\lambda$. In other words, $\mu\in[\lambda]$ does not immediately imply that $\mu\in \sigma_R(A)$, for some $\lambda\in \sigma_R(A)$.  Of course, if $s$ is invertible, we recover $\mu=s^{-1}\lambda s$ as in \eqref{EQquatclassessec6}, and in this case $\mu\in \sigma_R(A)$. For the case of noninvertible $s$, it is not guaranteed in general that $\mu \in \sigma_R(A)$. However, since the equation $A(vs)=(vs)\mu$ still holds, then necessarily $vs=0$ (see Corollary~\ref{CORnoeigenval} below). 

	\begin{proposition}\label{PROPrelation}
		The relation $\sim$ in Definition~\ref{DEFequiv} is reflexive and symmetric. It is also transitive (and thus an equivalence relation) only in $\cl_{0,0}\cong \mathbb{R}$, $\cl_{0,1}\cong\mathbb{C}$, and $\cl_{0,2}\cong\mathbb{H}$.
	\end{proposition}
	\begin{proof}
		The relation is clearly reflexive  (it suffices to take $s=1$). Further, the fact that it is an equivalence relation in $\cl_{0,k}$ for $k=0,1,2$ is clear, since these are division algebras.
		
		Let us prove symmetry. To this end, we need the following auxiliary result.
		\begin{lemma}\label{LEMtranspose}
			Let $A\in M_n(\mathbb{F})$, with $\mathbb{F}=\mathbb{R},\mathbb{C}$. Then there exists an invertible matrix $P\in M_n(\mathbb{F})$ such that $PA^TP^{-1}=A$, i.e., $A$ and $A^T$ are similar. For $A\in M_n(\mathbb{H})$, there exists an invertible matrix $P\in M_n(\mathbb{H})$ such that $P\overline{A}^TP^{-1}=A$.
		\end{lemma}
		The proof of this statement may be found in \cite{TZ} for the commutative case and in \cite[Corollary~5.7.2]{Rodman14} for the quaternionic case.
		
		Let us first consider the case $p-q\equiv 0,2,3,7\mod 8$ (i.e., for simple algebras with underlying representation in $M_k(\mathbb{F}$)). Let $ \mu\sim\lambda$ so that $s\mu=\lambda s$ for some $s\in \cl_{p,q}$, or equivalently,
		\[
		\rho(s)\rho(\mu)=\rho(\lambda)\rho(s).
		\]
		Taking transposes, we get $\rho(\mu)^T\rho(s)^T=\rho(s)^T\rho(\lambda)^T$. By Lemma~\ref{LEMtranspose},  we can find invertible matrices $P,Q\in M_k(\mathbb{F})$ so that
		\[
		P \rho(\lambda)^T P^{-1} = \rho(\lambda),\qquad Q\rho(\mu)^TQ^{-1}=\rho(\mu).
		\]
		Thus,
		\[
		\rho(\mu)^T\rho(s)^T=\rho(\mu)^T Q^{-1}Q\rho(s)^T =\rho(s)^T P^{-1}P\rho(\lambda)^T=\rho(\lambda)\rho(s),
		\]
		and multiplying the middle equality from the left by $Q$ and from the right by $P^{-1}$, we get
		\[
		(Q\rho(\mu)^T Q^{-1})(Q\rho(s)^T P^{-1} )=(Q\rho(s)^T P^{-1})(P\rho(\lambda)^TP^{-1}),
		\]
		or equivalently,
		\[
		\rho(\mu)\big(Q\rho(s)^T P^{-1} \big) = \big(Q\rho(s)^T P^{-1}\big)\rho(\lambda).
		\]
		Since $\rho$ is an isomorphism, there exists $t\in \cl_{p,q}$ with $\mu t=t\lambda$, i.e., $\lambda\sim \mu$ (the choice is precisely $t=\rho^{-1} \big( Q\rho(s)^T P^{-1}\big)$).
		
		For the case $p-q\equiv 1\mod 8$ (the case of semi-simple algebra with real underlying representation), it suffices to apply the above argument independently in each component of the direct sum
		\begin{equation}
			\label{EQdecomposition}
			\rho^+(s^+)\rho^+(\mu^+) \oplus \rho^-(s^-)\rho^-(\mu^-) =  \rho^+(\lambda^+)\rho^+(s^+) \oplus \rho^-(\lambda^-)\rho^-(s^-),
		\end{equation}
		taking into account that $\rho^\pm$ is an isomorphism in each simple component (see Subsections~\ref{Repequiv}~and~\ref{SECsemisimple}). 
		
		We now prove symmetry for underlying quaternionic representations. Let us first consider the simple case $(p-q\equiv 4,6 \mod 8)$. For $A,B\in M_n(\mathbb{H})$, the classical property on the transpose of a product does not hold in general. However, a similar relation for the conjugate transpose is valid. Namely, 
		\[
		\overline{AB}^T = \overline{B}^T \overline{A}^T.
		\]
		Thus, the equality $s\mu=\lambda s$ is equivalent to $\overline{\rho(\mu)}^T\overline{\rho(s)}^T=\overline{\rho(s)}^T\overline{\rho(\lambda)}^T$. Lemma~\ref{LEMtranspose} and a similar argument as above yields $\mu t=t\lambda$ with $ t=\rho^{-1} \big( Q\overline{\rho(s)}^T P^{-1}\big)$. Finally, the case $p-q\equiv 5\mod 8$ (the semi-simple case with underlying quaternionic representation) follows readily by arguing in each simple component separately, just as in the case  $p-q\equiv 1\mod 8$.

		To conclude, we give counterexamples for transitivity in the case of non-division algebras. Let $a\in \cl_{p,q}$ be such that $a^2=1$ and define
		\[
		a^+=\frac{1+a}{2},\quad a^{-}=\frac{1-a}{2},
		\]
		so that $a^\pm$ are idempotent zero divisors and $a^+a^-=a^-a^+=0$.  We first note
		note that $a=a^+-a^-\sim a^+$, since $a^+ a =  a^+ =a^+ a^+$ (here we take $s=a^+$). On the other hand, we also have $a^+\sim 0$ (by taking $s=a^-$). However, the relation $a\sim 0$ is not true, since the equality
		\[
		sa = 0\cdot s=0
		\]
		forces $s=0$ due to $a$ being invertible.
	\end{proof}
	
	The arguments used in the proof of Proposition~\ref{PROPrelation} easily yield a characterization of the relation $\sim$ between two right eigenvalues in $\cl_{p,q}$.
	\begin{corollary}\label{CORrelation}
		$\mu\sim\lambda$ if and only if $\rho(\mu)$ and $\rho(\lambda)$ have a common \textnormal{(}standard\textnormal{)} eigenvalue.
	\end{corollary}
	\begin{proof}		
		For the case $p-q\equiv 0,2,3,7\mod 8$ (resp. $p-q\equiv 4,6\mod 8$), we have $\rho(s)\rho(\mu)=\rho(\lambda)\rho(s)$ for some nonzero $s\in \cl_{p,q}$. Since $\rho(s)$ is a nonzero solution to the classical (resp. quaternionic) homogeneous Sylvester equation, the conclusion follows. Indeed, such a solution exists if and only if $\rho(\mu)$ and $\rho(\lambda)$ have a common (standard) eigenvalue (see Lemma~\ref{LEMquatsylvester} for the quaternionic case).
		
		For the semisimple case, we argue in a similar way in each separate component of the decomposition \eqref{EQdecomposition}, and we obtain that at least one of the identities
		\[
		\rho^+(s^+)\rho^+(\mu^+)=\rho^+(\lambda^+)\rho^+(s^+) \quad \text{or}\quad \rho^-(s^-)\rho^-(\mu^-)=\rho^-(\lambda^-)\rho^-(s^-),
		\]
		holds with nonzero $\rho^+(s^+)$ or $\rho^-(s^-)$, respectively. In the first case, we have that $\rho^+(\mu^+)$ and $\rho^+(\lambda^+)$ have a common (standard) eigenvalue, while in the second case the same holds for $\rho^-(\mu^-)$ and $\rho^-(\lambda^-)$. Thus, the full matrices $\rho(\mu)$ and $\rho(\lambda)$ have a common (standard) eigenvalue.
	\end{proof}
	
	\begin{theorem}\label{THMrelationclasses}
		Let $A\in M_n(\cl_{p,q})$ and $\lambda,\mu\in \sigma_R(A)$. If $\lambda,\mu\in[[\nu]]$ for some $\nu\in \sigma(\varrho(A))$ \textnormal{(}or $\nu\in \sigma(\chi\varrho(A))$ if the underlying representation is quaternionic\textnormal{)}, then $\mu\sim \lambda$. In general, the converse is true only in $\cl_{0,0}\cong \mathbb{R}$, $\cl_{0,1}\cong\mathbb{C}$, and $\cl_{0,2}\cong\mathbb{H}$.
	\end{theorem}
	
	\begin{proof}
		The statement concerning $\cl_{0,k}$ for $k=0,1,2$ is clear in both directions. Let us prove the remaining cases. Let $\lambda,\mu\in[[\nu]]$ with $\nu\in \sigma(\varrho(A))$, i.e., $\nu$ is a (standard) eigenvalue of both $\rho(\lambda)$ and $\rho(\mu)$. In this case, the conclusion is given by Corollary~\ref{CORrelation}.
		
		We now show how to construct an example of $A \in M_n(\cl_{p,q})$ with $(p,q)\neq (0,k)$, $k=0,1,2$, such that $\mu\sim \lambda$ but there exists no $\nu\in \sigma(\varrho(A))$ \textnormal{(}or $\nu\in \sigma(\chi\varrho(A))$ if the underlying representation is quaternionic\textnormal{)} such that both $\lambda,\mu \in [[\nu]]$. Let $A\in M_n(\cl_{p,q})$ be such that $\varrho(A)$ has two different (standard) eigenvalues $\nu_1,\nu_2$, and let $x\in \mathbb{R}$ such that $x\not\in \sigma(\varrho(A))$ (or $x\not\in \sigma(\chi\varrho(A))$) and define
		\[
		C_k = \begin{pmatrix}
			\nu_k & 0 &\cdots & 0 \\
			0 & x & \cdots & 0\\
			\vdots & \ddots &\ddots &\vdots \\
			0 & \cdots &\cdots & x
		\end{pmatrix}, \quad k=1,2.
		\]
		It is clear that by taking $\lambda=\rho^{-1}(C_1)$ and $\mu=\rho^{-1}(C_2)$ there holds $\mu\sim \lambda$, by Corollary~\ref{CORrelation}. However, since $x\not\in \sigma(\varrho(A))$ (or $x\not\in \sigma(\chi\varrho(A))$) and $\nu_1\neq \nu_2$, there exists no $\nu\in \sigma(\varrho(A))$ (or $\nu\in \sigma(\chi\varrho(A))$) such that both $\lambda,\mu\in [[\nu]]$.
	\end{proof}
	
	\begin{remark}
		In view of Theorem~\ref{THMrelationclasses}, note that the relation $\mu\sim\lambda$ does not only allow $\lambda,\mu$ to have different generators, but it does not even imply that $\mu \in \sigma_R(A)$ whenever $\mu\sim\lambda$ and $\lambda\in \sigma_R(A)$. Indeed, to see this it suffices to take $A\in M_n(\cl_{p,q})$, $x\in \mathbb{R}$, and $C_1$ as in the proof of Theorem~\ref{THMrelationclasses}, and define $C_2=x\I_n$. In this case, clearly $\lambda=\rho^{-1}(C_1)\sim \rho^{-1}(C_2)=\mu$, by Corollary~\ref{CORrelation}. However, by Corollary~\ref{THM}, $\mu$ is not a right eigenvalue of $A$, since $\varrho(A)$ and $\rho(\mu)$ do not have any common (standard) eigenvalue. This observation leads to the following statement.
	\end{remark}
	\begin{corollary}\label{CORnoeigenval}
		Let $A\in M_n(\cl_{p,q})$ and $\lambda\in \sigma_R(A)$ with eigenvector $v$. If $\mu \sim\lambda$ and $\mu\not\in \sigma_R(A)$, then for any $s$ such that $s\mu=\lambda s$ there holds $vs=0$.
	\end{corollary}
	\begin{proof}
		Let $s\in \cl_{p,q}$ be such that $s\mu=\lambda s$ and let $v$ be a nonzero vector for which $Av=v\lambda$. Then $Avs=v\lambda s=vs\mu$. Since $\mu\not \in \sigma_R(A)$, there cannot exist a nonzero vector $w$ such that $Aw=w\mu$. Thus, for the equality $A(vs)=(vs)\mu$ to hold it is necessary that $vs=0$.
	\end{proof}
	To illustrate the phenomenon described in Corollary~\ref{CORnoeigenval}, let us consider the matrix
	\[
	A=\begin{pmatrix}
		3+e_4+e_{123}-e_{1234}&1-e_{123}\\0&1+e_1-e_2+e_3-e_{12}+e_{13}-e_{23}-e_{123}
	\end{pmatrix}.
	\]
	As shown in detail in Example~\ref{THEexample} below,  the set of standard eigenvalues of  $\varrho(A)$ is $\{2,4,2+2i, 2\sqrt{2}i\}$. We have $\lambda=2(1+e_{123})\in \sigma_R(A)$ with eigenvector $v=\big((1-e_4)(1+e_{123}),0\big)^T$, and $\rho(\lambda)$ has Jordan normal form
	\[
	J_\lambda=\begin{pmatrix}
		4 & 0 \\
		0&0
	\end{pmatrix},
	\]
	i.e., $\lambda\in [[4]]$. Consider now the Jordan normal form
	\[
	J_\mu=\begin{pmatrix}
		-4 & 0 \\
		0&0
	\end{pmatrix},
	\]
	and let $\mu=\rho^{-1}(J_\mu)=-2(1+e_{123})$. It is easy to see that the equality $s\mu=\lambda s$ can only hold if $s=(1-e_{123})c$ with $c=c_0+c_1e_1+c_2e_2+c_3e_3$, $c_\ell\in \mathbb{R}$ (and in this case $s=(1-e_{123})c=c(1-e_{123})$). However, no standard eigenvalue of $J_\mu$ is a standard eigenvalue of $\varrho(A)$. Hence, according to Corollary~\ref{CORnoeigenval}, one should have $vs=0$. This is indeed the case:
	\[
	vs=\begin{pmatrix}
		(1-e_4)(1+e_{123})\\
		0
	\end{pmatrix}(1-e_{123}) c= \begin{pmatrix}
		(1-e_4)(1+e_{123})(1-e_{123})\\
		0
	\end{pmatrix}c = \begin{pmatrix}
		0\\
		0
	\end{pmatrix}.
	\]
	
\section{Comparison between Clifford algebra-valued characteristic pencils and the S-spectrum}\label{S-spectrum}
	
	We now aim to compare the right spectrum of a general operator with the well-known $S$-spectrum. As mentioned in the introduction, the $S$-spectrum of $A\in M_{n}(\cl_{p,q})$ is
	\[
	\sigma_S(A) = \big\{\lambda\in \cl_{p,q}: A^2-2\textrm{Re}(\lambda)A+ |\lambda|^2\I_n \text{ is noninvertible}\big\}
	\]
	and arises as a generalization of the quaternionic right spectrum. A natural question to ask is if in general one has $\sigma_S(A)\subset\sigma_R(A)$ in arbitrary Clifford algebras. By means of specific examples we show that these are different concepts, i.e., there exist matrices $A\in M_{n}(\cl_{p,q})$ such that $ \sigma_R(A)\not\subset \sigma_S(A)$, and likewise $ \sigma_S(A)\not\subset \sigma_R(A)$.  Indeed, we can rewrite $\sigma_S(A)$ and $\sigma_R(A)$ in terms of characteristic pencils as
	\begin{align*}
		\sigma_S(A) &=\big\{\lambda\in \cl_{p,q}: \mathcal{R}_{0,2}(A,\lambda)\text{ is noninvertible}\big\}, \\
		\sigma_R(A) &= \big\{\lambda\in \cl_{p,q}: \mathcal{R}_{p,q}(A,\lambda)\text{ is noninvertible}\big\},
	\end{align*}
	(see \eqref{EQpencil02} and Corollary~\ref{CORcharacCA}). It is worth mentioning that in Section~\ref{sectioncharacteristic operator} we have defined $\mathcal{R}_{0,2}(A,\lambda)$ as a  $\cl_{0,2}$-valued matrix, but given that the coefficients of $\mathcal{R}_{0,2}(A,\lambda)$ are real-valued, one may extend the definition to a $\cl_{p,q}$-valued matrix by simply considering $A\in M_n(\cl_{p,q})$ instead of $A\in M_n(\cl_{0,2})$ (in fact, this is how  the $S$-spectrum for Clifford algebra-valued operators is defined in \cite{Col0811}).

	We also discuss some conditions on $\lambda\in \cl_{p,q}$ under which $\lambda\in \sigma_R(A)\cap \sigma_S(A)$.
	
	Before proceeding further, we discuss the cases where the $S$-spectrum completely contains the right spectrum.
	
	\begin{theorem}\label{THMdivalg}
		Let $A\in M_n(\cl_{0,q})$ and $\lambda\in \cl_{0,q}$ with $q=0,2$. Then  $\lambda\in\sigma_R(A)$ if and only if $\lambda\in\sigma_S(A)$. For $q=1$ the inclusion $\sigma_R(A)\subset \sigma_S(A)$ holds, although the converse is not true in general.
	\end{theorem}
	\begin{proof}
		The quaternionic case $(q=2)$ is well known, as discussed above (it also readily follows from Corollary~\ref{CORcharacCA}). For $q=0,1$, the statements reduce to the classical commutative case and the right spectrum is just the spectrum of $A$. In this case, the commutativity of the product with scalars yields the factorization
		\[
		A^2-2\textrm{Re}(\lambda)A+ |\lambda|^2\I_n  = \big(A-\lambda \I_n\big)\big(A-\overline{\lambda}\I_n\big).
		\]
		On the one hand, if $q=0$ one has $A^2-2\textrm{Re}(\lambda)A+ |\lambda|^2\I_n = \big(A-\lambda \I_n\big)^2$ and clearly $\sigma_R(A)=\sigma_S(A)$, since $A-\lambda \I_n$ is invertible if and only if is square is. Finally, for $q=1$, it is clear that $\sigma_R(A)\subset \sigma_S(A)$, since $A-\lambda \I_n$ is a factor of $A^2-2\textrm{Re}(\lambda)A+ |\lambda|^2\I_n $. On the other hand, it is easy to see that the converse is not true by considering $A=e_1\I_n$. It is clear that $-e_1=\overline{e_1}\in \sigma_S(A)$, but $\sigma_R(A)=\{e_1\}$.
	\end{proof}
	
	\begin{remark}\label{REMcomplexsspec}
		Note that in the complex case ($\cl_{0,1}$), although in general $\sigma_S(A)\not\subset\sigma_R(A)$, one can still derive the weaker conclusion that whenever $\lambda\in \sigma_S(A)$, either $\lambda\in \sigma_R(A)$ or $\overline{\lambda}\in \sigma_R(A)$ (see also Theorem \ref{THMgeneralsspectrum}).
	\end{remark}
	
	\subsection{Independence of the right spectrum and the $S$-spectrum}
	
	We start by noting that the only Clifford algebras for which Theorem~\ref{THMdivalg} is given are those that form division algebras. As we shall now see, for the rest of Clifford algebras the presence of zero divisors breaks the structure of the $S$-spectrum in relation to right eigenvalues. More precisely, one may exploit zero divisors in order to construct operators for which  $ \sigma_R(A)\not\subset \sigma_S(A)$ and $ \sigma_S(A)\not\subset \sigma_R(A)$ simultaneously. The complement to Theorem~\ref{THMdivalg} reads as follows.
	
	\begin{theorem}\label{THMsspecindep}
		Let $A\in M_n(\cl_{p,q})$ with $n\geq 2$ and $\lambda\in \cl_{p,q}$ with either $p\neq 0$ or $p=0$ and $q\geq 3$. Then there exists $A\in M_n(\cl_{p,q})$ such that $ \sigma_R(A)\not\subset \sigma_S(A)$ nor $ \sigma_S(A)\not\subset \sigma_R(A)$.
	\end{theorem}
	\begin{proof}
		Let $a\in \cl_{p,q}$,  $a\neq 1$ satisfying $\textrm{Re}(a)=0$ and such that $|a|^2=1$ and $a^2=1$ (such elements exist in the given Clifford algebras; for instance, $a=e_1$ if $p\neq 0$ or $a=e_{123}$ if $p=0$ and $q\geq 3$). Define the idempotent zero divisors
		\[
		a^+ = \frac{1+a}{2}, \qquad a^{-}=\frac{1-a}{2}
		\] 
		and consider the map
		\[
		A=
		\begin{pmatrix}
			2a^{-}&-a^+\\
			a^+&2a^-
		\end{pmatrix}.
		\]
		For such an operator and $\lambda=a$, we have 
		\[
		A^2-2\textrm{Re}(\lambda)A+|\lambda|^2\I_n = A^2 + \I_n = \begin{pmatrix}
			4a^{-}-a^+ &0\\
			0&4a^--a^+
		\end{pmatrix}+\begin{pmatrix}
			1&0\\
			0&1
		\end{pmatrix} .
		\]	
		Since $1=a^++a^-$, the latter reduces to
		\[
		A^2-2\textrm{Re}(\lambda)A+|\lambda|^2\I_n = 5a^- \I_n,
		\]
		which is not invertible, as $a^-$ is a zero divisor. Thus, $a\in \sigma_S(A)$. Let us check that $a\not\in \sigma_R(A)$. Let $v=(v_1,v_2)^T\in \big(\cl_{p,q}\big)^2$. The equation $Av=va$ is equivalent to the system
		\[
		\begin{cases}
			2a^{-}v_1-a^+v_2 = v_1 a,\\
			a^+v_1+2a^-v_2  = v_2 a.
		\end{cases}
		\]
		Since $a=a^+-a^-$, we get the equivalent system
		\[
		\begin{cases}
			2a^{-}v_1-a^+v_2-v_1 a^++v_1a^- =0 ,\\
			a^+v_1+2a^-v_2- v_2 a^++v_2a^-  =0 .
		\end{cases}
		\] 
		Note that the properties of $a^\pm$ allows one to decompose $\cl_{p,q}$ as
		\[
		\cl_{p,q}= a^+\cl_{p,q} a^+ \oplus a^+\cl_{p,q}a^-\oplus a^-\cl_{p,q}a^+ \oplus a^-\cl_{p,q}a^-.
		\]
		Thus, writing $v_i=a^+v_ia^+ + a^+v_i a^-+a^-v_ia^++a^-v_ia^-$ for $i=1,2$ we obtain
		\[
		\begin{cases}
			-a^+(v_1+v_2)a^++a^+(v_1-v_2)a^-+a^-v_1a^++3a^-v_1a^- =0 ,\\
			a^+(v_1-v_2)a^+ +a^+(v_1+v_2)a^-+a^-v_2a^++3a^-v_2a^- =0 .
		\end{cases}
		\] 
		From the first equation we derive that $a^-v_1a^+=a^-v_1a^- =0$. Combining both equations we similarly obtain $a^+v_1a^+=a^+v_1a^-=0$. Thus, we conclude that $v_1=0$. An analogous argument yields $v_2=0$. This shows that $a\not \in \sigma_R(A)$, since the only solution $v$ to the equation $Av=va$ is $v\equiv 0$. 
		
		Let us now prove that $\sigma_R(A)\backslash \sigma_S(A)\neq \emptyset$. We note that $\lambda=2a^-\in \sigma_R(A)$. Indeed, for $v=(0,a^-)^T$, one has
		\[
		Av = \begin{pmatrix}
			2a^{-}&-a^+\\
			a^+&2a^-
		\end{pmatrix} \begin{pmatrix}
			0\\
			a^-
		\end{pmatrix} = \begin{pmatrix}
			0\\
			2a^-
		\end{pmatrix} = 2a^-\begin{pmatrix}
			0\\
			a^-
		\end{pmatrix}.
		\]
		On the other hand, since $\textrm{Re}(\lambda)=1$ and $|\lambda|^2=2$, we have
		\begin{align*}
			A^2-2\textrm{Re}(\lambda)A+|\lambda|^2\I_n &= A^2 -2A+2 \I_n = \begin{pmatrix}
				2a^-+a^+ & 2a^+\\
				-2a^+	 &2a^-+a^+
			\end{pmatrix} \\
			&= a^+\begin{pmatrix}
				1 & 2 \\ -2 & 1
			\end{pmatrix}+ a^-\begin{pmatrix}
				2 &0 \\0 & 2
			\end{pmatrix}.
		\end{align*}
		Both of these matrices are invertible (in fact, the inverse of $A^2-2\textrm{Re}(\lambda)A+|\lambda|^2\I_n$ is obtained by inverting two component matrices separately with respect to the decomposition determined by $a^\pm$). Thus, $\lambda=2a^{-}\in \sigma_R(A)\backslash \sigma_S(A)$, as desired.	
	\end{proof}
	
	\subsection{The paravector case}
	
	A Clifford number $x\in\cl_{p,q}$ is said to be a paravector if it is of the form
	\[
	x = x_0 + x_1 e_1 +\dots+x_{p+q} e_{p+q},
	\]
	i.e., $x$ has zero component corresponding to the product of any two basis elements $e_i$, $e_j$. We denote the set of paravectors of the Clifford algebra $\cl_{p,q}$ by $\mathbb{P}_{p,q}$.

	For paravectors, the situation is opposite to that of Theorem~\ref{THMsspecindep}. In fact, in this case the $S$-spectrum describes the right spectrum and vice-versa. 
	
	\begin{theorem}\label{paravectors}
		Let $A\in M_n(\cl_{p,q})$ and $\lambda \in \mathbb{P}_{p,q}$ with $p+q\geq 2$. Then $\lambda \in \sigma_R(A)$ if and only if $\lambda \in \sigma_S(A)$. In other words, the right spectrum and the $S$-spectrum is the same when restricted to paravectors. 
	\end{theorem}
	We note that this statement is not valid for $p+q=1$ (in such cases all elements of the algebra are paravectors). See Theorem~\ref{THMdivalg} for the case $p=0$ and $q=1$ and Theorem~\ref{THMsspecindep} for the case $p=1$ and $q=0$.  
	
	In order to prove Theorem~\ref{paravectors}, we need an auxiliary lemma. Denote, for $x\in \mathbb{P}_{p,q}$, $\underline{x}= x_1 e_1 +\dots+x_{p+q} e_{p+q}=x-x_0$.
	\begin{lemma}\label{LEMvectors}
		Let $p+q\geq 2$ and $x\in \mathbb{P}_{p,q}$ with $x=\underline{x}$ (i.e., with zero real part). Then there exists an invertible element $s\in \cl_{p,q}$ such that $xs=-sx$.
	\end{lemma}
	\begin{proof}
		If $p+q$ is even, then $s=e_{12\ldots p+q}$ is clearly invertible and anticommutes with all basis elements $e_k$, and hence $xs=-sx$. On the other hand, if $p+q$ is odd, in particular $p+q\geq 3$. In this case, there exists $s\in \mathbb{P}_{p,q}$ with zero real part such that $x\cdot s=0$, where the inner product is defined by the underlying quadratic form of $\cl_{p,q}$. This is trivial if $x_k=0$ for some $k=1,\ldots ,p+q$. Let us argue for all $x_k\neq 0$. In this case, if $p\geq 2$, one may define
		\[
		s=x_2e_1-x_1e_2.
		\]
		Then $x\cdot s=0$ and $s$ is invertible with inverse $s^{-1} = \frac{\overline{s}}{|s|^2}$. Finally, if $q\geq 2$, one may similarly define
		\[
		s=x_{p+q}e_{p+q-1}-x_{p+q-1}e_{p+q},
		\]
		and the same argument applies. To conclude, we recall that since $s$ and $x$ are paravectors with zero real part, one has
		\[
		xs+sx=s\cdot x=0,
		\]
		i.e., $xs=-sx$.
	\end{proof}

	\begin{proof}[Proof of Theorem~\ref{paravectors}]
		The proof essentially follows the same lines as \cite[Proposition~3.1.9]{FCJGDK18}.	Suppose $\lambda \in \sigma_R(A)$. Then there exists $v \neq 0$ such that $Av = v\lambda$. Since $\lambda$ is a paravector, one has $2\textrm{Re}(\lambda)=\lambda+\overline{\lambda}$ and $|\lambda|^2= \lambda \overline{\lambda}$. Furthermore, taking into account that $\lambda \overline{\lambda}= \overline{\lambda}\lambda$, we have
		\[
		\mathcal{R}^{0,2}(A,\lambda)v = (A^2 - (\lambda+\overline{\lambda}) A + \lambda\overline{\lambda}\I_n) v = v(\lambda^2-(\lambda+\overline{\lambda})\lambda+\lambda\overline{\lambda}) = 0.
		\]
		Thus, $\mathcal{R}^{0,2}(A,\lambda)$ is not injective and therefore not invertible, which yields $\lambda\in \sigma_S(A)$.
		
		Conversely, if $\mathcal{R}^{0,2}(A,\lambda)$ is not invertible, then there exists $v \neq 0$ such that $\mathcal{R}^{0,2}(A,\lambda)v = 0$. We now have two possibilities. Either $Av = v\lambda$, or $Av \neq v\lambda$. In the first case the proof is concluded. For the second case, define $w = Av - v\lambda \neq 0$. Then $w$ is an eigenvector with right eigenvalue $\overline{\lambda}$. Indeed,
		\[
		Aw - w\overline{\lambda} = A^2v - A(v\lambda) - Av\overline{\lambda} + v\lambda \overline{\lambda} =\mathcal{R}^{0,2}(A,\lambda)v = 0.
		\]
		We now construct an eigenvector with right eigenvalue $\lambda$. Let $\mu=\underline{\mu}\in \mathbb{P}_{p,q}$ (i.e., with zero real part). By Lemma~\ref{LEMvectors}, there exists $s\in \cl_{p,q}$ invertible such that $s\underline{\lambda}=-\underline{\lambda} s$. For this $s$, we have
		\[
		s\lambda = s(\lambda_0+\underline{\lambda})=(\lambda_0-\underline{\lambda})s = \overline{\lambda} s,
		\]
		and therefore $\widetilde{w}=ws$ is an eigenvector with right eigenvalue $\lambda$ (note that $\widetilde{w}$ cannot be the zero vector, since $s$ is invertible). Indeed, since $w$ is an eigenvector with right eigenvalue $\overline{\lambda}$, 
		\[
		A\widetilde{w} = (Aw)s = w\overline{\lambda}s = ws\lambda =\widetilde{w}\lambda.,
		\]
		i.e., $\lambda\in \sigma_R(A)$.
	\end{proof}
	
	\subsection{Further remarks on the $S$-spectrum}
	In the proof of Theorem~\ref{paravectors} one can see a fundamentally different way of defining the $S$-spectrum of a matrix $A\in M_n(\cl_{p,q})$. We define the generalized $S$-spectrum of $A$ as
	\begin{equation}\label{Sspectrum}
		\sigma_S^G(A) = \big\{ \lambda \in \cl_{p,q} : A^2 - (\lambda + \overline{\lambda}) A + \lambda \overline{\lambda}\I_n \text{ is noninvertible} \big\}.
	\end{equation}
	Of course, for the quaternionic case (where it was originally introduced), both definitions are equivalent. The definition is also equivalent when applied to paravectors. However, in general Clifford algebras the situation is radically different. As already seen in Theorem~\ref{THMsspecindep}, $\sigma_S(A)$ is different from $\sigma_R(A)$. However, under definition \eqref{Sspectrum}, one actually has, for $(p,q)=(2,0),(1,1),(0,2)$,
	\[
	\sigma_S^G(A) = \sigma_R(A).
	\]
	In order to prove this claim, one can easily compute the Clifford algebra-valued characteristic pencil for these values of $(p,q)$ using Corollary~\ref{CORcharacCA} and obtain
	\[
	\mathcal{R}_{p,q}(A,\lambda) =  A^2 - (\lambda + \overline{\lambda}) A + \lambda \overline{\lambda}\I_n .
	\]
	Thus, when defined as in \eqref{Sspectrum}, the $S$-spectrum is the suitable object describing the right spectrum in any two-dimensional Clifford algebra.

	For the generalized $S$-spectrum $\sigma^G_S(A)$ from \eqref{Sspectrum} in general Clifford algebras, the situation is similar to the complex case (Remark~\ref{REMcomplexsspec}) whenever $\lambda+\overline{\lambda}$ and $\lambda\overline{\lambda}$ are assumed to be real.

	\begin{theorem}\label{THMgeneralsspectrum}
		Let $p+q\geq 3$ and $A\in M_n(\cl_{p,q})$. Assume that $\lambda\in \cl_{p,q}$  is such that both  $\lambda+\overline{\lambda}$ and $\lambda\overline{\lambda}$ are real.
		\begin{enumerate}[label=\textnormal{(\roman{*})}]
			\item If $\lambda\in \sigma_R(A)$, then $\lambda\in \sigma^G_S(A)$;
			\item If $\lambda\in \sigma^G_S(A)$, then either $\lambda\in \sigma_R(A)$ or $\overline{\lambda}\in \sigma_R(A)$;
		\end{enumerate}
	\end{theorem}
	\begin{proof}
		\begin{enumerate}[wide,label=\textnormal{(\roman{*})}]
			\item \label{item1} Let $v\in (\cl_{p,q})^n$, $v\neq 0$, be such that $Av=v\lambda$. Then,
			\[
			(A^2-(\lambda+\overline{\lambda})A+\lambda\overline{\lambda}\I_n)v = \lambda^2 v - \lambda^2v -\overline{\lambda}\lambda v + \lambda\overline{\lambda }v= (\lambda\overline{\lambda }-\overline{\lambda}\lambda )v.
			\]
			It is left to check that under the assumptions on $\lambda$, the product $\lambda\overline{\lambda}$ commutes. Since $\lambda+\overline{\lambda}$ is real, we have
			\[
			\lambda^2+\lambda\overline{\lambda}= \lambda(\lambda+\overline{\lambda}) = (\lambda+\overline{\lambda})\lambda = \lambda^2+\overline{\lambda}\lambda,
			\]
			i.e., $\lambda\overline{\lambda}=\overline{\lambda}\lambda$.
			\item The proof of this statement is contained in the first part of the proof of Theorem~\ref{paravectors}, which relies on the fact that both  $\lambda+\overline{\lambda}$ and $\lambda\overline{\lambda}$ are real.\qedhere
		\end{enumerate}
	\end{proof}
	
	\begin{remark}
		From the proof of  \ref{item1} of Theorem~\ref{THMgeneralsspectrum} it is clear that the conclusion also holds if one only assumes that $\lambda+\overline{\lambda}$ is real, without any further assumption on $\lambda\overline{\lambda}$.
	\end{remark}
	
	In relation to Theorem~\ref{THMgeneralsspectrum}, we also refer the reader to \cite{CGKS22}, where universality properties of the $S$-spectrum are studied in general associative real algebras $\mathcal{A}$ with an involution $\overline{\cdot}$ and the property that for $a\in\mathcal{A}$ one has $a+\overline{a}$ and $a\overline{a}\in \mathbb{R}$.

\section{Periodicity of Clifford algebras and the eigenvalue problem}\label{SECperiodicity}
	A natural question is whether the periodicity of Clifford algebras can be exploited to solve the eigenvalue problem in higher dimensional algebras. We recall the isomorphisms that yield periodicity relations in terms of signatures \cite[Theorem 4.3]{Vaz16}
	\[
	\cl_{p,q+8}\cong \cl_{p,q}\otimes \cl_{0,8},\qquad \cl_{p+8,q}\cong \cl_{p,q}\otimes \cl_{0,8},\qquad \cl_{r+4,s+4}\cong \cl_{r,s}\otimes \cl_{0,8},
	\]
	where the tensor product is taken over $\mathbb{R}$. Throughout this section we denote by $\mathbb{A}_{p,q}$ either of the algebras $\cl_{p,q+8}$, $\cl_{p+8,q}$, or $\cl_{r+4,s+4}$, for $p,q\geq 0$ and by $f$ the isomorphism
	\[
	f:\mathbb{A}_{p,q}\to \cl_{p,q}\otimes \cl_{0,8}.
	\]
	An example of such an isomorphism in $\cl_{0,9}\cong \cl_{0,1}\otimes\cl_{0,8}$ is  generated by the relations
	\begin{align}\label{isomorphismexample}
		\begin{split}
			f (1)&=1\otimes 1,\quad f (e_1)=1\otimes e_1,\quad f (e_2)=1\otimes e_2,\quad f (e_3)=1\otimes e_3,\quad f (e_4)=1\otimes e_4, \\
			f (e_5)&=1\otimes e_5,\quad f (e_6)=1\otimes e_6,\quad f (e_7)=1\otimes e_7,\quad f (e_8)=1\otimes e_8,\quad f (e_9)=e_1\otimes e_{12345678}.
		\end{split}
	\end{align} 
	
	The isomorphism $f$ naturally extends to any matrix $M_{r, s}(\mathbb{A}_{p,q})$ when applied entrywise. Explicitly, 
	\begin{align}\label{isomorphism}
		\begin{split}
			F: M_{r, s}(\mathbb{A}_{p,q})&\longrightarrow M_{r, s}(\cl_{p,q}\otimes\cl_{0,8})\\
			A=(a_{m\ell})_{m,\ell=1}^{r,s}&\longmapsto F(A):= (f(a_{m\ell}))_{m,\ell=1}^{r,s}.
		\end{split}
	\end{align}
	
	As we shall now see, in general this periodicity of Clifford algebras cannot be used to reduce the eigenvalue problem to lower-dimensional algebras, besides the trivial case where $F(A)$ has Kronecker product structure (with its entries being tensor products themselves).

	\begin{theorem}\label{periodicity}
		Let $A\in M_n(\mathbb{A}_{p,q})$ and suppose that there are matrices $B=(b_{ij})\in M_{n_1}(\cl_{p,q})$ and $C=(c_{ij})\in M_{n_2}(\cl_{0,8})$ such that  $F(A)$ is written, in block form, as
		\[
		F(A)= \begin{pmatrix}
			M_{11} & M_{12} & \dots & M_{1 n_1}\\
			M_{21} & M_{22} & \dots & M_{2 n_1} \\
			\vdots  & \ddots & \ddots & \vdots \\
			M_{n_1 1} & M_{n_1 2}& \dots &M_{n_1n_1}
		\end{pmatrix}, \quad \text{where} \quad M_{m\ell} = \begin{pmatrix}
			b_{m\ell} \otimes c_{11} & b_{m\ell}\otimes c_{12} &\dots &b_{m\ell} \otimes c_{1n_2} \\
			b_{m\ell}\otimes c_{21}& \ddots&\ddots&\vdots\\
			\vdots &\ddots &\ddots &  \vdots\\
			b_{m\ell}\otimes c_{n_2 1} & \dots &\dots &  b_{m\ell}\otimes c_{n_2 n_2}
		\end{pmatrix}.
		\]
		Then, for $\lambda\in \sigma_R(B)$ and $\mu\in \sigma_R(C)$ we have $f^{-1}(\lambda\otimes \mu)\in\sigma_R (A)$.
	\end{theorem}
	\begin{proof}
		Suppose that $\lambda\in \sigma_R(B)$ and $\mu\in \sigma_R(C)$. Then there exists $v\in (\cl_{p,q})^{n_1}\setminus\{0\}$ and $w\in (\cl_{0,8})^{n_2}\setminus\{0\}$ such that $B v = v \lambda$ and $C w= w\mu$.  Thus, defining $V\in (\cl_{p,q})^{n_1 n_2}$ block-wise by
		\[
		V = \begin{pmatrix}
			V_1\\ V_2\\ \vdots \\ V_{n_1}
		\end{pmatrix},\qquad\text{where } 
		V_\ell= \begin{pmatrix}
			v_\ell\otimes w_1\\ v_\ell\otimes w_2\\ \vdots \\ v_\ell \otimes w_{n_2}
		\end{pmatrix} \text{ for } 1\leq \ell\leq n_1,
		\]
		we have that $\lambda\otimes \mu$ is a right eigenvalue of $F(A)$ with eigenvector $V$. Indeed, block-wise multiplication yields
		\begin{align*}
			F(A)V&= \begin{pmatrix}
				M_{11} & M_{12} & \dots & M_{1 n_1}\\
				M_{21} & M_{22} & \dots & M_{2 n_1} \\
				\vdots  & \ddots & \ddots & \vdots \\
				M_{n_1 1} & M_{n_1 2}& \dots &M_{n_1n_1}
			\end{pmatrix}\begin{pmatrix}
				v_\ell\otimes w_1\\ v_\ell\otimes w_2\\ \vdots \\ v_\ell \otimes w_{n_2}
			\end{pmatrix}  = 
			\begin{pmatrix}
				\sum_{\ell=1}^{n_1} M_{1\ell} V_\ell\\
				\sum_{\ell=1}^{n_1} M_{2\ell} V_\ell\\
				\vdots \\
				\sum_{\ell=1}^{n_1} M_{n_{1}\ell} V_\ell
			\end{pmatrix}.
		\end{align*}
		For $1\leq \ell \leq n_1$ and $1\leq m\leq n_2$, we have
		\begin{align*}
			M_{m\ell} V_\ell &= \begin{pmatrix}
				b_{m\ell} \otimes c_{11} & b_{m\ell}\otimes c_{12} &\dots &b_{m\ell} \otimes c_{1n_2} \\
				b_{m\ell}\otimes c_{21}& \ddots&\ddots&\vdots\\
				\vdots &\ddots &\ddots &  \vdots\\
				b_{m\ell}\otimes c_{n_2 1} & \dots &\dots &  b_{m\ell}\otimes c_{n_2 n_2}
			\end{pmatrix}\begin{pmatrix}
				v_\ell\otimes w_1\\ v_\ell\otimes w_2\\ \vdots \\ v_\ell \otimes w_{n_2}
			\end{pmatrix}\\
			&= \begin{pmatrix}
				b_{m\ell}v_\ell \otimes \sum_{d=1}^{n_2} c_{1d}w_d\\
				b_{m\ell}v_\ell \otimes \sum_{d=1}^{n_2} c_{2d}w_d\\
				\vdots \\
				b_{m\ell}v_\ell \otimes \sum_{d=1}^{n_2} c_{n_2d}w_d
			\end{pmatrix}=\begin{pmatrix}
				b_{m\ell}v_\ell \otimes w_1\mu \\
				b_{m\ell}v_\ell \otimes w_2\mu\\
				\vdots \\
				b_{m\ell}v_\ell \otimes w_{n_2}\mu
			\end{pmatrix},
		\end{align*}
		where in the last equality we have used that $Cw=w\mu$, which implies that for each $1\leq h\leq n_2$ there holds
		\[
		\sum_{d=1}^{n_2} c_{hd}w_d = w_h\mu.
		\]
		A similar argument following from $Bv=v\lambda$ yields, for $1\leq m\leq n_1$,
		\[
		\sum_{\ell=1}^{n_1} M_{m\ell} V_\ell = \begin{pmatrix}
			\sum_{\ell=1}^{n_1}b_{m\ell}v_\ell \otimes w_1\mu \\
			\sum_{\ell=1}^{n_1}b_{m\ell}v_\ell \otimes w_2\mu \\
			\vdots \\
			\sum_{\ell=1}^{n_1}b_{m\ell}v_\ell \otimes w_{n_2}\mu 
		\end{pmatrix}
		= 
		\begin{pmatrix}
			v_m\lambda \otimes w_1\mu \\
			v_m\lambda \otimes w_2\mu \\
			\vdots \\
			v_m\lambda \otimes w_{n_2}\mu 
		\end{pmatrix} = \begin{pmatrix}
			(v_m \otimes w_1)(\lambda\otimes\mu) \\
			(v_m \otimes w_2)(\lambda\otimes\mu) \\
			\vdots \\
			(v_m \otimes w_{n_2})(\lambda\otimes\mu) 
		\end{pmatrix}=V_m (\lambda\otimes\mu).
		\]
		Combining the above identities, we get
		\[
		F(A)V = \begin{pmatrix}
			\sum_{\ell=1}^{n_1} M_{1\ell} V_\ell\\
			\sum_{\ell=1}^{n_1} M_{2\ell} V_\ell\\
			\vdots \\
			\sum_{\ell=1}^{n_1} M_{n_{1}\ell} V_\ell
		\end{pmatrix} = \begin{pmatrix}
			V_1\\ V_2\\ \vdots \\ V_{n_1}
		\end{pmatrix}(\lambda\otimes\mu) = V(\lambda\otimes\mu),
		\]
		as desired (note that since $v,w\neq 0$, necessarily $V\neq 0$). To conclude, we apply $F^{-1}$ to the last equality and obtain
		\begin{align*}
			AF^{-1}(V)= F^{-1}(V)f^{-1}(\lambda \otimes \mu).
		\end{align*}
		and, as $F^{-1}(V)\neq 0$, it follows that  $f^{-1}(\lambda\otimes \mu)\in\sigma_R (A)$.
	\end{proof}
	
	\begin{remark}
		The particular structure of $F(A)$ in Theorem~\ref{periodicity} precisely that of the usual Kronecker product of matrices. Indeed, if the entries of $B$ and $C$ were complex, then the blocks $M_{ij}$ would be of the form
		\[
		M_{ij}=b_{ij}C,
		\]
		so that $F(A)$  would simply be the Kronecker product $B\otimes C$. In particular, if $\lambda\in\sigma(B)$ has associated eigenvector $v$ and $\mu\in\sigma(C)$ has associated eigenvector $w$, then their product $\lambda\mu$ is an eigenvalue of $F(A)=B\otimes C$ with associated eigenvector $v\otimes w$.
		
		In the setting of Theorem~\ref{periodicity}, however, the entries of $B$ and $C$ belong to the noncommutative Clifford algebras $\mathbb{R}_{p,q}$ and	$\mathbb{R}_{0,8}$, respectively, whereas the entries of $F(A)$ are tensor products of the form $a_{ij} = b_{kl}\otimes c_{rs}$ with $b_{kl}\in\cl_{p,q}$ and $c_{rs}\in\cl_{0,8}$. Thus, $F(A)$ cannot be identified with the usual Kronecker product of matrices over a field.
	\end{remark}
	\begin{example} Consider the matrix $A \in M_2(\cl_{0,9})$ given by
		\[
		A=\begin{pmatrix}
			e_{123456789}&e_{13456789}\\
			e_{3456789}&-e_{23456789}
		\end{pmatrix}
		\]
		Using the isomorphisms in \eqref{isomorphismexample} and \eqref{isomorphism} we obtain
		\[
		F(A)=\begin{pmatrix}
			e_1\otimes 1&e_1\otimes e_2\\
			e_1\otimes(-e_{12})&e_1\otimes e_1
		\end{pmatrix}. 
		\]
		Hence, $F(A)$ is as in Theorem~\ref{periodicity}, with
		\[
		B = e_1, \qquad C = \begin{pmatrix}
			1&e_{2}\\
			-e_{12}&e_{1}
		\end{pmatrix}
		\]
		Clearly, $\lambda=e_1$ is a right eigenvalue of $B$ (with corresponding eigenvector $v=1$). Moreover, $\mu=1+e_1$ is a right eigenvalue of $C$ (with corresponding eigenvector $w=(e_2,e_1)^T$). Thus, $e_1\otimes  (1+e_1)$ is a right eigenvalue of $F(A)$. Hence, the Clifford number $f^{-1}(e_1\otimes  (1+e_1))=e_{123456789}-e_{23456789}\in \cl_{0,9}$ is a right eigenvalue of $A$. This can be  explicitly checked with the eigenvector 
		\[
		u=(e_{13456789},-e_{23456789})^T.
		\] 
	\end{example}
	The structure of the matrix $F(A)$ in Theorem~\ref{periodicity} is rather restrictive. In general there may not exist $B\in M_{n_1}(\cl_{p,q})$ and $C\in M_{n_2}(\cl_{0,8})$ that satisfy the assumptions of Theorem \ref{periodicity}. A simple example is the diagonal matrix $A\in M_2(\cl_{0,9})$,
	\[A=\begin{pmatrix}
		e_1&0\\ 0&e_9
	\end{pmatrix}.
	\]
	By \eqref{isomorphismexample} and \eqref{isomorphism}, we have
	\[
	F\begin{pmatrix}
		e_1&0\\ 0&e_9
	\end{pmatrix}=\begin{pmatrix}
		1\otimes e_1&0\\ 0&e_1\otimes e_{12345678}
	\end{pmatrix}.
	\]
	It is easy to see that there do not exist matrices $B\in M_{n_1}(\cl_{0,1})$ and $C\in M_{n_2}(\cl_{0,8})$ that satisfy the  assumptions  of Theorem \ref{periodicity}. Indeed, if this was the case, then either $n_1=1$ and $n_2=2$, or $n_1=2$ and $n_2=1$. In the first case we have
	\[
	B = b\in \cl_{0,1}, \qquad C=\begin{pmatrix}
		c_1 & 0 \\
		0 &  c_2
	\end{pmatrix}\in M_2(\mathbb{R}_{0,8}),
	\]
	leading to the system
	\[
	\begin{cases}
		b\otimes c_1 = 1\otimes e_1,\\
		b\otimes c_2 = e_1\otimes e_{12345678},
	\end{cases}
	\]
	which does not have any solution. In the second case we have
	\[
	B=\begin{pmatrix}
		b_1 & 0 \\
		0 &  b_2
	\end{pmatrix} \in M_2(\mathbb{R}_{0,1}),\qquad 	C = c \in \cl_{0,8},
	\]
	leading to the system
	\[
	\begin{cases}
		b_1\otimes c = 1\otimes e_1,\\
		b_2\otimes c = e_1\otimes e_{12345678},
	\end{cases}
	\]
	which does not have any solution either.

	\section{Examples}\label{SECex}
	
	In this section we give explicit examples for the above introduced objects in some Clifford algebras. To this end, we rely on the representations described in Subsection~\ref{SUBSECexplicitrepresentations}.
	
	\subsection{Characteristic pencils in $\cl_{p,q}$ with $p+q=2$ and the $S$-spectrum}\label{SUBSECexamples2dim}
	
	As mentioned in Section~\ref{S-spectrum}, the quaternionic $S$-spectrum
	\[
	\sigma_S(A) = \big\{\lambda\in \cl_{0,2}: A^2-2\textrm{Re}(\lambda)A+ |\lambda|^2\I_n \text{ is noninvertible}\big\}
	\]
	can equivalently be defined as
	\begin{equation*}
		\sigma_S(A) = \big\{ \lambda \in \cl_{0,2} : A^2 - (\lambda + \overline{\lambda}) A + \lambda \overline{\lambda}\I_n \text{ is noninvertible} \big\}.
	\end{equation*}
	Taking $\lambda\in \cl_{p,q}$ rather than $\lambda\in \cl_{0,2}$ in the latter definition gives rise to the generalized $S$-spectrum $\sigma_S^G(A)$ (cf. \eqref{Sspectrum}). We now show that $\sigma_S^G(A)$ also describes the right spectrum in the Clifford algebras $\cl_{1,1}$ and $\cl_{2,0}$. To avoid confusion, we write subindices on the spinor representations of $\cl_{1,1}$ and $\cl_{2,0}$ (namely, $\rho_{1,1}$ and $\rho_{2,0}$).
	
	Indeed, Examples~\ref{EXrep11} and~\ref{EXrep20} yield, for $\lambda=\lambda_0+\lambda_1e_1+\lambda_2e_2+\lambda_{12}e_{12}\in \cl_{1,1}$ (or $\in \cl_{2,0}$),
	\[
	\rho_{1,1}(\lambda) = \begin{pmatrix}
		\lambda_0+\lambda_1& \lambda_2+\lambda_{12}\\
		-\lambda_2+\lambda_{12}&\lambda_0-\lambda_1
	\end{pmatrix}\qquad \text{and}\qquad \rho_{2,0}(\lambda) =\begin{pmatrix}
		\lambda_0+\lambda_1& \lambda_2+\lambda_{12}\\
		\lambda_2-\lambda_{12}&\lambda_0-\lambda_1
	\end{pmatrix},
	\]
	respectively. Noting that
	\[
	\det(\rho_{1,1}(\lambda))=\lambda_0^2-\lambda_1^2+\lambda_2^2-\lambda_{12}^2 = \lambda\overline{\lambda}=\overline{\lambda}\lambda,\qquad \det(\rho_{2,0}(\lambda))=\lambda_0^2-\lambda_1^2-\lambda_2^2+\lambda_{12}^2=\lambda\overline{\lambda}=\overline{\lambda}\lambda, 
	\]
	and that $\textrm{tr}(\rho_{1,1}(\lambda)) = 2\lambda_0=2\textrm{Re}(\lambda)=\lambda+\overline{\lambda}$ (also $\textrm{tr}(\rho_{2,0}(\lambda)) = 2\lambda_0=2\textrm{Re}(\lambda)=\lambda+\overline{\lambda}$), we get, by Definition~\ref{DEFpencilsclifalg},
	\begin{align}
		\mathcal{R}_{1,1}(A,\lambda) &= A^2- \textrm{tr}(\rho_{1,1}(\lambda))A+\det(\rho_{1,1}(\lambda)) \I_n= A^2- (\lambda+\overline{\lambda})A+ \lambda\overline{\lambda}\I_n,\label{EQsspec11} \\
		\mathcal{R}_{2,0}(A,\lambda) &=A^2- \textrm{tr}(\rho_{2,0}(\lambda))A+\det(\rho_{2,0}(\lambda)) \I_n= A^2- (\lambda+\overline{\lambda})A+ \lambda\overline{\lambda}\I_n.\label{EQsspec20}
	\end{align}
	Thus, all three characteristic pencils $\mathcal{R}_{0,2}(A,\lambda)$, $\mathcal{R}_{1,1}(A,\lambda)$, and $\mathcal{R}_{2,0}(A,\lambda)$ have the same expression in terms of $\lambda$ and the involution $\overline{\cdot}$. In other words, the generalized $S$-spectrum $\sigma^G_S(A)$ is precisely the right spectrum in all Clifford algebras $\cl_{p,q}$ with $p+q=2$, by Corollary~\ref{CORcharacCA} and identities \eqref{EQsspec11} and \eqref{EQsspec20}. 
											
	\subsection{Characteristic pencils in $\cl_{p,q}$ with $p+q=3$ and the $S$-spectrum}\label{SUBSECexamples3dim}
	
	Surprisingly, when moving to higher dimensional Clifford algebras (with $p+q=3$), one may show by means of the corresponding characteristic pencils that the right spectrum is actually described by the generalized $S$-spectrum itself in the simple case, or by the $S$-spectrum in each simple component in the semisimple case. This was already observed for $\cl_{0,3}$ in Subsection~\ref{subsec3.2}. We now treat the remaining cases. As above, here we write subindices on the spinor representations of the corresponding Clifford algebras. This relation with the generalized $S$-spectrum does not extend to higher dimensions (see, e.g., the clase of $\cl_{0,4}$ in Subsection~\ref{SUBSECcl04} below).
	
	\subsubsection{Characteristic pencil in $\cl_{3,0}$}
	Using the representation of $\cl_{3,0}$ given in Example~\ref{EXrep30} we have, for $\lambda = \lambda_0 + \lambda_1 e_1 + \lambda_2 e_2 + \lambda_3 e_3 + \lambda_{12} e_{12} + \lambda_{13} e_{13} + \lambda_{23} e_{23} + \lambda_{123} e_{123}$,
	\[
	\rho_{3,0}(\lambda) = \begin{pmatrix}
		\lambda_0+\lambda_3+i(\lambda_{12}+\lambda_{123}) & \lambda_1-\lambda_{13}+i(-\lambda_2+\lambda_{23})\\
		\lambda_1+\lambda_{13}+i(\lambda_2+\lambda_{23})&
		\lambda_0-\lambda_3+i(-\lambda_{12}+\lambda_{123}) 
	\end{pmatrix}.
	\]
	Thus,
	\begin{align*}
		\textrm{tr}(\rho_{3,0}(\lambda))&=2(\lambda_0+\lambda_{123}i),\\
		\det(\rho_{3,0}(\lambda)) &= \lambda_0^2-\lambda_1^2-\lambda_2^2-\lambda_3^2+\lambda_{12}^2+\lambda_{13}^2+\lambda_{23}^2-\lambda_{123}^2+2i(\lambda_0\lambda_{123}-\lambda_1\lambda_{23}+\lambda_2\lambda_{13}-\lambda_3\lambda_{12}).
	\end{align*}
	Since $\rho(e_{123})=i\I_2$, the resulting characteristic pencil is, by Definition~\ref{DEFpencilsclifalg},
	\begin{align*}
		\mathcal{R}_{3,0}(A,\lambda)& = A^2-\big(\textnormal{Re}(\textnormal{tr}(\rho_{3,0}(\lambda)))+\textnormal{Im}(\textnormal{tr}(\rho_{3,0}(\lambda)))e_{123}\big)A\\
		&\phantom{=} +\big(\textnormal{Re}(\det(\rho_{3,0}(\lambda)))+\textnormal{Im}(\det(\rho_{3,0}(\lambda)))e_{123}\big) \I_n\\
		& = A^2-2\big(\lambda_0+\lambda_{123}e_{123}\big)A \\
		&\phantom{=}+\big(\lambda_0^2-\lambda_1^2-\lambda_2^2-\lambda_3^2+\lambda_{12}^2+\lambda_{13}^2+\lambda_{23}^2-\lambda_{123}^2+2(\lambda_0\lambda_{123}-\lambda_1\lambda_{23}+\lambda_2\lambda_{13}-\lambda_3\lambda_{12})e_{123}\big) \I_n.
	\end{align*}
	Noting that $2\big(\lambda_0+\lambda_{123}e_{123}\big)=\lambda+\overline{\lambda}$ and
	\[
	\lambda_0^2-\lambda_1^2-\lambda_2^2-\lambda_3^2+\lambda_{12}^2+\lambda_{13}^2+\lambda_{23}^2-\lambda_{123}^2+2(\lambda_0\lambda_{123}-\lambda_1\lambda_{23}+\lambda_2\lambda_{13}-\lambda_3\lambda_{12})e_{123} = \lambda\overline{\lambda}=\overline{\lambda} \lambda,
	\]
	we conclude that $\mathcal{R}_{3,0}(A,\lambda)=A^2 - (\lambda + \overline{\lambda}) A + \lambda \overline{\lambda}\I_n $.
	.

	\subsubsection{Characteristic pencil in $\cl_{1,2}$}
	The representation of $\cl_{1,2}$ given in Example~\ref{EXrep12} yields, for $\lambda = \lambda_0 + \lambda_1 e_1 + \lambda_2 e_2 + \lambda_3 e_3 + \lambda_{12} e_{12} + \lambda_{13} e_{13} + \lambda_{23} e_{23} + \lambda_{123} e_{123}$,
	\[
	\rho_{1,2}(\lambda)= \begin{pmatrix}
		\lambda_0+\lambda_1-i(\lambda_{23}+\lambda_{123}) & \lambda_3+\lambda_{13}+i(\lambda_2+\lambda_{12})\\
		-\lambda_3+\lambda_{13}+i(\lambda_2-\lambda_{12}) & \lambda_0-\lambda_1+i(\lambda_{23}-\lambda_{123})
	\end{pmatrix}.
	\]
	In this case,
	\begin{align*}
		\textrm{tr}(\rho_{1,2}(\lambda))&=2(\lambda_0-\lambda_{123}i),\\
		\det(\rho_{1,2}(\lambda)) &= \lambda_0^2-\lambda_1^2+\lambda_2^2+\lambda_3^2-\lambda_{12}^2-\lambda_{13}^2+\lambda_{23}^2-\lambda_{123}^2+2i(-\lambda_0\lambda_{123}+\lambda_1\lambda_{23}-\lambda_2\lambda_{13}+\lambda_3\lambda_{12}).
	\end{align*}
	Since $\rho(e_{123})=-i\I_2$, the corresponding characteristic pencil is, by Definition~\ref{DEFpencilsclifalg},
	\begin{align*}
		\mathcal{R}_{1,2}(A,\lambda)& = A^2-\big(\textnormal{Re}(\textnormal{tr}(\rho_{1,2}(\lambda)))-\textnormal{Im}(\textnormal{tr}(\rho_{1,2}(\lambda)))e_{123}\big)A\\
		&\phantom{=} +\big(\textnormal{Re}(\det(\rho_{1,2}(\lambda)))-\textnormal{Im}(\det(\rho_{1,2}(\lambda)))e_{123}\big) \I_n\\
		& = A^2-2\big(\lambda_0+\lambda_{123}e_{123}\big)A \\
		&\phantom{=}+\big(\lambda_0^2-\lambda_1^2-\lambda_2^2-\lambda_3^2+\lambda_{12}^2+\lambda_{13}^2+\lambda_{23}^2-\lambda_{123}^2+2(\lambda_0\lambda_{123}-\lambda_1\lambda_{23}+\lambda_2\lambda_{13}-\lambda_3\lambda_{12})e_{123}\big) \I_n.
	\end{align*}
	Similar to the case of $\cl_{3,0}$, there holds $2\big(\lambda_0+\lambda_{123}e_{123}\big)=\lambda+\overline{\lambda}$ and
	\[
	\lambda_0^2-\lambda_1^2-\lambda_2^2-\lambda_3^2+\lambda_{12}^2+\lambda_{13}^2+\lambda_{23}^2-\lambda_{123}^2+2(\lambda_0\lambda_{123}-\lambda_1\lambda_{23}+\lambda_2\lambda_{13}-\lambda_3\lambda_{12})e_{123} = \lambda\overline{\lambda}=\overline{\lambda} \lambda.
	\]
	Therefore, $\mathcal{R}_{1,2}(A,\lambda)=A^2 - (\lambda + \overline{\lambda}) A + \lambda \overline{\lambda}\I_n $. 
	
	\subsubsection{Characteristic pencil in $\cl_{2,1}$}
	
	The representation of $\cl_{2,1}$ given in Example~\ref{EXidentf21} yields, for $\lambda = \lambda_0 + \lambda_1 e_1 + \lambda_2 e_2 + \lambda_3 e_3 + \lambda_{12} e_{12} + \lambda_{13} e_{13} + \lambda_{23} e_{23} + \lambda_{123} e_{123}$, the block matrix
	\[
	\rho_{2,1}(\lambda)  = \begin{pmatrix}
		\rho_{2,1}^+ (\lambda^+ ) & 0 \\
		0 & 	\rho_{2,1}^- (\lambda^- ) 
	\end{pmatrix},
	\]
	where $\lambda^\pm = (\lambda_0\pm\lambda_{123})+(\lambda_1\pm\lambda_{23})e_1+(\lambda_2\mp\lambda_{13})e_2+(\lambda_{12}\mp\lambda_3)e_{12}$. By the invariance of $\mathcal{R}_{p,q}$ with respect to representations and the fact that $\cl_{2,1}f^\pm\cong \cl_{2,0}$, we have $\textrm{tr}(\rho_{2,1}^\pm (\lambda^\pm)) = \rho_{2,0}(\lambda^\pm)$ and $\det(\rho^\pm_{2,1}(\lambda^\pm))= \det(\rho_{2,0}(\lambda^\pm))$. Thus, by  Definition~\ref{DEFpencilsclifalg} and identity \eqref{EQsspec20}, one simply has
	\begin{align*}
		\mathcal{R}_{2,1}(A,\lambda) &= \mathcal{R}_{2,0}(A^+,\lambda^+) \mathcal{R}_{2,0} (A^-,\lambda^-)  \\ &=\big((A^+)^2-(\lambda^++\overline{\lambda^+})A^++\lambda^+\overline{\lambda^+}\I_{n}\big)\big((A^-)^2-(\lambda^-+\overline{\lambda^-})A^-+\lambda^-\overline{\lambda^-}\I_{n}\big).
	\end{align*}
	
	Summarizing, it is clear that the right spectrum of $A\in M_{\cl_{p,q}}$ with $p+q=3$ is still related (if not characterized) by the generalized $S$-spectrum $\sigma^G_S(A)$. In particular, for $p+q=3$, the right spectrum consists of the $\lambda\in \cl_{p,q}$ such that  $\mathcal{R}_{p,q}(A,\lambda)$ is noninvertible, where
	\[
	\mathcal{R}_{p,q}(A,\lambda)  = A^2 - (\lambda + \overline{\lambda}) A + \lambda \overline{\lambda}\I_n ,
	\]
	for $(p,q)=(3,0),(1,2)$, and
	\[
	\mathcal{R}_{p,q}(A,\lambda)   = \big((A^+)^2-(\lambda^++\overline{\lambda^+})A^++\lambda^+\overline{\lambda^+}\I_{n}\big)\big((A^-)^2-(\lambda^-+\overline{\lambda^-})A^-+\lambda^-\overline{\lambda^-}\I_{n}\big),
	\]
	for $(p,q)=(2,1),(0,3)$ (see Corollary~\ref{CORcharacCA}). In all cases $\overline{\cdot}$ denotes the involution in each corresponding Clifford algebra.
	
	\subsection{Characteristic pencil in $\cl_{0,4}$}\label{SUBSECcl04}

	In this case the characteristic pencil of $A\in M_n(\cl_{0,4})$ is given by
	\[
	\mathcal{R}_{0,4}(A,\lambda):= \sum_{m=0}^{4}(-1)^m \textnormal{tr}\Big(\bigwedge^m\chi\rho(\lambda)\Big)A^{4-m},
	\]
	see Definition~\ref{DEFpencilsclifalg}. We use the representation of $\cl_{0,4}$ from Example~\ref{EXidentf04}, yielding
	\[
	\rho(\lambda)=\begin{pmatrix}
		\Lambda_{11}&\Lambda_{12}\\
		\Lambda_{21}&\Lambda_{22}
	\end{pmatrix},
	\]
	where the explicit coefficients $\Lambda_{k\ell}$ are also given in Example~\ref{EXidentf04}. We now proceed to computing the coefficients of the characteristic pencil $\mathcal{R}_{0,4}(A,\lambda)$. Setting $\Lambda_{k\ell}=\alpha_{k\ell}+\beta_{k\ell}j$, we have
	\[
	\chi\rho(\lambda)=\begin{pmatrix}
		\alpha_{11} & \alpha_{12} & \beta_{11} & \beta_{12} \\
		\alpha_{21} & \alpha_{22} & \beta_{21} & \beta_{22} \\
		-\overline{\beta_{11}} & -\overline{\beta_{12}} & \overline{\alpha_{11}} & \overline{\alpha_{12}}\\
		- \overline{\beta_{21}} & -\overline{\beta_{22}} & \overline{\alpha_{21}} & \overline{\alpha_{22}}.
	\end{pmatrix}
	\]
	One may easily verify through \eqref{EQextprod} that
	\begin{align*}
		\textnormal{tr}\Big(\bigwedge^1\chi\rho(\lambda)\Big)& =\textnormal{tr}\big(\chi\rho(\lambda)\big) =2\textrm{Re}(\Lambda_{11}+\Lambda_{22}) ,\\
		\textnormal{tr}\Big(\bigwedge^2\chi\rho(\lambda)\Big) &= |\Lambda_{11}|^2+|\Lambda_{22}|^2-2\textrm{Re}(\Lambda_{12}\Lambda_{21})+4\textrm{Re}(\Lambda_{11})\textrm{Re}(\Lambda_{22}).
	\end{align*}
	Applying formula  \eqref{EQextprod} $m=3$ would result in rather lengthy calculations. In this case, it is more convenient to write the corresponding trace as the sum of the principal $3\times 3$ minors, i.e.,
	\[
	\textnormal{tr}\Big(\bigwedge^3\chi\rho(\lambda)\Big)  = \sum_{r=1}^4 \mathcal{M}_{r}(\chi\rho(\lambda)),
	\]
	where $\mathcal{M}_r(\chi\rho(\lambda))$ denotes the $r$th principal  $3\times 3$ minor of $\chi\rho(\lambda)$ \cite[Theorem 1.2.16]{Horn85}. A direct computation shows that $\mathcal{M}_1(\chi\rho(\lambda))=\overline{\mathcal{M}_3(\chi\rho(\lambda))}$ and $\mathcal{M}_2(\chi\rho(\lambda)) = \overline{\mathcal{M}_4(\chi\rho(\lambda))}$. Moreover,
	\begin{align*}
		\mathcal{M}_4(\chi\rho(\lambda))&=|\alpha_{11}|^2\alpha_{22}+|\beta_{11}|^2\alpha_{22}-\overline{\alpha_{11}}\alpha_{12}\alpha_{21}+\alpha_{11}\overline{\beta_{12}}\beta_{21}+\overline{\beta_{11}}\alpha_{12}\beta_{21}-\beta_{11}\overline{\beta_{12}}\alpha_{21},\\
		& = \alpha_{22}|\Lambda_{11}|^2+\textrm{Re}(-\overline{\Lambda_{11}}\Lambda_{12}\Lambda_{21}),\\
		\mathcal{M}_3(\chi\rho(\lambda)) & = \alpha_{11}|\alpha_{22}|^2+\alpha_{11}|\beta_{22}|^2-\alpha_{12}\alpha_{21}\overline{\alpha_{22}}-\alpha_{12}\overline{\beta_{21}}\beta_{22}-\beta_{12}\alpha_{21}\overline{\beta_{22}}+\beta_{12}\overline{\beta_{21}}\alpha_{22}\\
		& = \alpha_{11}|\Lambda_{22}|^2+\textrm{Re}(-\Lambda_{21}\Lambda_{12}\overline{\Lambda_{22}}),
	\end{align*}
	which eventually yields
	\[
	\textnormal{tr}\Big(\bigwedge^3\chi\rho(\lambda)\Big)  =2\big(\textrm{Re} (\Lambda_{11})|\Lambda_{22}|^2+\textrm{Re} (\Lambda_{22})|\Lambda_{11}|^2\big)- \textrm{Re}\big(\overline{\Lambda_{11}}\Lambda_{12}\Lambda_{21}+ \Lambda_{21}\Lambda_{12}\overline{\Lambda_{22}}\big).
	\]
	For the remaining term, we compute
	\[
	\overline{\rho(\lambda)}^T\rho(\lambda)=\begin{pmatrix}
		\overline{\Lambda_{11}}&\overline{\Lambda_{21}}\\
		\overline{\Lambda_{12}}&\overline{\Lambda_{22}}
	\end{pmatrix}\begin{pmatrix}
		\Lambda_{11}&\Lambda_{12}\\
		\Lambda_{21}&\Lambda_{22}
	\end{pmatrix} = \begin{pmatrix}
		|\Lambda_{11}|^2 +|\Lambda_{21}|^2 & \overline{\Lambda_{11}}\Lambda_{12}+\overline{\Lambda_{21}}\Lambda_{22}\\
		\overline{\Lambda_{12}}\Lambda_{11}+\overline{\Lambda_{22}}\Lambda_{21}& |\Lambda_{12}|^2 +|\Lambda_{22}|^2
	\end{pmatrix},
	\]
	and using \cite[Theorem 8.2]{Zhang97}, we get
	\begin{align*}
		\textnormal{tr}\Big(\bigwedge^4\chi\rho(\lambda)\Big) = \det(\chi\rho(\lambda))& = \big(|\Lambda_{11}|^2 +|\Lambda_{21}|^2 \big)\big( |\Lambda_{12}|^2 +|\Lambda_{22}|^2 \big)-\big| \overline{\Lambda_{11}}\Lambda_{12}+\overline{\Lambda_{21}}\Lambda_{22}\big|^2\\
		& = |\Lambda_{11}|^2|\Lambda_{22}|^2+|\Lambda_{12}|^2|\Lambda_{21}|^2-2\textrm{Re}\big(\overline{\Lambda_{11}}\Lambda_{12}\overline{\Lambda_{21}}\Lambda_{22}\big).
	\end{align*}
	Collecting all the above identities, we can finally write
	\begin{align}
		\mathcal{R}_{0,4}(A,\lambda) &= A^4-2\textrm{Re}(\Lambda_{11}+\Lambda_{22}) A^3+  \big(|\Lambda_{11}|^2+|\Lambda_{22}|^2-2\textrm{Re}(\Lambda_{12}\Lambda_{21})+4\textrm{Re}(\Lambda_{11})\textrm{Re}(\Lambda_{22})\big)A^2 \label{EQexplicitpencil04} \\
		&\phantom{=}- \big(2\big(\textrm{Re} (\Lambda_{11})|\Lambda_{22}|^2+\textrm{Re} (\Lambda_{22})|\Lambda_{11}|^2\big)- \textrm{Re}\big(\overline{\Lambda_{11}}\Lambda_{12}\Lambda_{21}+ \Lambda_{21}\Lambda_{12}\overline{\Lambda_{22}}\big) \big)A \nonumber \\
		&\phantom{=} + \big(|\Lambda_{11}|^2|\Lambda_{22}|^2+|\Lambda_{12}|^2|\Lambda_{21}|^2-2\textrm{Re}\big(\overline{\Lambda_{11}}\Lambda_{12}\overline{\Lambda_{21}}\Lambda_{22}\big) \big)\I_n. \nonumber
	\end{align}
	
	\subsection{Explicit solutions of the eigenvalue problem in some Clifford algebras}\label{SUBSECeigprob}
	
	We now present examples of matrices $A$ in some Clifford algebras and show how the techniques introduced in the previous sections are used to explicitly find the set of all right eigenvalues of $A$.

	\subsubsection{Eigenvalue problems in $\cl_{0,4}$}
	
	Let us consider two different problems. First, an eigenvalue problem of the form $av=v\lambda$ with $a\in \cl_{0,4}$ (i.e., the $1\times 1$ matrix case), and then a matrix eigenvalue problem with $A\in M_2(\cl_{0,4})$.

	\begin{example}
		Let $a=e_4$. With the representation from Example~\ref{EXidentf04}, we get
		\[
		\varrho(A) = \rho(a) = \begin{pmatrix}
			0 & j \\
			j & 0
		\end{pmatrix},
		\]
		which has $i$ as a single standard eigenvalue of multiplicity 2. From Theorem~\ref{CORcharacCA} and \eqref{EQexplicitpencil04}, the equation $e_4v=v\lambda$ has a nonzero solution $v$ if and only if $\mathcal{R}_{0,4}(i,\lambda)$ is noninvertible (or equivalently, if $\mathcal{R}_{0,4}(i,\lambda)=0$, since it is a complex number for any $\lambda\in \cl_{0,4}$). Now,
		\begin{align*}
			\mathcal{R}_{0,4}(i,\lambda) &= 1+\textrm{Re}(\Lambda_{11}+\Lambda_{22})i-  \big(|\Lambda_{11}|^2+|\Lambda_{22}|^2-2\textrm{Re}(\Lambda_{12}\Lambda_{21})+4\textrm{Re}(\Lambda_{11})\textrm{Re}(\Lambda_{22})\big)\\
			&\phantom{=}- \big(2\big(\textrm{Re} (\Lambda_{11})|\Lambda_{22}|^2+\textrm{Re} (\Lambda_{22})|\Lambda_{11}|^2\big)- \textrm{Re}\big(\overline{\Lambda_{11}}\Lambda_{12}\Lambda_{21}+ \Lambda_{21}\Lambda_{12}\overline{\Lambda_{22}}\big) \big)i  \\
			&\phantom{=} + |\Lambda_{11}|^2|\Lambda_{22}|^2+|\Lambda_{12}|^2|\Lambda_{21}|^2-2\textrm{Re}\big(\overline{\Lambda_{11}}\Lambda_{12}\overline{\Lambda_{21}}\Lambda_{22}\big)
		\end{align*}
		(recall that $\Lambda_{k\ell}$ are explicitly given in Example~\ref{EXidentf04}). Hence, $\mathcal{R}_{0,4}(i,\lambda)=0$ if and only if
		\[
		\textrm{Re}(\Lambda_{11}+\Lambda_{22}) = \big(2\big(\textrm{Re} (\Lambda_{11})|\Lambda_{22}|^2+\textrm{Re} (\Lambda_{22})|\Lambda_{11}|^2\big)- \textrm{Re}\big(\overline{\Lambda_{11}}\Lambda_{12}\Lambda_{21}+ \Lambda_{21}\Lambda_{12}\overline{\Lambda_{22}}\big) \big)
		\]
		and
		\begin{align*}
			1+ |\Lambda_{11}|^2|\Lambda_{22}|^2+|\Lambda_{12}|^2|\Lambda_{21}|^2-2\textrm{Re}\big(\overline{\Lambda_{11}}\Lambda_{12}\overline{\Lambda_{21}}\Lambda_{22}\big) = |\Lambda_{11}|^2+|\Lambda_{22}|^2-2\textrm{Re}(\Lambda_{12}\Lambda_{21})+4\textrm{Re}(\Lambda_{11})\textrm{Re}(\Lambda_{22}).
		\end{align*}
		These conditions can be used to easily generate arbitrary solutions $\lambda$. For instance, if $\Lambda_{11}=\Lambda_{22}=0$, these conditions reduce to a single one, namely
		\[
		1+|\Lambda_{12}|^2|\Lambda_{21}|^2 = -2\textrm{Re}(\Lambda_{12}\Lambda_{21}),
		\]
		and by choosing $\Lambda_{12}=-1$ and $\Lambda_{21}=1$, we get the solution $\lambda=e_{24}$ (cf. Example~\ref{EXidentf04}). It is immediate to verify that the equation $e_4v=ve_{24}$ is satisfied with $v=1-e_2-e_{13}-e_{123}$.
	\end{example}
	
	As already mentioned in Section~\ref{SECclasses}, this example highlights that the characteristic pencil is not the suitable tool to explicitly find the whole right spectrum using the noninvertibility of $\mathcal{R}_{p,q}(A,\lambda)$, as it involves solving rather large systems of nonlinear equations. For this task one should proceed to finding the corresponding (standard) eigenvalues at the level of representations. Once these are found, one may exploit Theorem~\ref{THMclasses} (and the construction in Remark~\ref{REMgeneratingeigenvalues}) in order to reconstruct all right eigenvalues. The following example shows the exact procedure.
	
	\begin{example}\label{THEexample}
		Consider the matrix 
		\[
		A=\begin{pmatrix}
			3+e_4+e_{123}-e_{1234}&1-e_{123}\\0&1+e_1-e_2+e_3-e_{12}+e_{13}-e_{23}-e_{123}
		\end{pmatrix}.
		\]
		The representation in Example~\ref{EXidentf04} together with Theorem~\ref{theREPbasic} yield
		
		\begin{align*}
			\varrho(A)&=\rho(1)\otimes\begin{pmatrix}
				3&1\\0&1
			\end{pmatrix}+\rho(e_1)\otimes\begin{pmatrix}
				0&0\\0&1
			\end{pmatrix}+\rho(e_2)\otimes\begin{pmatrix}
				0&0\\0&-1
			\end{pmatrix}+\rho(e_3)\otimes\begin{pmatrix}
				0&0\\0&1
			\end{pmatrix}+\rho(e_4)\otimes\begin{pmatrix}
				1&0\\0&0
			\end{pmatrix}\\
			&\phantom{=}+\rho(e_{12})\otimes\begin{pmatrix}
				0&0\\0&-1
			\end{pmatrix}+\rho(e_{13})\otimes\begin{pmatrix}
				0&0\\0&1
			\end{pmatrix}+\rho(e_{23})\otimes\begin{pmatrix}
				0&0\\0&-1
			\end{pmatrix}+\rho(e_{123})\otimes\begin{pmatrix}
				1&1\\0&-1
			\end{pmatrix}\\
			&\phantom{=}+\rho(e_{1234})\otimes\begin{pmatrix}
				-1&0\\0&0
			\end{pmatrix}\\
			&=\begin{pmatrix}
				1&0\\0&1
			\end{pmatrix}\otimes\begin{pmatrix}
				3&1\\0&1
			\end{pmatrix}+\begin{pmatrix}
				i-j+ij&0\\0&i-j+ij
			\end{pmatrix}\otimes\begin{pmatrix}
				0&0\\0&1
			\end{pmatrix}\\
			&\phantom{=}+\begin{pmatrix}
				i+j+ij&0\\0&-i-j-ij
			\end{pmatrix}\otimes\begin{pmatrix}
				0&0\\0&-1
			\end{pmatrix}\\
			&\phantom{=}+\begin{pmatrix}
				0&j\\j&0
			\end{pmatrix}\otimes\begin{pmatrix}
				1&0\\0&0
			\end{pmatrix}+\begin{pmatrix}
				-1&0\\0&1
			\end{pmatrix}\otimes\begin{pmatrix}
				1&1\\0&-1
			\end{pmatrix}+\begin{pmatrix}
				0&-j\\j&0
			\end{pmatrix}\otimes\begin{pmatrix}
				-1&0\\0&0
			\end{pmatrix}\\
			&=\begin{pmatrix}
				3&1&0&0\\0&1&0&0\\0&0&3&1\\0&0&0&1
			\end{pmatrix}+\begin{pmatrix}
				0&0&0&0\\0&i-j+ij&0&0\\0&0&0&0\\0&0&0&i-j+ij
			\end{pmatrix}+\begin{pmatrix}
				0&0&0&0\\0&-i-j-ij&0&0\\0&0&0&0\\0&0&0&i+j+ij
			\end{pmatrix}\\
			&\phantom{=}+\begin{pmatrix}
				0&0&j&0\\0&0&0&0\\j&0&0&0\\0&0&0&0
			\end{pmatrix}+\begin{pmatrix}
				-1&-1&0&0\\0&1&0&0\\0&0&1&1\\0&0&0&-1
			\end{pmatrix}+\begin{pmatrix}
				0&0&j&0\\0&0&0&0\\-j&0&0&0\\0&0&0&0\end{pmatrix}\\
			&=\begin{pmatrix}
				2&0&2j&0\\
				0&2-2j&0&0\\
				0&0&4&2\\
				0&0&0&2i+2ij
			\end{pmatrix}.
		\end{align*}
		It is easy to see by computing the eigenvalues of $\chi\varrho(A)$ that the set of standard eigenvalues of $\varrho(A)$  is $\{2,4,2+2i, 2\sqrt{2}i\}$. In order to reconstruct the whole right spectrum of $A$, one may proceed as follows. Choose a standard eigenvalue $\nu$ of $\varrho(A)$, for instance, $\nu=4$. Since all quaternionic matrices have a Jordan canonical form with the standard eigenvalues in the diagonal \cite{Wieg55}, for any quaternionic unitary matrix $U\in M_2(\mathbb{H})$ (i.e., such that $U^{-1}=\overline{U}^T$), and any quaternionic normal Jordan form $J$ having at least one diagonal element equal to $4$, the matrix
		\[
		\overline{U}^T J U 
		\]
		has $\nu=4$ as a standard eigenvalue, and hence $\lambda=\rho^{-1}\big(	\overline{U}^T J U \big)$, by Theorem~\ref{THMclasses} (see also Remark~\ref{REMgeneratingeigenvalues}). Let us consider two particular choices of $U$ and $J$. For $U_1=\I_2$ and
		\[
		J_1=\begin{pmatrix}
			4 & 0 \\
			0&0
		\end{pmatrix},
		\]
		we get $\lambda_1 = \rho^{-1}\big(	\overline{U_1}^T J_1 U_1 \big)=2(1+e_{123})$ (cf. Example~\ref{EXidentf04}). For this eigenvalue, the corresponding eigenvector is $v=\big( (1-e_4)(1-e_{123}),0\big)^T$. On the other hand, for
		\[
		J_2=\begin{pmatrix}
			4 & 1 \\
			0&4
		\end{pmatrix},\qquad \text{and} \qquad U_2=U_2^{-1}=\overline{U_2}^T= 
		\begin{pmatrix}
			\frac{1}{\sqrt{2}} & \frac{1}{\sqrt{2}}j\\
			-\frac{1}{\sqrt{2}}j & -\frac{1}{\sqrt{2}}
		\end{pmatrix},
		\]
		we have
		\begin{align*}
			\lambda_2& = \rho^{-1}\big( U_2 J U_2\big) =\frac{1}{2} \rho^{-1}\begin{pmatrix}
				8-j & 1\\
				-1 & 8+j
			\end{pmatrix}  = 4-\frac{1}{2}(e_2+e_{134})=4-\frac{1}{2}(1-e_{1234})e_2	.
		\end{align*}
		One may check that $w=\big( (1-e_{1234})e_2,0\big)^T$ is an eigenvector of the right eigenvalue $\lambda_2$. 
	\end{example}
	
	\subsubsection{An eigenvalue problem in $\cl_{2,1}$} This is yet another example of a semisimple algebra, besides the already discussed $\cl_{0,3}$  (see Subsection~\ref{subsec3.2}), although we find it more instructive, since, contrary to the case of $\cl_{0,3}$ (where the simple components are isomorphic to the quaternions), in $\cl_{2,1}$ the simple components are isomorphic to $\cl_{2,0}$ (see Subsection~\ref{SUBSECsemisimpleeigprob}), which requires further use of representations in each simple component. Let
	\[
	A=\begin{pmatrix}
		e_1+4e_3+e_{12} & 1+e_{123}\\
		1-e_{123} & 3e_1+2e_{123}
	\end{pmatrix}
	\]
	According to the representations given in Examples~\ref{EXrep20}~and~\ref{EXidentf21}, $A=A^+f^++A^-f^-$ with 
	\begin{align*}
		A^+&=\begin{pmatrix}
			e_1-3e_{12} & 2 \\
			0 & 2+3e_1
		\end{pmatrix},\qquad
		A^-=\begin{pmatrix}
			e_1+5e_{12} & 0\\
			2 & -2+3e_1
		\end{pmatrix}.
	\end{align*}
	and therefore,
	\begin{align*}
		\varrho^+(A^+) &= \rho^+(1)\otimes \begin{pmatrix}
			0 & 2 \\ 0 & 2
		\end{pmatrix}+\rho^+(e_1) \otimes\begin{pmatrix}
			1 & 0 \\ 0 & 3
		\end{pmatrix} +\rho^+( e_{12})\otimes\begin{pmatrix}
			-3 & 0 \\ 0 & 0
		\end{pmatrix}=\begin{pmatrix}
			1&2&-3&0\\
			0&5&0&0\\
			3&0&-1&2\\
			0&0&0&-1
		\end{pmatrix},\\
		\varrho^-(A^-) &= \rho^-(1)\otimes \begin{pmatrix}
			0 & 0 \\ 2 & -2
		\end{pmatrix}+\rho^-(e_1) \otimes\begin{pmatrix}
			1 & 0 \\ 0 & 3
		\end{pmatrix} +\rho^-( e_{12})\otimes\begin{pmatrix}
			5 & 0 \\ 0 & 0
		\end{pmatrix}=\begin{pmatrix}
			1&0&5&0\\
			2&1&0&0\\
			-5&0&-1&0\\
			0&0&2&-5
		\end{pmatrix}.
	\end{align*}
	In this case, $\sigma(\varrho^+(A^+)) = \{-1,5,\pm 2\sqrt{2}\}$ and $\sigma(\varrho^-(A^-))= \{1,-5,\pm 2\sqrt{6}\}$. Note since the underlying representation of $\cl_{2,0}$ is real, the complex eigenvalues in $\sigma(\varrho^\pm(A^\pm))$ do not give rise to any corresponding eigenvalue $\lambda^\pm$ of $\varrho^\pm (A^\pm)$ (see Remark~\ref{REMnoeigenvalues}). The eigenvalues are thus generated by
	\[
	\lambda = \lambda^+\frac{1+e_{123}}{2} + c\frac{1-e_{123}}{2},\qquad \lambda = d\frac{1+e_{123}}{2}+\lambda^-\frac{1-e_{123}}{2},
	\]
	for any $c,d\in \cl_{2,0}$ and any $\lambda^\pm$ with $\rho(\lambda^\pm)\cap (\sigma(\varrho^\pm(A^\pm))\cap \mathbb{R})\neq \emptyset$. For instance, choosing the eigenvalue $5\in \sigma(\varrho^+(A^+))$, the Jordan form
	\[
	J=\begin{pmatrix}
		5 & 0\\
		0&2
	\end{pmatrix},
	\]
	and the unitary matrix
	\[
	U=\frac{1}{\sqrt{2}}\begin{pmatrix}
		-1&1\\
		1&1
	\end{pmatrix} = U^{-1},
	\]
	we get the eigenvalue
	\[
	\lambda^+=\frac{1}{2}\big(\rho^{+}\big)^{-1} \begin{pmatrix}
		-1&1\\
		1&1
	\end{pmatrix}
	\begin{pmatrix}
		5 & 0\\
		0&2
	\end{pmatrix}
	\begin{pmatrix}
		-1&1\\
		1&1
	\end{pmatrix}= \frac{1}{2}\big(\rho^{+}\big)^{-1}\begin{pmatrix}
		7 & -3\\
		-3& 7
	\end{pmatrix} = \frac{7-3e_2}{2} .
	\]
	An eigenvector for this eigenvalue is $v^+=\big(\frac{2}{11}(1 + 3e_1 - e_2 - 3e_{12}),1+e_1-e_2-e_{12}\big)$. In this case, recovering the original problem in $\cl_{2,1}$, we get the eigenvalues
	\[
	\lambda=\frac{7-3e_2}{2}\frac{1+e_{123}}{2} + c\frac{1-e_{123}}{2},\qquad c\in \cl_{2,0},
	\]
	with eigenvector $v=\big(\frac{1}{11}(1 + 3e_1 - e_2 - 3e_{12})(1+e_{123}) , \frac{1}{2}(1+e_1-e_2-e_{12})(1+e_{123})\big)$.
	\medskip
	
	\textbf{AI statement:} AI tools were not used to generate any of the content of the paper, including proofs of the statements. AI tools were used only to assist in proofreading.


\begin{thebibliography}{99}
		\bibitem{AS} K. Abdulkhaev and D. Shirokov, \textit{Basis-free formulas for characteristic polynomial coefficients in geometric algebras},
		Adv. Appl. Clifford Algebr. \textbf{32} (5) (2022), paper Id 57, 27pp.
		
		\bibitem{Baer2005} C. B\"ar, \emph{ The spectrum of the Dirac operator}, in \textit{Dirac Operators: Yesterday and Today}, J.-P. Bourguignon, T. Branson, A. Chamseddine, O. Hijazi and R. J. Stanton (eds.). International Press, 2005, pp. 145--162.
		
		\bibitem{Baer1996a} C. B\"ar, \textit{The Dirac operator on space forms of positive curvature}, J. Math. Soc. Japan \textbf{48} (1996),  69--83.
		
		\bibitem{Baer2000a} C. B\"ar, \textit{Dependence of the Dirac spectrum on the spin structure}, in \textit{Global Analysis and Harmonic Analysis}. S\'eminaires et Congr\`es \textbf{4}, Soci\'et\'e Math\'ematique de France, Paris, 2000, pp. 17--33.
		
		\bibitem{Baer2018} C. B\"ar, \textit{Spin Geometry}. Lecture notes, University of Potsdam, Summer Term 2011, version of March 20, 2018.
		
		\bibitem{BeschastnyiColomboLucasSabadini2026} I. Beschastnyi, F. Colombo, S. Andrade Lucas, and I. Sabadini, \emph{The $S$-resolvent estimates for the Dirac operator on hyperbolic and spherical spaces}, J. Geom. Anal. \textbf{36} (5) (2026), paper No. 177, 60 pp.
		
		\bibitem{BrackxDelangheSommen1982} F. Brackx, R. Delanghe, and F. Sommen, \textit{Clifford Analysis}. Research Notes in Mathematics, Pitman, London, 1982.
		
		\bibitem{BrackxDeSchepper2008} F. Brackx and H. De Schepper, \emph{The Hilbert transform on a smooth closed hypersurface}, Cubo \textbf{10} (2) (2008), 83--106.
		
		\bibitem{Bourbaki89} N.~Bourbaki. \emph{Algebra I: Chapters 1--3}. Elements of Mathematics. Springer-Verlag, Berlin, 1989.
		
		\bibitem{Calderbank1996} D. M. J. Calderbank, \emph{Clifford analysis for Dirac operators on manifolds with boundary}. Max-Planck-Institut f\"ur Mathematik, Bonn, 1996.
		
		\bibitem{CarvalhoDiogoMendesSoares2025} L. Carvalho, C. Diogo, S. Mendes, and H. Soares, \emph{On the relation between $S$-spectrum and right spectrum}, Complex Anal. Oper. Theory \textbf{19} (2025), article No 17, 9pp.
		
		\bibitem{Cliff78} W. K.~Clifford, \emph{Applications of Grassmann's Extensive Algebra}, Amer. J. Math. \textbf{1} (4) (1878),  350--358.
		
		\bibitem{FCJGDK18} F. Colombo, J. Gantner, and D. P. Kimsey, \emph{Spectral Theory on the S-Spectrum for Quaternionic Operators}. Birkh\"auser, Cham, 2018.
		
		\bibitem{CGKS22} F. Colombo, J. Gantner, D. P. Kimsey, and I. Sabadini,
		\textit{Universality property of the {{\(S\)}}-functional calculus, noncommuting matrix variables and {Clifford} operators},
		Adv. Math. \textbf{410} (2022), article Id 108719, 39pp.
		
		\bibitem{Col07} F. Colombo, G. Gentili, I. Sabadini, and D. C. Struppa, \textit{A functional calculus in a non commutative setting}, Electron. Res. Announc. Math. Sci., \textbf{14} (2007), 60--68.
		
		\bibitem{Col10} F. Colombo, G. Gentili, I. Sabadini, and D. C. Struppa, \textit{Non commutative functional calculus: bounded operators}, Complex Anal. Oper. Theory, \textbf{4} (2010), 821--843.
		
		\bibitem{Col22} F.~Colombo and D. P.~Kimsey, \emph{The spectral theorem for normal operators on a Clifford module}, Anal. Math. Phys. \textbf{12} (2022), paper No 25, 92pp.
		
		\bibitem{Col08} F. Colombo, I. Sabadini, and D. C. Struppa, \emph{A new functional calculus for noncommuting operators}, J. Funct. Anal. \textbf{254} (8) (2008) 2255--2274.
		
		\bibitem{Col0811} F. Colombo, I. Sabadini ,and D. C. Struppa, \emph{Noncommutative Functional Calculus}, Birkhäuser, Basel, 2011.
		
		\bibitem{EastwoodRyan2007} M. G. Eastwood and J. Ryan, \textit{Aspects of Dirac operators in analysis}, Milan J. Math. \textbf{75} (2007), 91--116.
		
		\bibitem{Ginoux2008} N. Ginoux, \textit{The spectrum of the Dirac operator on $\mathrm{SU}_2/Q_8$}, \textit{Manuscripta Math.} \textbf{125} (3) (2008), 383--409.
		
		\bibitem{Ginoux2009} N. Ginoux, \textit{The Dirac Spectrum}. Springer, Berlin, Heidelberg, 2009.
		
		\bibitem{GinouxHabibRaulot2015} N. Ginoux, G. Habib, and S. Raulot, \textit{A new upper bound for the Dirac operators on hypersurfaces}, \textit{Pacific J. Math.} \textbf{278} (2015) 79--101.
		
		\bibitem{GuerlebeckKaehlerRyanSproessig1997} K. G\"urlebeck, U. K\"ahler, J. Ryan, and W. Spr\"ossig, \textit{Clifford analysis over unbounded domains}, Adv. in Appl. Math. \textbf{19} (2) (1997), 216--239.
		
		\bibitem{helmstetter} J. Helmstetter, \textit{Characteristic polynomials in {Clifford} algebras and in more general algebras}, Adv. Appl. Clifford Algebr. \textbf{29} (2) (2019), paper Id 30, 23pp.
		
		\bibitem{Hen80} H.~V.~Henderson and S.~R.~Searle. \emph{The \textrm{vec}-permutation matrix, the \textrm{vec} operator and Kronecker products: A review}, Linear Multilinear Algebra \textbf{9} (4) (1980), 271--288.
		
		\bibitem{Horn85} R. A. Horn and C.R. Johnson, \textit{Matrix Analysis}, 2nd ed. Cambridge University Press Cambridge, 2012.
		
		\bibitem{knus} M. A. Knus, \textit{Quadratic and Hermitian Forms Over Rings}, Springer, Berlin, 1991.
		
		\bibitem{Lam01} T. Y. Lam, \textit{A First Course in Noncommutative Rings}, 2nd ed. Springer, New York, 2001.
		
		\bibitem{LawsonMichelsohn1989} H. B. Lawson Jr. and M.-L. Michelsohn, \textit{Spin Geometry}. Princeton University Press, Princeton, 1989.
		
		\bibitem{Led37} W.~Ledermann, \emph{On singular pencils of matrices}, University of St Andrews, phD Thesis, 1937.
		
		\bibitem{Lee49} H.C.~Lee, \emph{Eigenvalues and Canonical Forms of Matrices with Quaternion Coefficients}, Proc. {R}. {Ir}. {Acad}., {Sect}. {A}  \textbf{52} (1949), 253--260.
		
		\bibitem{Lounesto97} P.~Lounesto, \textit{Clifford Algebras and Spinors}, Cambridge University Press, Cambridge, 1997.
		
		\bibitem{Lounesto87} P.~Lounesto, and G. P.~Wene, \emph{Idempotent structure of Clifford algebras}, Acta Appl. Math. \textbf{9} (1987), 165--173.
		
		\bibitem{commutationmatrix} J. R. Magnus and H. Neudecker, \textit{The Commutation Matrix: Some Properties and Applications}, Ann. Statist. \textbf{7} (2) (1979), 381--394.
		
		\bibitem{Pierce82} R. S. Pierce, \textit{Associative Algebras}, Springer, Cham, 1982.
		
		\bibitem{Sim78} M. Reed and B. Simon, \emph{Methods of modern mathematical physics. {IV}: {Analysis} of operators}. {Academic} {Press}, New {York} - {San} {Francisco} - {London}, 1978.
		
		\bibitem{Rodman14} L. Rodman, \textit{Topics in Quaternion Linear Algebra}. Princeton University Press, Princeton, 2014.
		
		\bibitem{Roth47} W.~E.~Roth, \textit{On direct product matrices}, Bulletin of the A. M. S. \textbf{40} (6) (1934), 461 -- 468
		
		\bibitem{shi18}  D. Shirokov, \textit{Clifford Algebras and Their Applications to Lie Groups and Spinors}, in \textit{Proceedings of the 19th international conference on geometry, integrability and quantization}. Sofia: Avangard Prima, 2018, pp. 11--53.  
		
		\bibitem{shirokov2021aaca} D. Shirokov, \textit{Basis-free solution to {Sylvester} equation in {Clifford} algebra of arbitrary dimension},
		Adv. Appl. Clifford Algebr. \textbf{31} (5) (2021), paper Id 70, 19pp.
		
		\bibitem{shirokov2021} D. S. Shirokov, \textit{On computing the determinant, other characteristic polynomial coefficients, and inverse in {Clifford} algebras of arbitrary dimension}, Comput. Appl. Math. \textbf{40} (5) (2021), paper Id 173, 29pp.
		
		\bibitem{SommenDeSchepper2015} F. Sommen and H. De Schepper, \textit{Introductory Clifford analysis}, in \textit{Operator Theory}, D. Alpay (ed.). Springer, Basel, 2015, pp. 1339--1367.
		
		\bibitem{Sot17} N.~Sothanaphan, \textit{Determinants of block matrices with noncommuting blocks}, Linear Algebra Appl. \textbf{512} (2017), 202--218.
		
		\bibitem{sylvester1885} J. J. Sylvester, \textit{Sur l'{\'e}quation en matrices {{\(px=xq\)}}}, C. R. Acad. Sci. Paris \textbf{99} (1885), 67--71.
		
		\bibitem{TZ} O. Taussky and H. Zassenhaus, \textit{On the similarity transformation between a matrix and its transpose}, Pac. J. Math. \textbf{9} (1959), 893--896.
		
		\bibitem{Vaz16} J.~Vaz Jr. and R.~Rocha Jr., \textit{An Introduction to Clifford Algebras and Spinors}. Oxford University Press, Oxford, 2016.
		
		\bibitem{We16} P.~Webb, \textit{A Course in Finite Group Representation Theory}. Cambridge University Press, Cambridge, 2016.
		
		\bibitem{Wieg55} N.A.~Wiegmann, \textit{Some theorems on matrices with real quaternion elements}, Canad. J. Math. \textbf{7} (1955), 191--201.
		
		\bibitem{wood} R. M. W. Wood, \textit{Quaternionic eigenvalues}, Bull. Lond. Math. Soc. \textbf{17} (1985), 137--138.
		
		\bibitem{Wu1999} S. Wu, \textit{Well-posedness in Sobolev spaces of the full water wave problem in 3-D}, J. Amer. Math. Soc. \textbf{12} (2) (1999), 445--495.
		
		\bibitem{Wu2011} S. Wu, \textit{Global wellposedness of the 3-D full water wave problem}, Invent. Math. \textbf{184} (2011), 125--220.
		
		\bibitem{Zhang97} F.~Zhang, \textit{Quaternions and matrices of quaternions}, Linear Algebra Appl. {\bf 251} (1997), 21--57.
	\end{thebibliography}
\end{document}